\documentclass{article}
\ifdefined\pdfminorversion\pdfminorversion=7\fi

\usepackage[a4paper,top=2.5cm,bottom=2.5cm,left=2.5cm,right=2.5cm]{geometry}
\usepackage{amsmath,amsfonts,amssymb,amsthm}
\usepackage[svgnames]{xcolor}
\usepackage{natbib}
\usepackage{enumerate}
\usepackage{array}
\usepackage{booktabs,longtable}
\usepackage{graphicx,placeins}
\usepackage{tikz}
\usepackage[normalem]{ulem}
\newif\ifinlinesupp
\inlinesupptrue
\ifinlinesupp\else
\usepackage{zref-xr}
\zxrsetup{toltxlabel}
\zexternaldocument*{supplement}
\fi

\usepackage{mathtools}
\usepackage{hyperref}
\hypersetup{
    colorlinks,
    citecolor=SeaGreen,
    filecolor=black,
    linkcolor=Indigo,
    urlcolor=black
}

\newtheorem{theorem}{Theorem}
\newtheorem{proposition}[theorem]{Proposition}
\newtheorem{lemma}[theorem]{Lemma}
\newtheorem{corollary}[theorem]{Corollary}
\newenvironment{namedproof}[1]{\renewcommand{\proofname}{#1.}\begin{proof}\par\noindent}{\end{proof}}
\newcommand{\E}{\mathbb{E}}
\newcommand{\TV}{\operatorname{TV}}
\newcommand{\ind}{\mathbf{1}}
\newenvironment{keywords}{\par\noindent\textbf{Keywords.}\ }{\par}
\title{Learning from multiple networks at the community recovery boundary}
\author{T\^am \textsc{Le Minh}}
\date{}
\DeclareMathAlphabet{\mathb}{OML}{cmm}{b}{it}
\newcommand{\sbm}[1]{\ensuremath{\mathb{#1}}}
\newcommand{\sbmm}[1]{\ensuremath{\boldsymbol{#1}}}
\newcommand{\scb}[1]{\ensuremath{\boldsymbol{\mathcal{#1}}}}
\newcommand{\Ab}{{\sbm{A}}}
\newcommand{\Bb}{{\sbm{B}}}
\newcommand{\Cb}{{\sbm{C}}}
\newcommand{\Db}{{\sbm{D}}}
\newcommand{\Eb}{{\sbm{E}}}
\newcommand{\Fb}{{\sbm{F}}}
\newcommand{\Gb}{{\sbm{G}}}
\newcommand{\Hb}{{\sbm{H}}}
\newcommand{\Hcb}{{\scb{H}}}
\newcommand{\Ib}{{\sbm{I}}}
\newcommand{\Kb}{{\sbm{K}}}
\newcommand{\Mb}{{\sbm{M}}}
\newcommand{\Nb}{{\sbm{N}}}
\newcommand{\Pb}{{\sbm{P}}}
\newcommand{\Pib}{{\sbmm{\Pi}}}
\newcommand{\Qb}{{\sbm{Q}}}
\newcommand{\Rb}{{\sbm{R}}}
\newcommand{\Sb}{{\sbm{S}}}
\newcommand{\Sigmab}{{\sbmm{\Sigma}}}
\newcommand{\Ub}{{\sbm{U}}}
\newcommand{\Vb}{{\sbm{V}}}
\newcommand{\Wb}{{\sbm{W}}}
\newcommand{\Xb}{{\sbm{X}}}
\newcommand{\Xib}{{\sbmm{\Xi}}}
\newcommand{\Yb}{{\sbm{Y}}}
\newcommand{\Zb}{{\sbm{Z}}}
\newcommand{\ab}{{\sbm{a}}}
\newcommand{\alphab}{{\sbmm{\alpha}}}
\newcommand{\bb}{{\sbm{b}}}
\newcommand{\db}{{\sbm{d}}}
\newcommand{\eb}{{\sbm{e}}}
\newcommand{\etab}{{\sbmm{\eta}}}
\newcommand{\fb}{{\sbm{f}}}
\newcommand{\gb}{{\sbm{g}}}
\newcommand{\hb}{{\sbm{h}}}
\newcommand{\lb}{{\sbm{l}}}
\newcommand{\pib}{{\sbmm{\pi}}}
\newcommand{\qb}{{\sbm{q}}}
\newcommand{\rb}{{\sbm{r}}}
\newcommand{\svec}{{\sbm{s}}}
\newcommand{\tb}{{\sbm{t}}}
\newcommand{\ub}{{\sbm{u}}}
\newcommand{\varpib}{{\sbmm{\varpi}}}
\newcommand{\vb}{{\sbm{v}}}
\newcommand{\wb}{{\sbm{w}}}
\newcommand{\xb}{{\sbm{x}}}
\newcommand{\yb}{{\sbm{y}}}
\newcommand{\zb}{{\sbm{z}}}

\begin{document}
\maketitle
\newcommand{\LeanRepositoryURL}{\url{https://github.com/tam-leminh/learning-multiple-lean}}
\begin{abstract}
We model a collection of networks equipped with node features by independent contextual stochastic block models with two unobserved communities and heterogeneous edge propensities and feature loadings.
The edge propensities are drawn from a discrete distribution with $\ell$ possible values. A vertex's feature loading measures how strongly its features reflect its community. 
We study whether vertices that tend to form more edges also have features that better distinguish their communities.
To this end, we estimate the covariance between a vertex's edge propensity and its squared feature loading.

We let the number of features per vertex grow at the same rate as the number of vertices.
As the feature distributions of the two communities become more distinct, there is a threshold at and below which classification using the graph and features is asymptotically no better than random guessing. We show that this threshold also governs how many independent networks we need to estimate the covariance consistently and uniformly over all admissible laws. The population laws at their respective thresholds form the community recovery boundary. For these laws, the minimum is between $4\ell-6$ and $4\ell$, depending on which population parameters are known.

With the minimum number of networks at the boundary, each having $n$ vertices, the minimax probability of absolute error greater than $n^{-\alpha/6}$ tends to $(2/\pi)\arcsin\sqrt{\alpha}$ for $0<\alpha<1$.
The minimax mean squared error decreases as $1/\sqrt{\log n}$.
\end{abstract}
\begin{keywords}
Collections of networks, community detection, contextual stochastic block model, minimax estimation, phase transitions
\end{keywords}
\section{Introduction}

Network data often include attributes of individual vertices.
For example, these attributes may include keywords from authors' publications in scientific collaboration networks or information from customer reviews in networks of products frequently bought together \citep{shchur}.
Such attributes can complement the information provided by the edges when identifying communities.

Consider, for instance, a school friendship network in which we also observe students' participation in extracurricular activities \citep{schaefer}.
Students in the same social group may share interests and thus participate in similar activities.
However, these activities may reveal more about group membership for some students than for others.
In particular, students with few friends may participate in activities characteristic of their group.
In this case, their activities may compensate for the limited information provided by their friendships.

More generally, the extent to which vertex attributes reveal community membership may depend on how readily vertices form edges.
We describe each vertex by two latent variables: its edge propensity $a$ and its squared feature loading $b$. The former measures how readily the vertex forms edges and the latter how strongly its features reflect its community.
To quantify their association, we study the population covariance
\[
 C_{ab}\coloneqq \operatorname{Cov}(a,b).
\]
A negative value indicates that vertices with lower edge propensities tend to have more informative features.

Estimating a population covariance may be possible even when we cannot reliably identify individual community memberships.
We investigate this possibility at the community recovery boundary. For a fixed population law above the boundary, classification using the graph and features can retain an advantage over random guessing as the network grows. At and below the boundary, this advantage vanishes.
To estimate $C_{ab}$ at the boundary, we compare two ways of obtaining more data, namely observing more vertices within a network and observing more independent networks.

\subsection*{Research questions}

\begin{enumerate}
\setlength{\itemsep}{2pt}
\setlength{\parskip}{0pt}
\setlength{\parsep}{0pt}
\raggedright
\renewcommand{\labelenumi}{\arabic{enumi}.}
\item \emph{Can we consistently estimate $C_{ab}$ from a single network as the number $n$ of vertices~increases?}
\item \emph{If several independent networks are necessary, what is the minimum number~\mbox{required?}}
\item \emph{With the minimum number of independent networks, how fast does the estimation error decrease as the network size increases?}
\end{enumerate}

\subsection*{Contributions}

\paragraph{Model and community recovery boundary.}
We first extend the established contextual stochastic block model \citep{deshpande} by allowing edge propensities and feature loadings to vary across vertices and to be dependent. We characterize the community recovery boundary in terms of a recovery parameter $\lambda>0$, with $\lambda=1$ at the boundary (Prop.~\ref{pr:recovery}).

\paragraph{Minimum number of independent networks.}
At the community recovery boundary, one network is insufficient for uniformly consistent estimation of $C_{ab}$. The minimum is $2d$ independent networks, where $d$ is the maximum number of free coordinates at the recovery boundary (Thm.~\ref{th:count}). For fewer than $2d$ networks, we construct a prior under which each estimator is inconsistent at almost every population law. Yet one network suffices to distinguish any two specified laws with different covariances (Prop.~\ref{pr:pair}).

\paragraph{Estimation error.}
At the boundary, with the minimum of $2d$ networks, we obtain an arcsine law for the limiting minimax error probabilities (Thm.~\ref{th:curve}). The minimax mean squared error decreases as $1/\sqrt{\log n}$.

\paragraph{Other recovery regimes.}
We also investigate how the number of networks required changes below and above the recovery boundary. Table~\ref{tab:transition} summarizes our results (Thm.~\ref{th:change}). In particular, as $\lambda$ approaches one from above, a single network can suffice to estimate $C_{ab}$ consistently even when classification is asymptotically no better than random guessing.

\begin{table}[htbp]
\centering
\caption{Community recovery under a known law and the number of networks required for uniformly consistent covariance estimation as $n\to\infty$, with $\rho_n\coloneqq (\log n/n)^{1/3}$, $c_1>0$ sufficiently small and $c_2>0$ sufficiently large.}\label{tab:transition}
\begin{tabular}{@{}lcc@{}}
\toprule
Recovery parameter & Community recovery & Networks required\\
\midrule
Fixed $\lambda<1$ & No & $\to\infty$\\
$\lambda\to1,\ \lambda-1\le c_1\rho_n$ & No & $2d$\\
$\lambda\to1,\ \lambda-1\ge c_2\rho_n$ & No & $1$\\
Fixed $\lambda>1$ & Yes & $1$\\
\bottomrule
\end{tabular}
\end{table} 

  \subsection*{Related work}
  \paragraph{Estimation near recovery boundaries.}
Several studies have investigated the relationship between community recovery and consistent parameter estimation in the sparse symmetric stochastic block model with two communities \citep{mnsLower,massoulie,mnsUpper,blm}. For planted factor graphs, \citet{mss} study the limits of estimation below the recovery threshold. Related work on spiked matrix models concerns detection of a spike below the threshold for recovering its direction \citep{omh,johnstone,ej,ekj} and inference on spike strength across the transition \citep{weakfactors}. The problem of estimating parameters that vary along the recovery boundary has received less attention.

\paragraph{Networks with vertex attributes.}
In networks with vertex attributes, one population characteristic of interest is the dependence between edges and attributes \citep{gao,fosdick,fuchs}. Such dependence can arise from community structure. For example, in the contextual stochastic block model \citep{deshpande,lusen}, community memberships determine both edge probabilities and the distributions of vertex attributes.

Dependence can also arise within a community if a vertex's propensity to form edges is associated with the number of attributes it has or with how much they reveal about its community. Models with degree correction \citep{karrer,liDC} allow edge propensities to vary within communities. The dual-corrected model of \citet{chang} also allows the abundance of attributes to vary across vertices. Abundance and informativeness are distinct, since a vertex may have many attributes that reveal little about its community.

\paragraph{Collections of networks.}
When several networks are available, the information they share depends on how their vertices are related. Work on multilayer networks examines how observations of the same vertices across layers help recover shared or correlated community labels \citep{maNandy,chatterjee,gong}. Other studies have investigated how to identify common population structure across independent networks with different vertices \citep{rebafka,chabert,battiston}.

\paragraph{Estimation methods and minimax bounds.}
Products of observations around cycles provide a way to combine information from different parts of a matrix or a network. For spiked matrices, \citet{bmCycles} study the joint normality of a fixed number of statistics formed from these products. Related products of matrix entries arise in the estimation of matrix norms \citep{schatten}. In networks with vertex attributes, a cycle can combine information from edges and attributes by joining pairs of feature entries with graph paths \citep{lusen}.

The minimax risk over all estimators provides a benchmark for assessing estimators based on cycle statistics. A common approach to bounding this risk from below is to compare the number of alternative laws with the difficulty of distinguishing them \citep{lecam,birge,yangBarron}. For a scalar target, the choice of alternatives also depends on how the target varies across laws \citep{donohoLiu,caiLow}. An estimator can combine evidence from laws with similar target values without distinguishing them individually. This motivates comparing mixtures of laws for which the target lies in separated intervals \citep{kraft,caiLowTesting}.

\subsection*{Outline}
Sections~\ref{sec:model}, \ref{sec:main} and \ref{sec:ideas} present the model and its community recovery boundary, the main results and the proof ideas, respectively. All proofs are given in the appendices.
We have also formalized and verified all 31 numbered results in Lean~4, including the computational guarantees. The formalization is available at \LeanRepositoryURL.

\section{Model and recovery boundary}\label{sec:model}

\subsection{Graph and feature matrix}\label{sec:features}
We consider $m$ independent networks, each with $n$ vertices and $p$ features per vertex. In each network, we observe the adjacency matrix $\Ab$ of an undirected graph without loops and the feature matrix $\Yb\in\mathbb R^{n\times p}$. Let $\gamma_n\coloneqq p/n$. Our results hold uniformly over $\gamma_n$ in any fixed compact subinterval of $(0,\infty)$.

In the contextual stochastic block model (CSBM; \citealp{deshpande,lusen}), vertices in the same community share a common feature mean. Degree correction \citep{liDC} allows their edge propensities to vary, but the feature loading remains constant.

We introduce the \emph{heterogeneous contextual stochastic block model} (HCSBM), an extension of the CSBM in which each vertex $i$ has an edge propensity $a_i\in\{a^{(1)},\ldots,a^{(\ell)}\}$, a squared feature loading $b_i\in[0,2]$ and a community label $z_i\in\{-1,1\}$, where $0<a^{(1)}<\cdots<a^{(\ell)}$ and $\ell\ge2$.

We draw $(a_i,b_i)\overset{\mathrm{i.i.d.}}{\sim}v$ and, independently of these pairs, $z_i\overset{\mathrm{i.i.d.}}{\sim}\operatorname{Unif}\{-1,1\}$. To identify the scales of $a$ and $b$, we impose $\E[a]=\E[b]=1$ for $(a,b)\sim v$, so $C_{ab}=\E[ab]-1$.

\paragraph{Graph.}
Let $D>0$ denote the limiting expected degree and let $\tau$ be the graph interaction, with $0<|\tau|<1$.
Given the pairs and labels, the edge indicators $A_{ij}$ for $i<j$ are independent with
\begin{equation}\label{eq:graph}
 \Pr(A_{ij}=1\mid \ab,\bb,\zb)=\frac{Da_i a_j}{n}(1+\tau z_i z_j),
\end{equation}
where $\ab,\bb,\zb$ are the vectors of edge propensities, squared feature loadings and community labels, respectively.
For given edge propensities, vertices in the same community are more likely to connect than vertices in different communities when $\tau>0$ (\emph{assortative} network) and less likely to connect when $\tau<0$ (\emph{disassortative} network).

\paragraph{Features.}
The vertices in a network share a direction $\wb\sim\mathcal N(0,\Ib_p)$, along which vertex $i$ has signed loading $x_i\coloneqq z_i\sqrt{b_i}$. We draw a noise matrix $\Zb\in\mathbb R^{n\times p}$ with $Z_{ij}\overset{\mathrm{i.i.d.}}{\sim}\mathcal N(0,1)$ so that $(\ab,\bb,\zb,\Ab)$, $\wb$ and $\Zb$ are mutually independent. For feature strength $\nu>0$, $N\coloneqq \sqrt{np}$ and $\xb\coloneqq (x_i)_{i=1}^n$, the feature matrix is
\begin{equation}\label{eq:features}
 \Yb=\sqrt{\nu/N}\,\xb \wb^\top+\Zb.
\end{equation}
We call $\E[\Yb\mid \xb,\wb]=\sqrt{\nu/N}\,\xb \wb^\top$ the \emph{feature signal}. Given $b_i$, the expected squared norm of row $i$ of the feature signal is $\nu\sqrt{\gamma_n}\,b_i$. Since $\E[b]=1$, $b_i$ measures the strength of this signal relative to the population average.

The networks share the population parameter $\theta\coloneqq (D,\tau,\nu,v)$, but we draw a new direction $\wb$ independently for each network. In the school example, the activities that distinguish social groups may therefore differ from one school to another.

\subsection{Community recovery boundary}\label{sec:boundary}
\paragraph{Community recovery.}
Suppose that we observe one network and know $\theta$. For the graph alone, define $B\coloneqq D\tau^2\E[a^2]$. The community recovery threshold, known as the \emph{Kesten--Stigum threshold}, is $B=1$ \citep{glmUpper,glmLower}. We assume $B<1$, so the graph alone does not allow us to classify vertices asymptotically better than random guessing. We seek to determine how informative the features must be to improve upon random guessing.

Since the community labels are interchangeable, we measure agreement between $\widehat \zb\in\{-1,1\}^n$ and $\zb$ by the \emph{absolute overlap} $\operatorname{ov}(\widehat \zb,\zb)\coloneqq |\widehat \zb^\top\zb|/n$.
After choosing the better of the two label assignments, the proportion of correctly classified vertices is $\frac12\bigl(1+\operatorname{ov}(\widehat \zb,\zb)\bigr)$.

\paragraph{Recovery parameter.}
The graph helps us interpret the features in two ways. A vertex's degree can indicate how strongly its features reflect its community. Moreover, vertices connected by a path have correlated labels, so the features of one vertex can help us classify the other.

For the limiting degree $K\mid(a,b)\sim\operatorname{Pois}(Da)$, the contributions of individual vertices and paths depend respectively on the conditional means
\[
 q(k)\coloneqq \E[b\mid K=k],\qquad r(k)\coloneqq \E[\sqrt b\mid K=k],\qquad k\ge0.
\]
The degree probabilities at a uniformly sampled vertex and at a uniformly sampled edge end are respectively
\[
 \varpi_k\coloneqq \Pr(K=k),\qquad \varpi_k^*\coloneqq \frac{k\varpi_k}{D},\qquad k\ge0.
\]
Combining the contributions of individual vertices and paths, we define the \emph{recovery parameter}
\begin{equation}\label{eq:level}
 \lambda\coloneqq \nu^2\Phi,\qquad
 \Phi\coloneqq \underbrace{\|q\|_\varpi^2}_{\text{individual vertices}}
 +\underbrace{\frac{D\tau^2}{1-B}\|r\|_{\varpi^*}^4}_{\text{paths}},
\end{equation}
where, for a probability distribution $\mu$ on the nonnegative integers, $\|f\|_\mu^2\coloneqq \sum_{k\ge0}\mu_k f(k)^2$.

We allow $\theta$ to vary with $n$, with $D$ and the edge propensities bounded above and away from zero and $0<\tau_-\le|\tau|\le\tau_+<1$ for fixed bounds.
To keep the graph uniformly below its recovery threshold, we require $B\le B_0$ for a fixed $B_0<1$.

\begin{proposition}\phantomsection\label{pr:recovery}
Suppose that we observe one network from the HCSBM with known parameter $\theta$ and $B<1$.

(i) If $\lambda\le1+o(1)$, then for every estimator $\widehat \zb\in\{-1,1\}^n$, we have $ \E_\theta[\operatorname{ov}(\widehat \zb,\zb)]\to0$.

(ii) For every fixed $\theta$ with $\lambda>1$, there exist an estimator $\widehat \zb\in\{-1,1\}^n$ and a constant $c>0$ such that $ \Pr_\theta\bigl(\operatorname{ov}(\widehat \zb,\zb)\ge c\bigr)\to1$.
\end{proposition}

Thus, the recovery threshold for $\lambda$ is one. The corresponding \emph{recovery boundary} consists of the population parameters satisfying $\nu=\nu_c$, where $\nu_c\coloneqq\Phi^{-1/2}$. For $a=b=1$, we recover the boundary $D\tau^2+\nu^2=1$ of the CSBM \citep{deshpande,lusen}. We prove Proposition~\ref{pr:recovery} in Appendix~\ref{lik:sign-section}.

\subsection{Parameter space and free coordinates}\label{sec:class}
\paragraph{Class of population laws.}
Changing the dependence between $a$ and $b$ can change both $C_{ab}$ and $\nu_c$. To compare populations at the same recovery parameter $\lambda$, we set $\nu=\sqrt\lambda\,\nu_c$ for each law.
To study estimation near the recovery boundary, we allow $\lambda$ to vary with $n$ in a fixed compact subinterval of $(0,\infty)$ containing one in its interior.

Let $\pib$ be the probability vector with entries $\pi_i\coloneqq \Pr(a=a^{(i)})$ for $1\le i\le\ell$.
To estimate $D$ and the propensity distribution uniformly from the observed degrees, we restrict $(D,(a^{(i)})_i,\pib)$ to a nonempty compact set with positive lower bounds on the successive gaps $a^{(i+1)}-a^{(i)}$ and the probabilities $\pi_i$.

For each such choice of $D$ and propensity distribution, we let $|\tau|$ vary over a closed interval of positive length satisfying the bounds of Section~\ref{sec:boundary}.
To allow general dependence between $a$ and $b$, we leave the conditional distributions of $b$ given $a$ unrestricted subject to the assumptions of Section~\ref{sec:features}.
Let $\Theta_\lambda$ be the resulting class of population laws at $\lambda$.

\paragraph{Known parameters.}
The learner knows the family of classes $(\Theta_\lambda)_\lambda$.
To assess how knowledge of population parameters affects the number of networks required, we allow the learner to know any subset of
\begin{equation}\label{eq:given}
 \tau,\qquad \nu,\qquad \bar r\coloneqq \E[\sqrt b].
\end{equation}

\paragraph{Free coordinates.}
Let us count how many coordinates remain free at the recovery boundary for a given $D$ and propensity distribution, depending on which parameters in \eqref{eq:given} are known.

To determine which aspects of the conditional distribution of $b$ given $a$ matter for covariance estimation, consider the vectors with entries
\[
 q_a(i)\coloneqq \E[b\mid a=a^{(i)}],\qquad r_a(i)\coloneqq \E[\sqrt b\mid a=a^{(i)}],\qquad 1\le i\le\ell.
\]
For the given propensity distribution, $C_{ab}=\sum_{i=1}^\ell\pi_i a^{(i)}q_a(i)-1$ depends on $\qb_a$ alone, whereas the boundary constraint $\lambda=1$ involves both vectors through $\Phi$.

The vectors $\qb_a$ and $\rb_a$ contribute $2\ell$ coordinates. Let $u$ be the number of unknown parameters among $\tau,\nu,\bar r$. Including these parameters, we have $2\ell+u$ coordinates subject to the three constraints
\[
 \pib^\top \qb_a=1,\qquad \pib^\top \rb_a=\bar r,\qquad \Phi=\nu^{-2}.
\]
The maximum number of free coordinates is
\begin{equation}\label{eq:dimension}
 d\coloneqq 2\ell-3+u.
\end{equation}

\section{Main results}\label{sec:main}

\subsection{Minimum number of networks at the boundary}

Although $C_{ab}$ depends on $\qb_a$ alone for a given propensity distribution, the number of networks we need to estimate it depends on all $d$ free coordinates.

\begin{theorem}\phantomsection\label{th:count}
Let $\lambda=1$ and let $m$ be fixed.
\begin{enumerate}
\item[(i)] If $m\ge2d$, then there exists an estimator $\widehat C$ such that, for every $\epsilon>0$,
\[
 \sup_{\theta\in\Theta_1}\Pr_\theta(|\widehat C-C_{ab}|>\epsilon)\to0.
\]
\item[(ii)] If $m<2d$, then there exists a fixed prior $\Pi$ on $\Theta_1$ such that, for every $\epsilon_n\downarrow0$,
\[
 \sup_{\widehat C}\int
 \Pr_\theta(|\widehat C-C_{ab}|\le\epsilon_n)\,d\Pi(\theta)\longrightarrow0.
\]

\end{enumerate}
\end{theorem}

Thus, the minimum number of independent networks needed to estimate $C_{ab}$ consistently and uniformly at the recovery boundary is $2d=2(2\ell-3+u)$.
Each additional propensity value increases this minimum by four, whereas each additional unknown parameter in \eqref{eq:given} increases it by two.
For example, with $\ell=2$ propensity values, knowing all three parameters reduces the minimum from eight networks to two.

One might attribute the need for several networks to uncertainty about the marginal distributions of $a$ and $b$.
Yet when $\bar r$ is known, we can choose $\Pi$ in part~(ii) so that all laws in its support share both marginal distributions and have negative covariance.
Even if we know both marginals and the sign of $C_{ab}$, every estimator based on fewer than $2d$ networks is inconsistent at $\Pi$-almost every law.

Another possible explanation is that a single network cannot distinguish some pairs of laws with different covariances.
The following proposition rules out this possibility.

\begin{proposition}\phantomsection\label{pr:pair}
For every fixed pair of laws in $\Theta_1$ with different covariances, there exists a test based on one network for which both error probabilities tend to zero.
\end{proposition}

\subsection{Estimation error with \texorpdfstring{$2d$}{2d} networks}

With $2d$ networks, we can meet any fixed error tolerance uniformly as $n$ grows. To determine how fast the tolerance can decrease, we consider the minimax probability of absolute error greater than $\epsilon>0$,
\[
 P_{n,m}(\epsilon;\lambda)\coloneqq \inf_{\widehat C}\sup_{\theta\in\Theta_\lambda}
 \Pr_\theta\bigl(|\widehat C-C_{ab}|>\epsilon\bigr).
\]

To describe tolerances at and just below the boundary, set
\begin{equation}\label{eq:T}
 T\coloneqq \frac12\log\frac{1}{\max\{1-\lambda,n^{-1/3}\}}.
\end{equation}
For $\lambda\le1$ and $0<\alpha<1$, we then have $e^{-\alpha T}=\max\{n^{-\alpha/6},(1-\lambda)^{\alpha/2}\}$.

\begin{theorem}\phantomsection\label{th:curve}
Let $m=2d$.
\begin{enumerate}
\item[(i)] If $\lambda\le1$ and $\lambda\to1$, then for every fixed $0<\alpha<1$,
\begin{equation}\label{eq:arc}
 \lim_{n\to\infty} P_{n,2d}(e^{-\alpha T};\lambda)
   =\frac{2}{\pi}\arcsin\sqrt{\alpha}.
\end{equation}
For fixed $\ell$, there exists a randomized estimator attaining this limit using polynomially many arithmetic operations.

\item[(ii)] If $\lambda=1$, then there exists a fixed $\epsilon_0>0$ such that
\[
 P_{n,2d}(\epsilon_0;1)\asymp
 \inf_{\widehat C}\sup_{\theta\in\Theta_1}
 \E_\theta[(\widehat C-C_{ab})^2]\asymp\frac{1}{\sqrt{\log n}}.
\]
\end{enumerate}
\end{theorem}

In particular, at the boundary, taking $\alpha=1/2$ in \eqref{eq:arc}, we find that the minimax probability of an absolute error exceeding $n^{-1/12}$ tends to $1/2$. By part~(ii), errors of a fixed magnitude alone account for the order of the mean squared error.

\subsection{Other recovery regimes}

Now, we determine how the number of networks required for uniform consistency changes as we move away from the recovery boundary.

\begin{theorem}\phantomsection\label{th:change}
Assume the conditions of Section~\ref{sec:class}. Let $\rho_n\coloneqq(\log n/n)^{1/3}$.
\begin{enumerate}
\item[(i)] For every fixed $\lambda\in(0,1)$,
\[
 \inf_{\widehat C}\sup_{\theta\in\Theta_\lambda}
 \E_\theta[(\widehat C-C_{ab})^2]\asymp\frac1m
\]
uniformly over $m\ge1$ for all sufficiently large $n$.
\item[(ii)] Suppose $\lambda\to1$ and $\lambda-1\le c_1\rho_n$ for a sufficiently small fixed $c_1>0$.
Then the minimum fixed number of networks for uniformly consistent estimation of $C_{ab}$ over $\Theta_\lambda$ is $2d$.
\pagebreak[2]
\item[(iii)] Let $c_2>0$ be sufficiently large and fixed.
There exist a constant $C>0$ and a randomized estimator $\widehat C$ based only on one network and the HCSBM parameter bounds such that, for $\lambda-1\ge c_2\rho_n$ and every $\theta\in\Theta_\lambda$,
\[
 \Pr_\theta\bigl(|\widehat C-C_{ab}|\le C\sqrt{\rho_n}\bigr)\ge 1-Cn^{-2}.
\]
For fixed $\ell$, this estimator requires polynomially many arithmetic operations.
\end{enumerate}
\end{theorem}

Thus, although Theorem~\ref{th:count} rules out uniformly consistent estimation of $C_{ab}$ from fewer than $2d$ networks at the recovery boundary, increasing the number of vertices can compensate for having fewer networks if the population law moves sufficiently far above the boundary. To illustrate this, suppose we start at $\lambda=1$ and multiply $n$ and $p$ by $1+s$ for some sufficiently small fixed $s>0$. If we keep $(D,\tau,v)$ and the variance $\nu/N$ of each feature signal entry fixed, then $\nu$ increases by a factor of $1+s$ and $\lambda$ becomes $(1+s)^2$. By Theorem~\ref{th:change}(iii), one network then suffices.

\section{Proof ideas}\label{sec:ideas}
In this section, we present the main ideas behind the proofs of Theorems~\ref{th:count} and~\ref{th:curve}(i) at the recovery boundary. We explain why covariance estimation requires two independent networks per free coordinate and how the arcsine law arises at this minimum.

Both arguments rely on comparing candidate population laws. Even when we know the population law, we cannot reliably recover the community labels. We can nevertheless score the candidates using mixed cycles \citep{lusen} because the labels cancel in the expected cycle contributions.

\subsection{Cycle scores}\label{sec:cycle-scores}

\begin{figure}[tbp]
\centering
\begin{tikzpicture}[vertex/.style={circle,draw=black,fill=white,inner sep=0pt,minimum size=17pt,font=\small},
pair/.style={line width=1.2pt,blue!65!black},pathlink/.style={densely dashed,line width=.85pt}]
\foreach \i/\x/\y in {1/-1.45/1.28,2/1.45/1.28,3/2.35/0,4/.9/-1.28,5/-.9/-1.28,6/-2.35/0}
  \node[vertex] (v\i) at (\x,\y) {$\i$};
\draw[pair] (v1)--node[above=2pt] {$Y_{1l_1}Y_{2l_1}$} (v2);
\draw[pair] (v3)--node[below right=1pt] {$Y_{3l_2}Y_{4l_2}$} (v4);
\draw[pair] (v5)--node[below left=1pt] {$Y_{5l_3}Y_{6l_3}$} (v6);
\draw[pathlink] (v2)--(v3) (v4)--(v5) (v6)--(v1);
\end{tikzpicture}
\caption{A cycle of order three, that is, with three feature pairs. Each solid line pairs two vertices in a common feature column. Each dashed line represents a graph path.}\label{fig:cycle}
\end{figure}
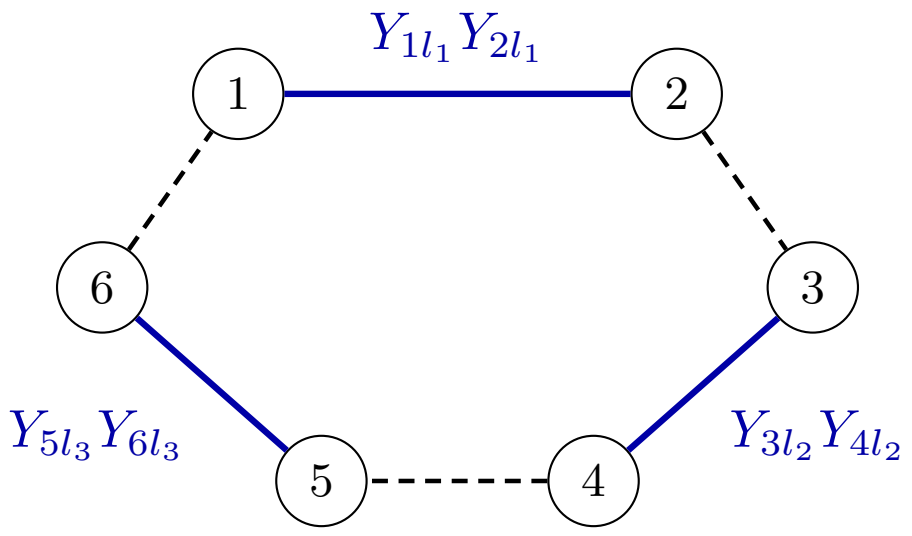

\paragraph{Cancellation of community labels.}
A mixed cycle alternates between feature pairs and graph paths, as illustrated in Figure~\ref{fig:cycle}. For each \emph{feature pair}, we multiply two entries $Y_{il}$ and $Y_{i'l}$ from distinct rows $i\ne i'$ of the same column $l$. For each graph path, we form the product of its edge indicators. We then multiply these contributions around the cycle.

To see why these products are informative, consider first a feature pair. Since the two rows share the direction $\wb$, we have $\E[Y_{il}Y_{i'l}\mid\xb]=(\nu/N)z_i z_{i'}\sqrt{b_i b_{i'}}$. Thus, the feature pairs together contribute one label at each path endpoint. For a path $P$ of length $j\ge1$ from $i$ to $i'$, the edge probabilities in \eqref{eq:graph} give the following factors involving the community labels in the expected cycle product
\[
 z_i z_{i'}\prod_{(u,v)\in P}(1+\tau z_u z_v).
\]
If $(i,k)$ is the first edge, averaging over $z_i$ gives $\E[z_i(1+\tau z_i z_k)\mid z_k]=\tau z_k$. Repeating this calculation along the path leaves $\tau^j z_{i'}^2=\tau^j$. Thus, the community labels cancel while the feature loadings remain.

\paragraph{Comparing population laws.}
For each population law, we summarize how the expected cycle products vary with path lengths and endpoint degrees by a unit vector, which we call the \emph{profile} of the law. Given the limiting degree distribution, the profile determines $C_{ab}$.

To compare a candidate profile $\gb$ with the true profile $\fb$, we construct a statistic $X_k(\gb)$, a weighted sum of the cycle products of order $k\ge3$ in one network, with weights determined by $\gb$. At the recovery boundary, this statistic satisfies two key properties. For another candidate profile $\gb'$, we have
\begin{equation}\label{eq:cycle-moments}
 \begin{aligned}
 \E[X_k(\gb)]
 &\approx \langle\fb,\gb\rangle^k
 =\left(1-\frac{\|\fb-\gb\|^2}{2}\right)^k,\\
 \operatorname{Cov}\bigl(X_k(\gb),X_k(\gb')\bigr)
 &\approx 2k\langle\gb,\gb'\rangle^k.
 \end{aligned}
\end{equation}

In particular, $\E[X_k(\gb)]$ is largest at $\gb = \fb$. As the order increases, even small differences between profiles become apparent in their expected cycle sums. However, by \eqref{eq:cycle-moments}, $\operatorname{Var}(X_k(\gb))\approx 2k$. Since different orders have negligible covariance, we accumulate evidence across orders by weighting each sum by its inverse variance. For a maximum order $M\ge3$, we define the \emph{cycle score}
\[
 S_M(\gb)\coloneqq\sum_{k=3}^M\frac{X_k(\gb)}{2k}.
\]

The mean and variance of $S_M(\fb)$ both grow as $(\log M)/2$, whereas $\E[S_M(\gb)]$ remains bounded for any fixed candidate $\gb$ with a different covariance and the same limiting degree distribution. Thus, the difference between the means grows faster than the standard deviation, allowing us to distinguish the two laws using a single network (Prop.~\ref{pr:pair}).

\subsection{\texorpdfstring{Sufficiency of $2d$ networks}{Sufficiency of 2d networks}}\label{sec:sufficiency}

To establish sufficiency in Theorem~\ref{th:count}(i), we construct an estimator of $C_{ab}$ that searches over increasingly fine grids of candidate profiles. Although the expected cycle score is largest at the true profile, random fluctuations can give another candidate a higher observed score. Finer grids allow us to approximate the true profile more closely, but also increase the number of candidates that could score higher by chance.

\paragraph{Estimation procedure.}
To distinguish increasingly close profiles, we increase the maximum cycle order $M$. Indeed, for a candidate $\gb$ at distance $e^{-h}$ from $\fb$, both the mean of $X_k(\gb)$ and its correlation with $X_k(\fb)$ are approximately $(1-e^{-2h}/2)^k$ by \eqref{eq:cycle-moments}. They fall appreciably below one when $k$ reaches order $e^{2h}$. Thus, at scale $s\ge0$, we use a grid of spacing $e^{-s}$ and take $M\approx e^{2s}$.

Since the expected sum of the cycle scores at the true profile increases with $s$, we center this sum to compare candidates across grids. We define the centered and penalized scores by
\[
 \widetilde S_s(\gb)\coloneqq\sum_{i=1}^{m}S_M^{(i)}(\gb)
 -m\sum_{k=3}^{M}\frac{1}{2k},\qquad Q_s(\gb)\coloneqq\widetilde S_s(\gb)-\operatorname{pen}(s),
\]
where $S_M^{(i)}(\gb)$ is the cycle score in network $i$ and $\operatorname{pen}(s)$ is a logarithmic penalty for searching over scales. We maximize $Q_s(\gb)$ over all grids and estimate $C_{ab}$ by its value at the maximizing candidate.

\paragraph{Number of networks.}
Consider a candidate $\gb$ at distance $e^{-h}$ from the truth on a grid of scale $s>h$. Up to about scale $h$, the cycle sums for $\gb$ and $\fb$ are strongly correlated. Beyond this scale, the candidate accumulates mainly noise while the centering term continues to increase. Thus, $\widetilde S_s(\gb)-\widetilde S_h(\fb)$ has mean approximately $-m(s-h)$ and standard deviation approximately $\sqrt{m(s-h)}$.

For $\widetilde S_s(\gb)$ to exceed $\widetilde S_h(\fb)$, the candidate needs an upward fluctuation of about $\sqrt{m(s-h)}$ standard deviations. The corresponding Gaussian tail contributes an exponential factor $e^{-m(s-h)/2}$. With $d$ free coordinates, the number of candidates at distance of order $e^{-h}$ from $\fb$ is at most a constant times $(e^{-h}/e^{-s})^d$. Combining these two factors gives
\[
 e^{d(s-h)}e^{-m(s-h)/2}=e^{(d-m/2)(s-h)}.
\]
For $m>2d$, this product decays exponentially in $s-h$. For $m=2d$, the exponential factors cancel. The logarithmic penalty then allows us to control all scales simultaneously, so that $Q_s(\gb)-\widetilde S_h(\fb)$ is bounded above in probability uniformly over candidates.

To relate $h$ to the estimation error, recall that $\|\gb-\fb\|=e^{-h}$. With high probability, the covariance estimate $\widehat C(\gb)$ for each candidate satisfies
\begin{equation}\label{eq:profile-error}
 |\widehat C(\gb)-C_{ab}|\le C\left(\|\fb-\gb\|+\sqrt{\frac{\log n}{n}}\right),
\end{equation}
where the second term accounts for estimating the degree distribution. Thus, for candidates whose estimation error exceeds a fixed tolerance, $h$ remains bounded, so their largest penalized score is also bounded above in probability.

By contrast, increasingly fine grids contain candidates arbitrarily close to $\fb$. Searching over multiple scales allows these candidates to exploit increasingly large favorable fluctuations of $\widetilde S_s(\fb)$, which eventually outweigh the logarithmic penalty. Thus, with probability tending to one, the maximizing candidate meets the prescribed tolerance.

\subsection{\texorpdfstring{Necessity of $2d$ networks}{Necessity of 2d networks}}\label{sec:necessity}

In Section~\ref{sec:sufficiency}, we estimate $C_{ab}$ by searching over entire profiles. Since we are interested only in the covariance, we might hope to use fewer networks by combining evidence from profiles with similar covariances. To rule out this possibility, we show that, for $m<2d$, even the best estimator rarely locates $C_{ab}$ within a shrinking tolerance under a suitable prior (Thm.~\ref{th:count}(ii)).

\paragraph{Probability of successful estimation.}
We choose a family of laws with a common limiting degree distribution and place a uniform prior $\Pi$ on a small cube in the $d$ free coordinates, one of which is $C_{ab}$.

For a tolerance $\epsilon>0$, we partition the covariance range into intervals $I$ of length $\epsilon$. Let $\mathbb Q$ be a reference law under which the graph has the same limiting degree distribution and the features are independent standard Gaussian noise, independent of the graph. To combine evidence from laws with $C_{ab}\in I$, we integrate their likelihood ratios relative to $\mathbb Q$ over the corresponding slice of the cube.

We can restrict each likelihood to an event of our choice, provided we account for the probability discarded \citep{berestycki,perry}. Let $\delta$ denote this probability under $\Pi$ and $L_I$ the resulting integral without renormalization. By the Cauchy--Schwarz inequality, every estimator $\widehat C$ satisfies
\begin{equation}\label{eq:success-bound}
 \Pr_\Pi\bigl(|\widehat C-C_{ab}|\le\epsilon\bigr)
 \le\delta+2\left(\sum_I\E_{\mathbb Q}[L_I^2]\right)^{1/2}.
\end{equation}
We exploit this freedom to reduce $\sum_I\E_{\mathbb Q}[L_I^2]$ while keeping $\delta$ arbitrarily small.

\paragraph{Initial bounds.}
Expanding $L_I^2$ gives an integral of products of likelihood ratios over pairs of laws whose covariances belong to $I$. Let $\fb,\fb'$ and $C_{ab},C'_{ab}$ denote the profiles and covariances, respectively, of two laws drawn independently from $\Pi$.

We first restrict each likelihood to typical realizations of the graph and latent variables. For profiles separated by a fixed positive distance, the expected restricted likelihood product is bounded. Since $C_{ab}$ and $C'_{ab}$ are independent and uniformly distributed, $\Pr(|C_{ab}-C'_{ab}|\le\epsilon)=O(\epsilon)$. Thus, separated profiles contribute only $O(\epsilon)$ to the sum in \eqref{eq:success-bound}.

The difficulty lies in nearby profiles. When $\|\fb-\fb'\|$ is of order $e^{-s}$, we bound the expected restricted likelihood product by a constant times $e^s$ per network. However, $\Pr(\|\fb-\fb'\|\le e^{-s})=O(e^{-ds})$. Combining these bounds gives the leading product
\[
 e^{-ds}e^{ms}=e^{(m-d)s}.
\]
This product decays only for $m<d$. To close the gap between $d$ and $2d$, we use residual cycle scores to further restrict the likelihoods by excluding observations that are rare under the individual laws but contribute substantially to their likelihood product.

\paragraph{Residual cycle scores.}
Consider one network and condition on the feature signals $\Mb$ and $\Mb'$ generated under the laws with profiles $\fb$ and $\fb'$, respectively. To identify such observations, we examine the residual $\Yb-\Mb$, which is pure Gaussian noise conditional on $\Mb$.

Let $\ell_{\Mb}$ denote the likelihood ratio of the features given $\Mb$ relative to pure noise. Using Gaussian identities, we have
\[
 \frac{\ell_{\Mb}(\Yb)\ell_{\Mb'}(\Yb)}
      {\E_{\mathbb Q}[\ell_{\Mb}(\Yb)\ell_{\Mb'}(\Yb)]}
 =\ell_{\Mb+\Mb'}(\Yb).
\]
Thus, under the normalized product of the likelihood ratios, $\Yb-\Mb$ has independent Gaussian entries with mean matrix $\Mb'$ and unit variance.

We can therefore use the cycle scores of Section~\ref{sec:cycle-scores} to detect the presence of $\Mb'$ in the residual. In each network, we compute $S_M(\fb)$ from $\Yb-\Mb$ in place of $\Yb$. At each positive search scale $s$, let $N_s$ be the sum of these residual scores over the $m$ networks for $M\approx e^{2s}$. We retain the contribution of the latent signals to the likelihood only if $N_s$ is not unusually high for pure noise at any scale.

\paragraph{Improved bound.}
When $\|\fb-\fb'\|$ is of order $e^{-s}$ and the residual $\Yb-\Mb$ has mean $\Mb'$ in each network, $N_s$ has mean about $ms$ and standard deviation about $\sqrt{ms}$. Thus, a score typical of pure noise lies about $ms/\sqrt{ms}=\sqrt{ms}$ standard deviations below the mean. By the Gaussian tail bound, the restriction therefore retains at most about a fraction $e^{-ms/2}$ of the expected likelihood product, while keeping $\delta$ arbitrarily small. This closes the gap, since
\begin{equation}\label{eq:pair-factor}
 e^{-ds}e^{ms}e^{-ms/2}=e^{(m/2-d)s}
\end{equation}
decays whenever $m<2d$.

This decay, together with the $O(\epsilon)$ contribution from separated profiles, implies by \eqref{eq:success-bound} that the probability of successful estimation tends to zero uniformly over all estimators.

\subsection{\texorpdfstring{Estimation error with $2d$ networks}{Estimation error with 2d networks}}\label{sec:score-error}

With $m=2d$ networks, the attainable tolerance depends on when $\widetilde S_s(\fb)$ reaches its maximum. The later the maximum occurs, the closer a candidate must be to $\fb$ to share its most favorable fluctuations.

\paragraph{Fluctuations across scales.}
At the recovery boundary, we can jointly approximate the centered scores $\widetilde S_s(\fb)$ by Gaussian variables for cycle orders up to $n^{1/3-o(1)}$. Since we use orders up to $M\approx e^{2s}$ at scale $s$, the largest scale in our search is about $T=(\log n)/6$.

By \eqref{eq:cycle-moments}, each order $k$ contributes about $1/(2k)$ to the variance per network. Since different orders have negligible covariance, for $s_1<s_2$, we have
\[
 \operatorname{Var}\bigl(\widetilde S_{s_2}(\fb)-\widetilde S_{s_1}(\fb)\bigr)
 \approx m\sum_{e^{2s_1}<k\le e^{2s_2}}\frac{1}{2k}\approx m(s_2-s_1).
\]
Under the joint Gaussian approximation, increments over disjoint ranges of orders are therefore approximately independent. Thus, for a standard Brownian motion $W$ on $[0,1]$, we have
\[
 \frac{\widetilde S_{uT}(\fb)}{\sqrt{mT}}\approx W(u),\qquad 0\le u\le1.
\]
Since the penalty grows only logarithmically in $T$, it becomes negligible after rescaling by $\sqrt{mT}$.

\paragraph{Upper bound on the probability of error.}
Consider the tolerance $e^{-\alpha T}=n^{-\alpha/6}$ in Theorem~\ref{th:curve}(i), with $0<\alpha<1$. By \eqref{eq:profile-error} and $\sqrt{(\log n)/n}=o(e^{-\alpha T})$, with high probability any candidate whose estimation error exceeds this tolerance must satisfy $\|\gb-\fb\|\gtrsim e^{-\alpha T}$, so that its separation scale satisfies $h\le\alpha T+O(1)$. By Section~\ref{sec:sufficiency}, uniformly over such candidates,
\[
 Q_s(\gb)\le\widetilde S_h(\fb)+O_{\mathbb P}(1)
 \le\max_{s'\le\alpha T+O(1)}\widetilde S_{s'}(\fb)+O_{\mathbb P}(1),
\]
with $h$ capped at $s$. To determine when candidates exceeding the tolerance can be ruled out as maximizers of $Q_s(\gb)$, we compare the Brownian maxima
\[
 M_1\coloneqq\max_{0\le u\le\alpha}W(u),
 \qquad M_2\coloneqq\max_{\alpha\le u\le1}W(u).
\]

After rescaling by $\sqrt{mT}$, candidates exceeding the tolerance score at most $M_1$, whereas candidates sufficiently close to $\fb$ can attain $M_2$, up to negligible errors. Thus, whenever $M_2>M_1$, the search meets the prescribed tolerance with probability tending to one.

\paragraph{Lower bound on the probability of error.}
Conversely, when $M_1>M_2$, we show that even the best estimator rarely meets the tolerance under the prior $\Pi$. For $m=2d$, we have $e^{(m/2-d)s}=1$ in \eqref{eq:pair-factor} at every scale. We therefore need another argument to bound the probability of successful estimation in \eqref{eq:success-bound}.

The key observation is that the same Brownian motion describes the fluctuations of the centered score $\widetilde S_s(\fb)$ and the residual score $N_s$ after rescaling. Consider realizations for which $M_1>r_1>r_2>M_2$, with $r_1,r_2$ fixed. Since $M_1>r_1$, with high probability some candidate $\gb$ attains $\widetilde S_s(\gb)>r_1\sqrt{mT}$ at an early scale $s$. Under $\mathbb Q$, the probability of this event $\mathcal A$ is at most about $e^{-r_1\sqrt{mT}}$. Since $M_2<r_2$, we can restrict the late residual scores to $N_s<r_2\sqrt{mT}$ in the likelihood integrals, bounding $\sum_I\E_{\mathbb Q}[L_I^2]$ by about $e^{r_2\sqrt{mT}}$.

Applying the Cauchy--Schwarz inequality as in \eqref{eq:success-bound}, now on $\mathcal A$, we obtain under the square root the product
\[
 \mathbb Q(\mathcal A)\sum_I\E_{\mathbb Q}[L_I^2]
 \le e^{-(r_1-r_2)\sqrt{mT}+o(\sqrt{mT})}
 \longrightarrow0.
\]
Thus, under $\Pi$, the probability of successful estimation when $M_1>M_2$ tends to zero uniformly over all estimators. Since the worst-case probability of error is at least its prior average, we obtain the matching lower bound.

The event $M_1>M_2$ means that $W$ attains its maximum before time $\alpha$. Combining the two bounds and applying the arcsine law gives \eqref{eq:arc} at the boundary,
\[
 \lim_{n\to\infty}P_{n,2d}(e^{-\alpha T};1)=\Pr(M_1>M_2)=\frac{2}{\pi}\arcsin\sqrt{\alpha}.
\]

\section{Discussion}\label{sec:discussion}

In summary, at the community recovery boundary, increasing the number of vertices in a single network does not suffice for uniformly consistent estimation of $C_{ab}$. The minimum number of independent networks needed is twice the maximum number of free coordinates. With this many networks, the minimax mean squared error decreases only logarithmically with the number of vertices per network.

An interesting question is whether this dependence on the number of free coordinates extends to other latent variable models. As a first step, we consider in Appendix~\ref{sec:groups} a Gaussian factor model with three groups of rows whose factor loadings have group-specific variances. At the recovery boundary of this model, we seek to estimate the difference between two of these variances. We obtain the same relation between the minimum number of independent replicates and the number of free coordinates (Prop.~\ref{pr:matrix}). Future work could focus on identifying the conditions under which this relation holds for more general classes of models.

\label{body:end}
\clearpage
\section*{AI usage}
The author used OpenAI Codex and Anthropic Claude to formulate and investigate the research questions, develop proofs, review the literature and prepare the manuscript. The models were prompted to explore conjectures, construct counterexamples, develop alternative proof strategies and critically assess mathematical arguments. These exchanges contributed to the development of the estimation procedures and lower bounds. AI has also been used to formalize and verify the proofs in Lean~4 and to check that the formal statements match those in the paper. The author takes full responsibility for the content of the paper.

\bibliographystyle{apalike}
\bibliography{references,rep-refs}
\clearpage
\appendix
\section*{Guide to the appendices}\phantomsection\label{proofguide}
In Appendix~\ref{sec:groups}, we determine how many independent matrices are needed for estimation in a Gaussian factor model with three groups of rows. Appendix~\ref{app:common} introduces the profiles, cycle scores and estimation procedure common to both models and defines the restricted likelihoods used in the lower bounds.

\begin{center}
\begin{tabular}{@{}llc@{}}
\toprule
Result & Subject & Proof in Appendix\\
\midrule
Proposition~\ref{pr:recovery} & Community recovery boundary & \ref{lik:sign-section}\\
Theorem~\ref{th:count} & Minimum number of networks & \ref{app:one}\\
Proposition~\ref{pr:pair} & Pairwise testing & \ref{app:pair}\\
Theorem~\ref{th:curve} & Estimation error with $2d$ networks & \ref{app:two}\\
Theorem~\ref{th:change} & Other recovery regimes & \ref{app:three}\\
Proposition~\ref{pr:matrix} & Estimation from independent matrices & \ref{app:matrix}\\
\bottomrule
\end{tabular}
\end{center}

\paragraph{Formal verification.} The accompanying repository provides a correspondence between each numbered result and its formal statement in Lean~4, together with instructions for checking the proofs. For some results, the formal proofs use alternative constructions that establish the same guarantees.

Appendices~\ref{app:infer}--\ref{gr:searchapp} establish the bounds on estimation error at, below and above the recovery boundary. These proofs draw on two sets of calculations. In Appendices~\ref{gr:appendix}--\ref{sc:algorithm}, we construct the path matrices and candidate lists and show how to compare and compute cycle scores. In Appendices~\ref{lik:angle-section}--\ref{lik:resid}, we use residual tests to bound products of likelihoods.

\section{Estimation from independent matrices with Gaussian factors}\label{sec:groups}

Theorem~\ref{th:count} relates the minimum number of independent networks to the number of free coordinates at the recovery boundary. To examine whether this relation is specific to networks, we consider a Gaussian factor model with no graph and three known groups of rows. In this \emph{three-group model}, we estimate the difference between the loading variances of two specified groups.

\paragraph{Gaussian factor model.}
We observe $m$ independent matrices, each with $n$ rows and $p$ columns, where $\gamma_n\coloneqq p/n$ lies in a fixed compact subinterval of $(0,\infty)$. Each group contains $n/3$ rows. All matrices have the same feature strength $\nu>0$ and group loading variances $\qb\coloneqq(q_1,q_2,q_3)\in[0,2]^3$. For each matrix, we independently draw a direction $\wb\sim\mathcal N(0,\Ib_p)$ shared by its rows. For row $i$ in group $g\in\{1,2,3\}$, we draw a loading $x_i\sim\mathcal N(0,q_g)$ along this direction. With $\xb\coloneqq(x_i)_{i=1}^n$ and noise matrix $\Zb\in\mathbb R^{n\times p}$, we observe
\[
 \Yb=\sqrt{\nu/N}\,\xb\wb^\top+\Zb,\qquad N\coloneqq\sqrt{np},
\]
where $Z_{ij}\sim\mathcal N(0,1)$ and all entries of $\xb$, $\wb$ and $\Zb$ are mutually independent.

Since $\sqrt{\nu}\,x_i\sim\mathcal N(0,\nu q_g)$ for row $i$ in group $g$, the observation law depends on $\nu$ and $\qb$ only through the products $\nu q_g$. To identify their scales, we impose $q_1+q_2+q_3=3$. In group $g$, the feature signal $\sqrt{\nu/N}\,x_i\wb^\top$ has expected squared norm $\nu\sqrt{\gamma_n}\,q_g$. Under this normalization, the average across groups is $\nu\sqrt{\gamma_n}$, so $q_g$ measures signal strength relative to this average. Our quantity of interest is $q_1-q_2$, the difference in relative signal strength between the first two groups.

\paragraph{Recovery boundary.}
In the HCSBM, we study covariance estimation at the threshold for recovering the community labels. In the three-group model, the analogous recovery problem is to estimate the direction $\wb$ from one matrix, up to sign. To locate the threshold, suppose that $p/n$ converges and the products $\nu q_g$ are fixed, positive and known. Define
\[
 \lambda\coloneqq\frac{\nu^2}{3}\sum_{g=1}^3q_g^2.
\]
We measure the agreement between an estimated direction $\widehat{\wb}$ and $\wb$ by their squared cosine
\[
 \frac{\langle\widehat{\wb},\wb\rangle^2}
      {\|\widehat{\wb}\|^2\|\wb\|^2}.
\]
By Theorem~4 of \citet{behneReeves}, an estimator for which this quantity converges in probability to a positive constant exists if and only if $\lambda>1$ (Appendix~\ref{app:matrix}).

\paragraph{Free coordinates.}
We investigate the estimation of $q_1-q_2$ at the recovery boundary $\lambda=1$. We assume that the group assignment of each row is known, but the variances $q_g$ and the products $\nu q_g$ are unknown. We consider two cases, depending on whether $\nu$ is known. In both cases, we seek an estimator that is uniformly consistent over all $\nu>0$ and $\qb\in[0,2]^3$ satisfying the normalization and recovery boundary conditions
\[
 q_1+q_2+q_3=3,\qquad q_1^2+q_2^2+q_3^2=3/\nu^2.
\]

When $\nu$ is known, the estimator can restrict the search to the intersection of the plane and the sphere defined by these equations. For $\nu=1$, the plane and sphere meet only at $(1,1,1)$, so the target is zero. For admissible $\nu<1$, they intersect in a circle. For $\nu$ sufficiently close to one from below, the entire circle lies in $[0,2]^3$ and $q_1-q_2$ varies along it. Thus, the maximum number of free coordinates is one.

When $\nu$ is unknown, each point of the plane in $[0,2]^3$ determines its own $\nu$ through the second equation. The variance vector therefore has two free coordinates.

In the following proposition, we show that the relation established in Theorem~\ref{th:count} also holds in the three-group model.

\begin{proposition}\phantomsection\label{pr:matrix}
In the three-group model with $\lambda=1$, the minimum fixed number of independent matrices for uniformly consistent estimation of
$q_1-q_2$ is two if $\nu$ is known and four otherwise.
\end{proposition}

\section{Common definitions and estimation procedure}\label{app:common}

Recall from Section~\ref{sec:features} that $\Yb$ has $n$ rows and $p$ columns, $\gamma_n=p/n$ and $N=\sqrt{np}$. Write $[\gamma_-,\gamma_+]$ for the fixed interval containing $\gamma_n$, with $0<\gamma_-\le\gamma_+<\infty$.
Throughout the proofs, $c,C$ denote positive constants that can change
between occurrences. They may depend on the model bounds, including $\gamma_-,\gamma_+$, on $\ell$, on the number of replicates when fixed and on any stated auxiliary constants.

\paragraph{Bounds on the feature strength.}
For covariance estimation, we use uniform bounds on $\nu$ that follow from the model.
By conditional Jensen's inequality and $\E[b]=1$, we have
\[
 1\le\|q\|_\varpi^2\le\E[b^2],\qquad
 \|r\|_{\varpi^*}^2\le\sum_k\varpi_k^*q(k)=\E[Kb]/D=\E[ab],
\]
where the last equality follows from $\E[K\mid a,b]=Da$.
Since $b^2\le2b$, the Cauchy--Schwarz inequality and \eqref{eq:level} give
\[
 1\le\Phi\le\E[b^2]+\frac{D\tau^2\E[a^2]\E[b^2]}{1-B}
 =\frac{\E[b^2]}{1-B}\le\frac{2}{1-B_0}.
\]
Thus, $\sqrt{(1-B_0)/2}\le\nu_c\le1$. Since $\nu=\sqrt\lambda\,\nu_c$ and $\lambda$ ranges over a compact subinterval of $(0,\infty)$, the feature strength is bounded above and away from zero.
\paragraph{Profiles and scores.}
In the HCSBM, let $\etab\coloneqq (\pib,(Da^{(i)})_i)$ and $\eb\coloneqq (\qb_a,\rb_a,\tau)$, with $\qb_a,\rb_a$ as in Section~\ref{sec:class}. Define $c_g\coloneqq D\E[a^2]$.
For the degree probabilities and conditional means of Section~\ref{sec:boundary}, define the vector $\Rb\coloneqq \Rb_\etab(\eb)$ and its profile $\fb$ by
\begin{equation}\label{eq:profile}
\begin{aligned}
 R_{0,k}&\coloneqq \sqrt{\varpi_k}\,q(k),\qquad k\ge0,\qquad \fb\coloneqq \Rb/\sqrt\Phi,\\
 R_{s,k,l}&\coloneqq \sqrt{Dc_g^{s-1}}\,\tau^s\sqrt{\varpi_k^*\varpi_l^*}\,r(k)r(l),
 \qquad s,k,l\ge1 .
\end{aligned}
\end{equation}
Since $B=c_g\tau^2<1$, summing the squared coordinates over $s$ gives $\|\Rb\|^2=\Phi$ in \eqref{eq:level}.
Given $\etab$, the coordinates for $s=0$ determine $q$. Indeed, $\sum_k\sqrt{\varpi_k}f_{0,k}=\E[b]/\sqrt\Phi=1/\sqrt\Phi$ and $\varpi_k>0$.
Since $\E[Kq(K)]=\E[Kb]=D\E[ab]$, we obtain $C_{ab}=\E[Kq(K)]/D-1$.
In the three-group model of Appendix~\ref{sec:groups}, we use the variance vector $\qb\coloneqq (q_1,q_2,q_3)$ and the profile $\qb/\|\qb\|$ with $\|\qb\|^2\coloneqq \sum_{i=1}^3q_i^2/3$.

A replicate consists of a network with its features in the HCSBM or a matrix in the three-group model. Let $\Yb_i$ denote the feature matrix in replicate $i$. In the HCSBM, let $\Hcb_{i\gb}$ be the normalized path matrix in \eqref{gr:matrix} for candidate profile $\gb$. In the three-group model, let $\Hcb_{i\gb}$ be the diagonal matrix with entry $g_l$ on rows in group $l$.
Let $C_k(\Hb,\Yb)$ be the normalized trace of order $k$ with the Hermite correction in \eqref{sc:orders}. Write $S_M(\Hb,\Yb)$ for the sum of $C_k(\Hb,\Yb)/(2k)$ over $3\le k\le M$. At each integer scale $j\ge1$, define the cycle score
\begin{equation}\label{app:score}
 V_j(\gb)\coloneqq \sum_{i=1}^m S_{4^j}(\Hcb_{i\gb},\Yb_i)
       =\sum_{i=1}^m\sum_{k=3}^{4^j}\frac{C_k(\Hcb_{i\gb},\Yb_i)}{2k}.
\end{equation}

\paragraph{Estimation procedure.}
Recall $T$ from \eqref{eq:T}.
For $s_j\coloneqq j\log 2$ and $t_j\coloneqq m\sum_{k=3}^{4^j}1/(2k)$, the estimator maximizes
\begin{equation}\label{eq:est}
 V_j(\gb)-t_j-10\lceil\log_2(1+j)\rceil
\end{equation}
over lists of candidate profiles $\gb$ at spacings $2^{-j}$ for $1\le j\le J_*$, where $J_*\coloneqq J(\mathcal T)$ and
\begin{equation}\label{inf:horizons}
 J(t)\coloneqq \lfloor(t-t^{1/4})/\log 2\rfloor,\qquad
 \mathcal T\coloneqq (\log 2)\lceil\log_2 n\rceil/6,\qquad J\coloneqq J(T).
\end{equation}
We use $J$ in the analysis. The procedure uses only $J_*$. We also include $j=0$ in the maximization, with $s_0\coloneqq 0$ and $t_0\coloneqq 0$. This choice has objective value zero and returns the estimate zero.

In the HCSBM, let $\widehat C$ be the covariance estimate from this search with the lists of Lemma~\ref{geo:net}. Appendix~\ref{app:infer} specifies the normalization and tie rule.
The search requires neither $\lambda$ nor the tolerance parameter $\alpha$ in Theorem~\ref{th:curve}.

\paragraph{Priors.}
For the lower bound in the HCSBM, let $\Pi$ be the uniform prior on the cube of laws in Lemma~\ref{geo:cube}. We use this prior in Theorem~\ref{th:count}(ii). Let $\Pi_\lambda$ be the law obtained by drawing $(D,\tau,\nu,v)$ from $\Pi$ and replacing $\nu$ by $\sqrt\lambda\,\nu$.
Since $\tau$ varies continuously on the connected cube and $|\tau|\ge\tau_->0$, its sign is constant there. Rescaling $\nu$ preserves this sign. Thus, the learner may know the sign of $\tau$ in every lower bound based on these priors.
In the three-group model, we place a prior on the variance vector $\qb$.

\paragraph{Integration over target intervals.}
In the three-group model, write $\theta\coloneqq (\nu,q_1,q_2,q_3)$. In either model, write $c(\theta)$ for the target and $\Pi$ for the corresponding prior.
Under $\theta$, let $\mathcal D_\theta$ be a measurable event on the observations and latent variables.
We restrict the joint law to this event without renormalizing.
Let $L_\theta$ be the density of the resulting observation measure relative to a common probability measure $\mathbb Q$.
In the HCSBM, we use the product of the reference laws in Appendix~\ref{lik:angle-section} at the common degree law.
In the three-group model, under $\mathbb Q$, all feature entries across the $m$ matrices are independent with law $\mathcal N(0,1)$.
If an estimator is randomized, we include its random draws in the observation. Their conditional distribution given the data is the same under all laws.

Partition the real line into half-open intervals $I$ of length $\epsilon>0$.
Let $L_I\coloneqq \int_{\{c(\theta)\in I\}} L_\theta\,d\Pi(\theta)$.

\section{Proof of Proposition~\ref{pr:recovery}}\label{lik:sign-section}

\begin{namedproof}{Proof of Proposition~\ref{pr:recovery}(i)}
\textit{Step 1. Two sign vectors in the product integral.}
We use the reference law $Q$ of Appendix~\ref{lik:angle-section} and the measure $\mathcal M_{\theta\theta}$ in \eqref{lik:kernel} for two latent draws under the same law. We write $\zb,\zb^\prime$ for the two sign vectors and $|R|$ for the absolute cosine in \eqref{lik:cosine}. For fixed $0<\eta<1$, take the restrictions \eqref{lik:signs} and \eqref{lik:emp} of Lemma~\ref{lik:angle} with $\theta^\prime=\theta$. We show that, for every fixed $\epsilon>0$, there exists $c_\epsilon>0$ such that
\begin{equation}\label{lik:sign-event}
 \int\ind_{\{|\zb^\top \zb'|>n\epsilon\}}\,d\mathcal M_{\theta\theta}\le e^{-c_\epsilon n}.
\end{equation}

For $|R|$ bounded away from zero, $y=\sqrt{p}|R|$ satisfies $y^4/p=p|R|^4\ge cn$. Since $\lambda\le1+o(1)$ and $p\le \gamma_+n$, the positive part of the quadratic term in \eqref{lik:angular} is $o(n)$. Thus, the contribution of these cosines is exponentially small. Let $\beta$ be the coefficient in \eqref{lik:gauss} and let $L_0\coloneqq \sum_i k_i$ be the total degree. For small $|R|$, retain the event in \eqref{lik:sign-event} in the proof of Lemma~\ref{lik:angle}. By the restrictions on both norms and $p/n\le \gamma_+$, we have $|\beta|\le C|R|$. We take $|R|$ small enough that $|\beta|\le1$. In \eqref{lik:hist}, we sum over the at most $L_0+1$ possible values of $h_*$, dropping the constraint that relates $h_*$ to $\omega$ after bounding the pairing expectation. By \eqref{lik:Fbound} and Step~6 of that proof, for each resulting $h$, the exponent from \eqref{lik:pressure}, including the angular density and all errors, is bounded above by
\[
 o(n)-cn(|\beta|-\mu_{|h|})^2.
\]
Let $c_0$ be a positive lower bound on $\mu_h/h$ for positive $h$ in the integration range from Step~5 of the proof of Lemma~\ref{lik:angle}. Choose $h_1>0$ with $(D+1)h_1<\epsilon/4$. Take $|R|$ small enough that $|\beta|\le\min(c_0h_1/2,\epsilon/8)$. Since $\mu_{|h|}\ge c_0|h|$, for $|h|>h_1$, we have $\mu_{|h|}-|\beta|\ge c_0h_1/2$.

Write $V_i\coloneqq \sqrt{b_i}$ and $V_i^\prime\coloneqq \sqrt{b_i^\prime}$. For $|h|\le h_1$, use \eqref{lik:gauss} and \eqref{lik:G}. Conditional on the marks and degrees, the tilted signs $\sigma_i\coloneqq z_i z'_i$ are independent, with means $\tanh(k_i h+\beta V_iV'_i)$. Since $L_0/n\le D+1$ and $V_iV_i'\le2$, the average absolute mean is at most $(L_0/n)h_1+2|\beta|\le\epsilon/2$. By Hoeffding's inequality, the event $\{|\zb^\top \zb'|>n\epsilon\}$ has conditional probability at most $2\exp(-n\epsilon^2/8)$. This bound multiplies the unrestricted sign average in Step~4 of the proof of Lemma~\ref{lik:angle}. It absorbs the $\exp(o(n))$ factor, the sum over the values of $h_*$ and the length of the angle interval, proving \eqref{lik:sign-event}.

\textit{Step 2. Posterior draws.}
In this step, let $\ell$ denote the unrestricted observation density under $\theta$ relative to $Q$. Draw $\zb,\zb'$ and the other latent variables independently from the posterior given the observation $O$. Under $\theta$, the event $\ell(O)<e^{-c_\epsilon n/2}$ has probability at most $e^{-c_\epsilon n/2}$. Averaging the posterior over $O$ recovers the generating law. Hence, the probability that either draw fails the restrictions is at most $2\eta$. On the remaining event, the posterior pair integral averaged over $O$ uses the measure $d\mathcal M_{\theta\theta}/\ell(O)$. Thus, by \eqref{lik:sign-event}, the probability of $|\zb^\top \zb'|>n\epsilon$ is at most $2\eta+2e^{-c_\epsilon n/2}$. Letting $\eta$ decrease to zero gives
\[
 \E_\theta\!\left[\|\E_\theta[\zb \zb^\top/n\mid O]\|_F^2\right]
 =\E_\theta[(\zb^\top \zb'/n)^2]\to0 .
\]
The conditional second moment of $\widehat \zb^\top \zb/n$ is the Frobenius inner product of the posterior matrix with $\widehat \zb\widehat \zb^\top/n$, whose Frobenius norm is one. The Cauchy--Schwarz inequality gives the assertion. Independent randomization and observations from other independent networks do not change this posterior when the law is known.
\end{namedproof}

To estimate the signs when $\lambda>1$, we first show that the absolute cosine between a leading right singular vector of the weighted feature matrix and $\wb$ stays bounded away from zero with high probability. We retain the independent Gaussian laws of $\wb$ and $\Zb$ in Section~\ref{sec:features}. We use a weight matrix $\Kb$ independent of $(\wb,\Zb)$. For a general vector $\xb\in\mathbb R^n$, we write $\Yb=\Zb+\sqrt{\nu/N}\,\xb \wb^\top$, where $N=\sqrt{np}$, $\wb\in\mathbb R^{p}$ and $\Zb$ is an $n\times p$ matrix. We use $\|\cdot\|$ for the Euclidean norm and its induced operator norm.
\begin{lemma}\phantomsection\label{lik:singular}
Let $\nu,A,T>0$ be fixed with $\nu A>\sqrt T$. Let $(\Kb,\xb)$ be independent of $(\wb,\Zb)$, where $\Kb$ is real symmetric. Suppose that $\|\Kb\|$ and $\|\xb\|^2/n$ are bounded by fixed constants with probability tending to one, and that
\begin{equation*}
\xb^\top \Kb \xb/n\ge A-o_P(1),\qquad
\operatorname{tr}(\Kb^2)/n\le T+o_P(1).
\end{equation*}
Let $1/(\nu A)<s_0<1/\sqrt T$ be fixed and set $s\coloneqq \sqrt{\gamma_n}\,s_0$. Let $\Cb\coloneqq \Kb_+$ be the positive part of $\Kb$ and let $\Wb\coloneqq \Cb(\Ib+s\Cb)^{-1}$.
Let $\widehat \wb$ be a top unit right singular vector of $\Wb^{1/2}\Yb$.
Then there exists $c>0$ such that $\Pr(|\widehat \wb^\top \wb|\ge c\|\wb\|)\to1$.

\end{lemma}
\begin{namedproof}{Proof of Lemma~\ref{lik:singular}}

\textit{Step 1. The noise norm.} First, we condition on $(\Kb,\xb)$ satisfying the bounds up to deterministic errors tending to zero. We rotate rows to diagonalize $\Wb$ with eigenvalues $\omega_i$, and rotate columns so that $\wb/\|\wb\|$ is the first coordinate. We keep the notation $\xb$ for the rotated vector. Let $\gb\sim\mathcal N(0,\Ib_n)$ and $\Gb\in\mathbb R^{n\times(p-1)}$ with $G_{ij}\overset{\mathrm{i.i.d.}}{\sim}\mathcal N(0,1)$ be independent. By rotational invariance, the rotated matrix $\Wb^{1/2}\Yb/\sqrt n$ consists of the first column $\vb$ and the remaining $p-1$ columns $\Xb$ given by
\[
 \vb\coloneqq \Wb^{1/2}(\gb+\sqrt{\nu/N}\,\|\wb\|\xb)/\sqrt n,\qquad
 \Xb\coloneqq \Wb^{1/2}\Gb/\sqrt n.
\]
Let $\widetilde\gamma_n\coloneqq (p-1)/n=\gamma_n-1/n$ and
\begin{equation*}
f(y)\coloneqq \widetilde\gamma_n/y+n^{-1}\sum_i \omega_i/(1-y\omega_i),\qquad
t_0\coloneqq f(s)=\widetilde\gamma_n/s+\operatorname{tr}(\Cb)/n,
\end{equation*}
where $y>0$ and $y\omega_i<1$ for every $i$.
Let $\gb_1\sim\mathcal N(0,\Ib_{p-1})$ and $\gb_2\sim\mathcal N(0,\Ib_n)$ be independent. By the Sudakov--Fernique inequality \citep{vershynin},
\begin{equation*}
\E[\|\Xb\|]\le
n^{-1/2}\E\left[\sup_{\|\lb\|=1}
  \left\{\|\Wb^{1/2}\lb\|\|\gb_1\|+\gb_2^\top \Wb^{1/2}\lb\right\}\right]\le\sqrt{t_0}.
\end{equation*}
Indeed, for $\ab\coloneqq \Wb^{1/2}\lb$ and a unit vector $\rb$, we compare $\ab^\top \Gb \rb$ with $\|\ab\|\gb_1^\top \rb+\gb_2^\top \ab$. For two indices, the excess increment variance is $(\|\ab\|-\|\ab'\|)^2+2(\|\ab\|\|\ab'\|-\ab^\top \ab')(1-\rb^\top \rb')\ge0$. For the second bound, we use $\Wb=\Cb(\Ib-s\Wb)$ to bound the second summand by $\sqrt{\gb_2^\top \Cb \gb_2}\sqrt{1-s\|\ab\|^2}$. By the Cauchy--Schwarz inequality, the sum is at most $\sqrt{\|\gb_1\|^2/s+\gb_2^\top \Cb \gb_2}$. We then apply Jensen's inequality. By Gaussian concentration \citep{vershynin} with Lipschitz constant $\sqrt{\|\Wb\|/n}$, we have $\|\Xb\|^2\le t_0+o_P(1)$.

\textit{Step 2. The resolvent.} Let $\delta>0$ be small and fixed, $t\coloneqq t_0+\delta$, $\Rb\coloneqq (t\Ib-\Xb \Xb^\top)^{-1}$ and $m\coloneqq \operatorname{tr}((t\Ib-\Xb^\top \Xb)^{-1})/n$. On $\{\|\Xb\|^2\le t_0+\delta/2\}$, the resolvents have norm at most $2/\delta$. Uniformly in the entries,
\begin{equation}
R_{ii}=\{t(1-\omega_i m)\}^{-1}+o_P(1),\qquad \max_{i\ne j}|R_{ij}|=o_P(1).
\label{lik:resolvent}
\end{equation}
To see this, we delete the $i$th row $\Xb_i$ of $\Xb$ and write $\Xb_{-i}$ for the remaining matrix. By the Schur complement,
\begin{equation*}
R_{ii}^{-1}=t(1-\Xb_i(t\Ib-\Xb_{-i}^\top \Xb_{-i})^{-1}\Xb_i^\top).
\end{equation*}
We condition on the remaining rows with $\|\Xb_{-i}\|^2\le t_0+\delta/2$. Let $\Bb_i\coloneqq (t\Ib-\Xb_{-i}^\top \Xb_{-i})^{-1}$. Then $\|\Bb_i\|\le 2/\delta$ and $\|\Bb_i\|_F^2\le 4(p-1)/\delta^2=O(n)$. The deleted row $\Xb_i$ is independent of $\Bb_i$ and has covariance $\omega_i \Ib_{p-1}/n$. By the Gaussian quadratic form bound \citep{vershynin} and a union bound, simultaneously over deletions,
\[
 \Xb_i\Bb_i\Xb_i^\top=\frac{\omega_i}{n}\operatorname{tr}(\Bb_i)+O_P(\sqrt{\log n/n}).
\]
 Since deleting a row cannot increase the norm, the bound $\|\Xb\|^2\le t_0+\delta/2$ implies $\|\Xb_{-i}\|^2\le t_0+\delta/2$ for every $i$. By interlacing, deleting a row changes the normalized trace by $O(1/n)$. The diagonal inverses are at least $\delta/2$, so the denominators stay positive. The off-diagonal row is $R_{ii}\Xb_i\Xb_{-i}^\top(t\Ib-\Xb_{-i}\Xb_{-i}^\top)^{-1}$. Conditioning on the same remaining rows and applying the Gaussian tail bound to these linear forms gives \eqref{lik:resolvent}. 

For a deterministic vector $\ab$ with $\|\ab\|^2=O(n)$, the off-diagonal part of $\ab^\top \Rb \ab/n$ tends to zero in probability. Indeed, multiplying the rows of $\Xb$ by independent fair signs preserves its law and conjugates $\Rb$ by the diagonal sign matrix. Conditional on $\Rb$, the resulting off-diagonal part has mean zero and variance at most $2\|\ab\|^4\max_{i\ne j}|R_{ij}|^2/n^2$.

Since $\operatorname{tr}(\Rb)/n=m+(1-\widetilde\gamma_n)/t$, taking the trace in \eqref{lik:resolvent} gives
\[
 tm+1-\widetilde\gamma_n
 =\frac1n\sum_i\frac1{1-\omega_i m}+o_P(1)
 =1+\frac mn\sum_i\frac{\omega_i}{1-\omega_i m}+o_P(1).
\]
Since $\gamma_n\ge \gamma_-$ and $t$ is bounded above, $m\ge\widetilde\gamma_n/t$ is bounded away from zero for large $n$. Thus, $t=f(m)+o_P(1)$. The function $f$ is convex on the positive interval before its first pole. Both $s$ and $m$ lie in this interval with probability tending to one. By $\omega_i/(1-s\omega_i)=C_{ii}$, $\operatorname{tr}(\Cb^2)\le\operatorname{tr}(\Kb^2)$ and $s=\sqrt{\gamma_n}\,s_0$,
\[
 f'(s)=-\frac{\widetilde\gamma_n}{s^2}+\frac{\operatorname{tr}(\Cb^2)}n
 \le -\frac{1-1/p}{s_0^2}+T+o_P(1).
\]
Since $s_0<1/\sqrt T$, we have $f'(s)\le-c$ for some fixed $c>0$ with probability tending to one. By $f(m)\ge f(s)+f'(s)(m-s)$ and $f(m)-f(s)=\delta+o_P(1)$, we obtain $m\ge s-O(\delta)-o_P(1)$.

\textit{Step 3. The singular vector.}
Let $h_n\coloneqq \nu\sqrt{\gamma_n}$. Since $\|\wb\|^2/p\to1$ in probability and $\gamma_n\le \gamma_+$, we have $\nu\|\wb\|^2/N=h_n+o_P(1)$. On $\{\|\Rb\|\le2/\delta,\ \|\wb\|^2\le2p\}$, the matrix $\Wb^{1/2}\Rb \Wb^{1/2}$ has bounded norm and $\nu\|\wb\|^2\|\xb\|^2/N=O(n)$. Thus, conditional on $\Rb,\wb$, the quadratic and linear terms in $\gb$ in the expansion of $\vb^\top \Rb \vb$ each have variance $O(1/n)$. For the term quadratic in $\xb$, we apply Step~2 with $\ab=\Wb^{1/2}\xb$. Since $\omega_i/(1-y\omega_i)$ is increasing with derivative at most $C_{ii}^2$ for $0<y\le s$, by \eqref{lik:resolvent} and $m\ge s-O(\delta)-o_P(1)$,
\begin{align*}
 \vb^\top \Rb \vb
 &=\frac1{nt}\sum_i(1+h_n x_i^2)\frac{\omega_i}{1-\omega_i m}+o_P(1)\\
 &\ge\frac{\operatorname{tr}(\Cb)/n+h_n \xb^\top \Cb \xb/n}{t}-O(\delta)-o_P(1).
\end{align*}
By $\xb^\top \Cb \xb\ge \xb^\top \Kb \xb$ and the choice of $s_0$, the numerator exceeds $t_0$ by at least
\[
 h_n A-\frac{\widetilde\gamma_n}{s}-o_P(1)
 \ge \sqrt{\gamma_n}(\nu A-1/s_0)-o_P(1).
\]
Since $\gamma_n\ge \gamma_-$ and $t_0$ is bounded above and away from zero, for sufficiently small fixed $\delta$, we have $\vb^\top \Rb \vb>1$ with probability tending to one. Hence,
\[
 (\Rb \vb)^\top(\Xb \Xb^\top+\vb \vb^\top-t\Ib)(\Rb \vb)=(\vb^\top \Rb \vb)(\vb^\top \Rb \vb-1)>0.
\]
Thus, the top eigenvalue of $\Xb \Xb^\top+\vb \vb^\top$ exceeds $t$. By interlacing, the next eigenvalue is at most $\|\Xb\|^2$. For a top unit eigenvector $\lb$, we therefore have $|\lb^\top \vb|^2\ge t-\|\Xb\|^2\ge\delta/2$. The squared first coordinate of the right singular vector is $|\lb^\top \vb|^2/\|[\vb,\Xb]\|^2$. Since $\|[\vb,\Xb]\|^2\le\|\vb\|^2+\|\Xb\|^2$ is bounded by a fixed constant with probability tending to one, this proves the claim.

\end{namedproof}

\begin{namedproof}{Proof of Proposition~\ref{pr:recovery}(ii)}
\textit{Step 1. Estimating the feature direction.}
Choose $\lambda^{-1/2}<\alpha<1$. Draw an independent $n\times p$ matrix $\Gb$ with $G_{ij}\overset{\mathrm{i.i.d.}}{\sim}\mathcal N(0,1)$ and form
\[
 \Yb_1\coloneqq \sqrt\alpha\,\Yb+\sqrt{1-\alpha}\,\Gb,\qquad
 \Yb_2\coloneqq \sqrt{1-\alpha}\,\Yb-\sqrt\alpha\,\Gb .
\]
Since the transformation is orthogonal, conditional on the latent variables, graph and auxiliary draws, the two noise matrices are independent standard Gaussian matrices.
Conditional on $\xb,\wb$, the means of $\Yb_1$ and $\Yb_2$ are $\sqrt{\alpha\nu/N}\,\xb \wb^\top$ and $\sqrt{(1-\alpha)\nu/N}\,\xb \wb^\top$, respectively.
Thus, $\Yb_1$ has recovery parameter $\alpha^2\lambda>1$.

Using the known law and all vertices, form $\Hcb$ in \eqref{gr:matrix} with auxiliary draws independent of the features given the graph. Since we know the propensity distribution, we use Steps~1 through~5 of the proof of Lemma~\ref{gr:paths} with $\etab^\circ=\etab$. For the fixed law, we may discard propensity values of probability zero. The remaining probabilities and any successive gaps have positive lower bounds. By \eqref{gr:raw}, the normalizing factor $Z_\eb$ at the true profile converges in probability to $\Phi\ge1$. Dividing by $\sqrt{Z_\eb}$ as in \eqref{gr:matrix} gives \eqref{gr:mixed} at this profile. For $L>0$, project the eigenvalues of $\Hcb$ onto $[-L,L]$ to
obtain $\Kb$. Since $|u|\ind_{\{|u|>L\}}\le u^4/L^3$ for every $u\in\mathbb R$, by \eqref{gr:mixed}
with the true profile, we have $\operatorname{tr}(\Kb^2)/n\le1$ and
\[
 \frac{\xb^\top \Kb \xb}{n}\ge\frac{\xb^\top\Hcb \xb}{n}
 -\frac{\|\Hcb^2\xb\|^2}{nL^3}
 \ge\sqrt\Phi-C/L^3-o_P(1).
\]
Choose $L$ fixed and large enough that $1/(\alpha\nu)<A<\sqrt\Phi-C/L^3$
for some $A$. The pair $(\Kb,\xb)$ is independent of $\wb$ and the noise in $\Yb_1$.
Apply Lemma~\ref{lik:singular} to $\Yb_1$ with $\alpha\nu$ in place of $\nu$, $T=1$
and $1/(\alpha\nu A)<s_0<1$. The resulting unit right singular vector $\widehat \wb$
has absolute cosine with $\wb$ bounded away from zero with probability
tending to one.

\textit{Step 2. Predicting the signs.}
Set $\widehat z_i\coloneqq \operatorname{sign}((\Yb_2)_{i\cdot}\widehat \wb)$ for every vertex.
Given the latent variables, graph, auxiliary draws and $\Yb_1$, the products
$z_i\widehat z_i$ are independent with means
\[
 2\Phi_{\mathrm N}\big(\sqrt{(1-\alpha)\nu b_i/N}\,\wb^\top \widehat \wb\big)-1 ,
\]
where $\Phi_{\mathrm N}$ is the standard normal distribution function.
All nonzero means have the same sign. Since
$1=\E[b]\le1/2+(3/2)\Pr(b\ge1/2)$, by the law of large numbers, at least a quarter of the vertices have $b_i\ge1/2$ with probability tending to one.
By Step~1 and $\|\wb\|^2/p\to1$ in probability, there is a fixed $c>0$ such that, with probability tending to one,
\[
 \frac{|\wb^\top \widehat \wb|}{\sqrt N}
 =\gamma_n^{1/4}\frac{\|\wb\|}{\sqrt{p}}\frac{|\wb^\top \widehat \wb|}{\|\wb\|}
 \ge c \gamma_-^{1/4}.
\]
Thus, on these vertices, the absolute conditional means are bounded below by a positive constant. Since the conditional variance of the average is at most $1/n$, Chebyshev's inequality proves the assertion.
\end{namedproof}

\section{Proof of Theorem~\ref{th:count}}\label{app:one}

\paragraph{Upper bound.}
We use the estimator $\widehat C$ of Appendix~\ref{app:common}. The following lemma bounds its probability of error and gives the corresponding bound for the three-group model.

\begin{lemma}\phantomsection\label{shared:upper}
In the HCSBM, take $d$ as in Section~\ref{sec:class}. In the three-group model, let $d\coloneqq 1$ if $\nu$ is known and $d\coloneqq 2$ otherwise. Let $m=2d$.
(i) In the HCSBM, suppose $\lambda\to1$ and $(\lambda-1)_+\le C_1(\log n/n)^{1/3}$ for a fixed $C_1>0$, where $x_+\coloneqq \max\{x,0\}$.
For every fixed $0<\alpha<1$,
\begin{equation}\label{shared:prob}
 \limsup_{n\to\infty}\sup_{\theta\in\Theta_\lambda}
 \Pr_\theta\{|\widehat C-C_{ab}|>e^{-\alpha T}\}
 \le \frac{2}{\pi}\arcsin\sqrt \alpha .
\end{equation}

(ii) In the three-group model of Appendix~\ref{sec:groups}, let $\lambda=1$.
Consider the search that maximizes \eqref{eq:est} with profiles $\qb/\|\qb\|$, diagonal weights and target $q_1-q_2$.
Suppose that the lists are deterministic and contain only admissible profiles. They may depend on $\nu$ when it is known. Assume that $q_1-q_2$ is Lipschitz in the profile.
At each spacing $s\coloneqq 2^{-j}$ with $1\le j\le J_*$, suppose that every admissible profile is within $Cs$ of a list entry and that each ball of radius $R\ge s$ contains at most $C(R/s)^d$ entries.
Then \eqref{shared:prob} holds for every fixed $0<\alpha<1$ with $q_1-q_2$ in place of $C_{ab}$, its estimate in place of $\widehat C$ and the supremum over the three-group model.
\end{lemma}

Appendix~\ref{app:infer} proves Lemma~\ref{shared:upper} and bounds the cost of the search in part~(i).
For fixed $\ell$, the search uses polynomially many real arithmetic operations, comparisons, square roots and random bits.

\paragraph{Lower bound.}
For a tolerance $\epsilon>0$, we use the integrals $L_I$ over intervals of length $\epsilon$ defined in Appendix~\ref{app:common} to bound the probability of successful estimation.

\begin{lemma}\phantomsection\label{app:interval}
For every estimator $\widehat c$ and every observable event $\mathcal A$,
\begin{equation}\label{eq:bins}
 \int\Pr_\theta\{\mathcal A\cap\mathcal D_\theta,\ |\widehat c-c(\theta)|\le\epsilon\}\,d\Pi(\theta)
 \le\left\{4\mathbb Q(\mathcal A)\sum_I\E_{\mathbb Q}[L_I^2]\right\}^{1/2}.
\end{equation}
\end{lemma}

\begin{namedproof}{Proof of Lemma~\ref{app:interval}}
At observation $o$, let $\mathcal I(o)$ contain the intervals meeting
$[\widehat c(o)-\epsilon,\widehat c(o)+\epsilon]$. There are at most four such intervals.
By Tonelli's theorem, then the Cauchy--Schwarz inequality for the sum and the integral, the left side of \eqref{eq:bins} is at most
\[
 \int_{\mathcal A}\sum_{I\in\mathcal I(o)}L_I(o)\,d\mathbb Q(o)
 \le 2\int_{\mathcal A}\left(\sum_I L_I(o)^2\right)^{1/2}d\mathbb Q(o)
 \le 2\left(\mathbb Q(\mathcal A)\sum_I\E_{\mathbb Q}[L_I^2]\right)^{1/2}.
\]
\end{namedproof}

In the following lemma, we take $\epsilon=\epsilon_n$.

\begin{lemma}\phantomsection\label{shared:few}
With $d$ as in Lemma~\ref{shared:upper} for the respective model, let $m<2d$ be fixed.
In the HCSBM, let the prior be $\Pi_\lambda$ and suppose $\lambda\to1$ and $n(\lambda-1)_+^3\le c_0\log n$ for a sufficiently small fixed $c_0>0$.
In the three-group model, let $\lambda=1$ and assume that $q_1-q_2$ has a bounded density under the prior. Suppose also that the prior satisfies \eqref{geo:volume} with $q_1-q_2$ in place of $C_{ab}$ and that $\nu$ is constant on its support if known.
For every fixed $0<\xi<1$ and every
$\epsilon_n\downarrow0$, there are events $\mathcal D_\theta$ with $\int\Pr_\theta(\mathcal D_\theta^c)\,d\Pi(\theta)\le2\xi+o(1)$, where $\Pi$ denotes the prior of the respective model, such that, for intervals $I$ of length $\epsilon_n$,
\begin{equation}\label{shared:small}
 \sum_I \E_{\mathbb Q}[L_I^2]=o(1).
\end{equation}
The constant $c_0$ is independent of $\xi$.
\end{lemma}

Appendix~\ref{app:lower} proves Lemma~\ref{shared:few}.

\begin{namedproof}{Proof of Theorem~\ref{th:count}}
\textit{Step 1. Sufficiency.}
Use the first $2d$ networks. At $\lambda=1$, we have $T=(\log n)/6$.
For every $\epsilon>0$ and every fixed $0<\alpha<1$, eventually
$e^{-\alpha T}<\epsilon$. Thus, by Lemma~\ref{shared:upper},
\[
 \limsup_{n\to\infty}\sup_{\theta\in\Theta_1}
 \Pr_\theta\{|\widehat C-C_{ab}|>\epsilon\}
 \le \frac{2}{\pi}\arcsin\sqrt \alpha .
\]
The estimator is the same for every $\alpha$. Letting $\alpha$ decrease to zero proves (i).

\textit{Step 2. Necessity.}
Let $\epsilon_n\downarrow0$ and $0<\xi<1$. For $m<2d$, use Lemma~\ref{shared:few} at $\lambda=1$.
By \eqref{eq:bins} on the whole observation space and \eqref{shared:small}, for every estimator $\widehat C$,
the prior probability of $|\widehat C-C_{ab}|\le\epsilon_n$ is at most
\[
 2\xi+o(1)+2\left(\sum_I\E_{\mathbb Q}[L_I^2]\right)^{1/2}=2\xi+o(1)
\]
uniformly over estimators. Letting $\xi$ decrease to zero proves (ii).
We now verify the properties of $\Pi$ stated after Theorem~\ref{th:count}. By Lemma~\ref{geo:cube}, every covariance on the cube is negative.
The laws in the cube share $D$, the propensity distribution, the values of the known parameters
and, when $\bar r$ is known, the marginal law of $b$.
Since these quantities are constant on the support of $\Pi$, giving them to the learner leaves the bound unchanged.

Finally, we show that no sequence of estimators is consistent at every law in a set of positive $\Pi$-probability. Suppose, to the contrary, that a sequence of estimators $\widehat C_n$ is consistent at every law in a measurable set $\mathcal A\subseteq\Theta_1$ with $\Pi(\mathcal A)>0$. For each integer $k\ge1$, we apply the dominated convergence theorem to obtain
\[
 \int_{\mathcal A} \Pr_\theta(|\widehat C_n-C_{ab}|\le 1/k)\,d\Pi(\theta)
 \longrightarrow \Pi(\mathcal A).
\]
We can therefore choose strictly increasing integers $n_k$ such that the integral is at least $\Pi(\mathcal A)/2$ for all $n\ge n_k$. For $n_k\le n<n_{k+1}$, let $\epsilon_n\coloneqq 1/k$, with $\epsilon_n\coloneqq 1$ for $n<n_1$. Then $\epsilon_n\downarrow0$, yet the probability of success under $\Pi$ is at least $\Pi(\mathcal A)/2$ for all $n\ge n_1$, contradicting part~(ii).

\end{namedproof}

\section{Proof of Proposition~\ref{pr:pair}}\label{app:pair}

\begin{namedproof}{Proof of Proposition~\ref{pr:pair}}
Let $\theta_1,\theta_2\in\Theta_1$ have different covariances.
For $i=1,2$, let $\etab_i$ and $\fb_i$ be the degree parameter $\etab=(\pib,(Da^{(j)})_j)$ and the profile in \eqref{eq:profile} under $\theta_i$.

\textit{Case 1. $\etab_1\ne\etab_2$.}
We choose the law whose degree parameter is closer to the estimator $\widehat\etab$ of Lemma~\ref{gr:fit}, breaking ties in favor of $\theta_1$.
Under $\theta_i$, an error requires
$\|\widehat\etab-\etab_i\|\ge\|\etab_1-\etab_2\|/2$.
The right side is fixed and positive. By \eqref{gr:fitprob}, both error probabilities tend to zero.

\textit{Case 2. $\etab_1=\etab_2$.}
Given the common $\etab$, the calculation following \eqref{eq:profile} shows that the coordinates of $\fb_i$ for paths of length zero determine $q(k)$ and hence $C_{ab}=\E[Kq(K)]/D-1$.
Thus, $\fb_1\ne \fb_2$.
By Lemma~\ref{geo:inverse} and the Cauchy--Schwarz inequality for distinct unit vectors,
$0<\langle \fb_1,\fb_2\rangle<1$.

We use $m=1$ and $J$ from \eqref{inf:horizons} with $T=(\log n)/6$.
Let $M\coloneqq 4^J$ and $t_J\coloneqq \sum_{k=3}^M(2k)^{-1}$.
We use the common $\etab$ for centering and the first law for the candidate in \eqref{gr:matrix}.
Write $\Hcb_{\fb_1}$ for this matrix and use it in \eqref{app:score} to compute $V_J(\fb_1)$.
We choose $\theta_1$ if $V_J(\fb_1)>t_J/2$ and $\theta_2$ otherwise.
If normalization fails, that is, if the divisor $Z_\eb$ in \eqref{gr:matrix} is not positive, we choose $\theta_2$.

Let $\Xb\coloneqq \xb/\sqrt n$ and let $\wb$ be the feature direction.
Under $\theta_i$, $\|\wb\|^2$ has mean $p$ and variance $2p$. Thus, by Chebyshev's inequality,
\[
 \Pr\{|\|\wb\|^2/p-1|>n^{-1/3}\}\le 2n^{2/3}/p=O(n^{-1/3}).
\]
The candidate comes from a fixed law in $\Theta_1$ with the true $\etab$.
Its degree functions $g,h$ in \eqref{gr:matrix} are bounded, its unnormalized profile has positive norm and its interaction satisfies the model bounds.
Thus, by Lemma~\ref{gr:paths} with $\lambda=1$, normalization succeeds and
\[
 \varsigma\coloneqq \nu \Xb^\top\Hcb_{\fb_1}\Xb\,\|\wb\|^2/p
 =\langle \fb_i,\fb_1\rangle+O(n^{-1/3})
\]
on an event of probability tending to one.
On this event, \eqref{gr:mixed} and the bounded loadings give \eqref{sc:hyp} with $L=\log n$.
Let $a\coloneqq Mn^{-1/3}L^2$ as in \eqref{sc:center}. Since $Mn^{-1/3}\le e^{-2T^{1/4}}$, we have $a(\log n)^5=o(1)$.

We condition on all variables except the feature noise $\Zb$.
By Lemma~\ref{sc:score}(i), the conditional mean of $V_J(\fb_1)$ is
$\sum_{k=3}^M\varsigma^k/(2k)$.
Under $\theta_1$, we have $\varsigma=1+O(n^{-1/3})$.
Since $Mn^{-1/3}=o(1)$, the mean value theorem gives $|\varsigma^k-1|\le Ckn^{-1/3}$ for $k\le M$.
Summing with weights $1/(2k)$ gives a conditional mean of $t_J+O(Mn^{-1/3})$.
Under $\theta_2$, there exists a fixed $0<r<1$ such that $|\varsigma|\le r$ for all sufficiently large $n$.
The absolute value of the mean is then at most $\sum_{k=3}^\infty r^k/(2k)$.

Since $\operatorname{tr}(\Hcb_{\fb_1}^2)=n$, \eqref{sc:cov} with $c_{1k}=1$ gives $\Sigma_{11}=t_J$.
By \eqref{sc:mom} with $h=2$ and $v_0=t_J+1$, the conditional variance is $O(t_J+1)$ under either law.
Since $t_J\to\infty$, each conditional mean is eventually at least $t_J/3$ from the threshold on the correct side.
By Chebyshev's inequality, each conditional error probability is $O(1/t_J)$ on the stated event.
Adding the probability of its complement proves that both error probabilities tend to zero.
\end{namedproof}

\section{Proof of Theorem~\ref{th:curve}}\label{app:two}

We express the limiting probability of error through the maxima of a Brownian motion before and after time $\alpha$. The following lemma compares these maxima.

\begin{lemma}\phantomsection\label{app:brownian}
Let $W$ be a standard Brownian motion. For $0<\alpha<1$, define
\[
 M_1\coloneqq \max_{0\le v\le \alpha}W(v),\qquad M_2\coloneqq \max_{\alpha\le v\le1}W(v).
\]
Then $M_1-M_2$ has a continuous distribution and
\begin{equation}\label{eq:max}
 \Pr(M_1>M_2)=\frac{2}{\pi}\arcsin\sqrt \alpha .
\end{equation}
\end{lemma}

\begin{namedproof}{Proof of Lemma~\ref{app:brownian}}
By independent increments and time reversal, the processes
$W(\alpha-t)-W(\alpha)$ for $0\le t\le \alpha$ and $W(\alpha+t)-W(\alpha)$ for $0\le t\le1-\alpha$ are independent standard Brownian motions.
Let $G_1,G_2\overset{\mathrm{i.i.d.}}{\sim}\mathcal N(0,1)$. By the reflection principle,
\[
 (M_1-W(\alpha),M_2-W(\alpha))\ \stackrel{d}{=}\
 (\sqrt \alpha\,|G_1|,\sqrt{1-\alpha}\,|G_2|).
\]
Thus, the difference has a continuous distribution. The angle of $(|G_1|,|G_2|)$ is uniform on $[0,\pi/2]$.
Consequently, $\Pr(M_1>M_2)=(2/\pi)\arctan\sqrt{\alpha/(1-\alpha)}=(2/\pi)\arcsin\sqrt \alpha$.
\end{namedproof}

For $m=2d$, the factor $\exp\{(m/2-d)s_j\}$ in the second moment bound \eqref{inf:sumineq} is one, so this bound alone does not decay at fine spacings.
For the lower bound, we therefore restrict attention to draws on which the maximum of the scores $N_j$ defined below over $s_j$ up to about $\alpha T$ exceeds their maximum over the later scales.
Let $\Pr_{\Pi_\lambda}$ denote probability when we draw $\theta$ from $\Pi_\lambda$ and then the observations and latent variables under $\theta$.
Let $N_0\coloneqq 0$. For $1\le j\le J$, let $N_j$ be the residual score in \eqref{lik:res-scores} at the true profile with the true centering.
If the normalization in \eqref{gr:matrix} fails, we set the scores to zero.

\begin{lemma}\phantomsection\label{shared:early}
Let $m=2d$, $\lambda\le1$, $\lambda\to1$ and $0<\alpha<1$.
Let $l\coloneqq \lfloor(\alpha T-T^{3/4})/\log 2\rfloor$. For fixed $b>0$, define
\[
 \mathcal B_b\coloneqq \left\{\max_{0\le j\le l}N_j>
 \max_{l<j\le J}N_j+b\sqrt{mT}\right\}.
\]
Then
\[
 \sup_{\widehat C}\Pr_{\Pi_\lambda}
 \{\mathcal B_b,\ |\widehat C-C_{ab}|\le e^{-\alpha T}\}\longrightarrow0 .
\]
\end{lemma}

We prove Lemma~\ref{shared:early} in Appendix~\ref{app:lower}.
For the mean squared error, we also need the probability of an error exceeding a fixed tolerance.
The limit in \eqref{eq:arc} for fixed $\alpha>0$ does not determine this probability.
To bound this probability from above, we compare the scores jointly over fewer spacings. Appendix~\ref{app:risk} proves the following bounds.

\begin{lemma}\phantomsection\label{shared:risk}
Let $m=2d$ and $\lambda=1$.

(i) Let $\widehat \gb$ be the profile selected by the shorter search in Appendix~\ref{app:risk-upper} and let $\widehat C$ be its covariance estimate clipped to $[-1,1]$. If all lists are empty, set both estimates to zero. Outside an event of probability $O(n^{-1})$,
$|\widehat C-C_{ab}|\le C(\|\widehat \gb-\fb\|+\sqrt{(\log n)/n})$.
For $0<r\le1$,
\[
 \sup_{\theta\in\Theta_1}\Pr_\theta(\|\widehat \gb-\fb\|>r)
 \le C(1+\log(1/r))/\sqrt T .
\]
(ii) Let $\Pi$ be the uniform prior on the cube of Lemma~\ref{geo:cube}. There are constants $\epsilon_0,c>0$ such that, for all sufficiently
large $n$ and every estimator,
\[
 \int\Pr_\theta(|\widehat C-C_{ab}|>\epsilon_0)\,d\Pi(\theta)
 \ge c/\sqrt T .
\]
\end{lemma}

\begin{namedproof}{Proof of Theorem~\ref{th:curve}}
\textit{Step 1. Shrinking tolerance.}
Since $m=2d$ and $(\lambda-1)_+=0$, Lemma~\ref{shared:upper}(i) gives the upper bound in \eqref{eq:arc}.
Appendix~\ref{app:infer} gives the operation count.
For the reverse inequality, we condition on the graphs, the latent variables and the auxiliary draws $J_v$ used in \eqref{gr:pathsdef}.
By Lemma~\ref{gr:paths}, the weight matrices at the true profile
satisfy \eqref{gr:mixed} with probability tending to one. Subtracting its conditional mean from each feature matrix leaves independent standard normal entries. Hence, Corollary~\ref{sc:path} with $P_0=1$ couples $N_1,\ldots,N_J$, with $J=O(T)$, to the values $W(t_j)$ of a standard Brownian motion $W$ with bounded error except on an event of probability $o(1)$. Since $t_l/(mT)\to \alpha$, $t_J/(mT)\to1$ and
$\max_{1\le j\le J}(t_j-t_{j-1})/(mT)\to0$, by Brownian scaling and continuity, we obtain
\[
 \Pr_{\Pi_\lambda}(\mathcal B_b)\longrightarrow
 \Pr\left\{\max_{0\le v\le \alpha}W(v)>
            \max_{\alpha\le v\le1}W(v)+b\right\}.
\]
By Lemma~\ref{app:brownian}, the difference of the limiting maxima has a continuous distribution. By Lemma~\ref{shared:early},
the prior probability of error is at least
$\Pr_{\Pi_\lambda}(\mathcal B_b)-o(1)$ for every estimator.
Letting $b$ decrease to zero and applying \eqref{eq:max}, we obtain
\[
 \liminf_{n\to\infty}\inf_{\widehat C}
 \Pr_{\Pi_\lambda}(|\widehat C-C_{ab}|>e^{-\alpha T})
 \ge \frac{2}{\pi}\arcsin\sqrt{\alpha}.
\]
For each estimator, the prior average is at most its worst probability of error.
Thus, the infimum over estimators of the prior probability of error is at most $P_{n,2d}(e^{-\alpha T};\lambda)$, and both quantities converge to the value in \eqref{eq:arc}.

\textit{Step 2. Fixed tolerance and mean squared error.}
At $\lambda=1$, the distance $\|\widehat \gb-\fb\|$ is at most two. We
integrate the tail bound in Lemma~\ref{shared:risk}(i) against $2r\,dr$ on $(0,1]$ and use the
bound at $r=1$ on $(1,2]$. Since $\int_0^1 r\log(1/r)\,dr=1/4$,
$\sup_{\theta\in\Theta_1}\E_\theta[\|\widehat \gb-\fb\|^2]=O(T^{-1/2})$. Clipping bounds the squared
estimation error by four on the exceptional event. Thus,
\[
 \sup_{\theta\in\Theta_1}\E_\theta[(\widehat C-C_{ab})^2]
 \le C\{T^{-1/2}+(\log n)/n+n^{-1}\}.
\]
Let $\epsilon_0,c>0$ be as in Lemma~\ref{shared:risk}(ii). For every estimator, the worst probability of error is at least its average under $\Pi$. Thus, by the lemma and Markov's inequality,
\[
 \frac{c\epsilon_0^2}{\sqrt T}
 \le \epsilon_0^2 P_{n,2d}(\epsilon_0;1)
 \le \inf_{\widehat C}\sup_{\theta\in\Theta_1}
 \E_\theta[(\widehat C-C_{ab})^2].
\]
Since $T=(\log n)/6$ and $\epsilon_0$ is fixed, the upper bound on the mean squared error gives both rates in part~(ii).
\end{namedproof}

\section{Proof of Theorem~\ref{th:change}}\label{app:three}

The bounds of Appendix~\ref{app:one} apply for $\lambda$ near one. We first give the
two estimates needed on either side of that range.

\begin{lemma}\phantomsection\label{shared:tv}
For each fixed $0<\lambda<1$, there exists a segment of laws in $\Theta_\lambda$ indexed by $s$ in a fixed interval of positive length.
All laws agree on the known parameters and satisfy $C_{ab}(s)=C_*-s$ for a common $C_*$.
The observation laws $P_s^{(m)}$ of $m$ networks satisfy
\[
 \TV(P_s^{(m)},P_t^{(m)})\le C\sqrt m\,|s-t|
\]
for all $s,t$ in the interval, all $m\ge1$ and all sufficiently large $n$, where $\TV$ denotes the total variation distance.
The constant and the interval may depend on $\lambda$.
\end{lemma}

Appendix~\ref{app:deficit} proves Lemma~\ref{shared:tv} by bounding the Fisher information along this segment.
To estimate $C_{ab}$ from one network, we attenuate the features so that the recovery parameter becomes $\sigma\lambda$ at level $\sigma\in(0,1]$. We test profiles in increasing order of $\sigma$ and use the first accepted profile to estimate $C_{ab}$. The search in Appendix~\ref{gr:searchapp} uses only the observed network and the model bounds.

\begin{lemma}\phantomsection\label{shared:trial}
For $c_2$ as in Theorem~\ref{th:change}(iii), let $\rho\coloneqq c_2\rho_n$. If $\lambda-1\ge\rho$, then with probability at least $1-Cn^{-2}$, the search in Appendix~\ref{gr:searchapp} accepts a candidate, and the first accepted profile is at distance less than $2\sqrt\rho$ from the true profile.
\end{lemma}

Appendix~\ref{gr:searchapp} proves Lemma~\ref{shared:trial} and bounds the cost of the procedure.
For fixed $\ell$, the procedure uses polynomially many real arithmetic operations, comparisons, square roots, random bits and standard Gaussian draws.

\begin{namedproof}{Proof of Theorem~\ref{th:change}}
\textit{Step 1. Fixed $\lambda<1$.}
Since $m$ can grow arbitrarily fast, we use moment equations that hold
at every $n\ge2$.
Write $k_i$ for the degree of vertex $i$, $\Yb_{i\cdot}$ for its feature
row and $C_{ab}=\E[ab]-1$ for the target. In one network, define
\[
 \mathcal E_i\coloneqq \|\Yb_{i\cdot}\|^2-p,\qquad
 T_0\coloneqq \frac1n\sum_i \mathcal E_i,\quad T_1\coloneqq \frac1{n-1}\sum_i k_i\mathcal E_i,\quad
 T_D\coloneqq \frac1{n-1}\sum_i k_i .
\]
Conditional on the graph, the pairs $(a_i,b_i)$, the signs and the direction $\wb$, the variables $\mathcal E_i$ are
independent. Their means are $\nu b_i\|\wb\|^2/N$ and their variances
are $2p+4\nu b_i\|\wb\|^2/N$. The degrees have bounded second moments
since each conditional edge probability is at most $C/n$ and
distinct edges are conditionally independent. Also,
$\E[k_i\mid a_i,b_i]=(1-1/n)Da_i$. Since $\E[\|\wb\|^2]=p$ and $p/N=\sqrt{\gamma_n}$, we obtain
\begin{equation}\label{df:means}
 \E[(T_0,T_1,T_D)]=(\nu\sqrt{\gamma_n},D\nu\sqrt{\gamma_n}(1+C_{ab}),D),\qquad
 \E[T_0^2+T_1^2+T_D^2]\le C.
\end{equation}
Indeed, summing the row variances with squared weights bounds the expected conditional variances by $C(p+1)/n=O(1)$. For the conditional means,
we use $\E[\|\wb\|^4/p^2]=1+2/p$, independence of $\wb$ and the graph,
and $\E[(\sum_i k_i)^2]\le n\sum_i\E[k_i^2]$.

Average each statistic over the $m$ networks, then project each average
onto a bounded interval containing its mean under every admissible law.
The intervals for $T_0,T_D$ have strictly positive lower endpoints.
Write $\overline T_0,\overline T_1,\overline T_D$ for these projections.
By \eqref{df:means}, independence across networks and the Lipschitz
bound for the ratio on these intervals, the estimator
$\overline T_1/(\overline T_0\overline T_D)-1$ has mean squared error
at most $C/m$.

For the reverse bound, take an interior point $s$ of the interval in Lemma~\ref{shared:tv}. Choose $c>0$ small enough that $t\coloneqq s+c/\sqrt m$ belongs to the interval and the total variation distance is at most $1/2$ for all $m$.
The sum of the two error probabilities of any test is at least $1/2$. Choosing
the covariance closer to an estimate gives a correct test whenever
the absolute error is less than $c/(2\sqrt m)$. Thus, at one of the
two laws, the mean squared error is at least $c^2/(16m)$.

\textit{Step 2. Approach to the boundary.}
For each $m<2d$, take the constant from Lemma~\ref{shared:few} and let $c_0$ be the smallest of these constants. Let $c_1\coloneqq c_0^{1/3}$. Then, the condition $\lambda-1\le c_1\rho_n$ is equivalent to $n(\lambda-1)_+^3\le c_0\log n$.
Since $\lambda\to1$, we have $T\to\infty$. Lemma~\ref{shared:upper} applies with $C_1=c_1$.
As in Step~1 of the proof of Theorem~\ref{th:count}, letting $\alpha$ decrease
to zero proves sufficiency. Let $m<2d$, $0<\xi<1$ and $\epsilon_n\downarrow0$. By \eqref{eq:bins} and \eqref{shared:small}, for every estimator,
$\Pr_{\Pi_\lambda}(|\widehat C-C_{ab}|\le\epsilon_n)$
is at most $2\xi+o(1)$. Letting $\xi$ decrease to zero proves necessity
as in Step~2 of the proof of Theorem~\ref{th:count}.

\textit{Step 3. Estimation from one network.}
We return zero if the search accepts no candidate. Otherwise, let $(\widehat\etab,\eb)$ be the fitted degree parameter and the first accepted triple in Appendix~\ref{gr:searchapp}. Write $\widehat\etab\coloneqq (\widehat\pib,\widehat \yb)$ and $\eb\coloneqq (\qb_a^\circ,\rb_a^\circ,t)$. For $\etab\coloneqq (\pib,\yb)$ with $y_i\coloneqq Da^{(i)}$, define
\[
 H(\etab,\qb_a)\coloneqq \frac{\sum_i\pi_i y_i q_a(i)}{\sum_i\pi_i y_i}-1=C_{ab}.
\]
Let $\widehat C$ be the value of $H(\widehat\etab,\qb_a^\circ)$ clipped to $[-1,1]$. Since $0\le\E[ab]\le2$, clipping cannot increase the error.

Suppose $\lambda-1\ge c_2\rho_n$ and let $\rho\coloneqq c_2\rho_n$. By Lemma~\ref{shared:trial} and \eqref{gr:fitprob} with $M=4$, except with probability $Cn^{-2}$, the accepted profile differs from the truth by less than $2\sqrt\rho$ and $\|\widehat\etab-\etab\|\le C\sqrt{\log n/n}$. The accepted triple $\eb$ and the true triple $(\qb_a,\rb_a,\tau)$ belong to the domain of Lemma~\ref{geo:inverse} at their respective degree laws. By its inverse bound,
$\|\qb_a^\circ-\qb_a\|\le C(\sqrt\rho+\sqrt{\log n/n})$. Since the denominator of $H$ is bounded away from zero on this bounded domain, $H$ is Lipschitz. Since $\sqrt\rho=\sqrt{c_2}\sqrt{\rho_n}$ and $c_2$ is fixed, we obtain $|\widehat C-C_{ab}|\le C\sqrt{\rho_n}$ on the same event.
\end{namedproof}

\section{Proof of Proposition~\ref{pr:matrix}}\label{app:matrix}

To apply Theorem~4 of \citet{behneReeves}, suppose that $p/n$ converges and each $\nu q_g$ is positive and known. Transpose $\Yb$ and divide the columns corresponding to group $g$ by $\sqrt{\nu q_g}$. The entries of $\wb$ and the standardized loadings $x_i/\sqrt{q_g}$ for rows $i$ in group $g$ are independent standard normal variables. The noise variance in group $g$ is then $1/(\nu q_g)$. Since $N=\sqrt{np}$, the criterion for a positive limiting squared cosine is
\[
 \sum_{g=1}^3\frac{p}{N}\frac{n}{3N}(\nu q_g)^2
 =\frac{\nu^2}{3}\sum_{g=1}^3q_g^2>1.
\]

\begin{namedproof}{Proof of Proposition~\ref{pr:matrix}}
\textit{Step 1. Geometry of the variance vectors.}
Each group contains $n/3$ rows. Thus, for two variance vectors $\qb,\qb^\prime$, we use the inner product
$\langle \qb,\qb'\rangle\coloneqq \sum_{i=1}^3q_iq'_i/3$.
Let $\mathbf 1\coloneqq (1,1,1)$. Since $\langle\qb,\mathbf 1\rangle=1$ and $0\le q_i\le2$, we have $1\le\|\qb\|\le\sqrt2$. Since $\lambda=1$, we also have $\nu=1/\|\qb\|$. The profile map
$\qb\mapsto\fb\coloneqq \qb/\|\qb\|$ has inverse $\fb\mapsto\fb/\langle \fb,\mathbf 1\rangle$.
Both maps are Lipschitz on the admissible variance vectors and their profiles. The dimension $d$ for
this proof is one if $\nu$ is known and two otherwise.

For each known value of $\nu$, or over the full class if $\nu$ is unknown, take a deterministic maximal $s$-separated subset of the admissible variance vectors
at $s\coloneqq 2^{-j}$. Every admissible variance vector is within $s$ of this subset. In a ball of radius $R\ge s$, disjoint
disks of radius $s/2$ in the plane of mean one give at most $C(R/s)^2$
points. If $\nu$ is known, the admissible set lies on the circle about
$\mathbf 1$ of radius $\sqrt{\nu^{-2}-1}$. On either semicircle, the arc
between the first and last points of the subset in the ball has length at most
$\pi/2$ times their chord, hence at most $\pi R$. This gives at most
$CR/s$ points. This count also holds when the circle has radius zero. Since the profile map and its inverse are Lipschitz, the lists of
profiles satisfy the covering and counting conditions of
Lemma~\ref{shared:upper}. The difference $q_1-q_2$ is Lipschitz in the profile.

\textit{Step 2. Upper bound.}
Use the diagonal weights of Lemma~\ref{shared:upper} and let $m=2d$. Since $\lambda=1$,
we have $T=(\log n)/6$. Thus, by Lemma~\ref{shared:upper}(ii), for every fixed tolerance, the limit
superior of the worst probability of a larger error is at most
$(2/\pi)\arcsin\sqrt \alpha$ for each $0<\alpha<1$. Letting $\alpha$ decrease to
zero gives uniform consistency.

\textit{Step 3. Lower bound.}
Choose two directions $\vb_1,\vb_2$ of the mean-zero plane, orthonormal for the inner product of Step~1, with
$\vb_1$ proportional to $(1,-1,0)$. Write $\qb\coloneqq \mathbf 1+s_1\vb_1+s_2\vb_2$.
If $\nu$ is known, choose a small fixed radius $R>0$,
$-R/2\le s_1\le-R/4$ and $s_2\coloneqq \sqrt{R^2-s_1^2}$.
If $\nu$ is unknown, use the same interval for $s_1$ and let $s_2$ vary in
$[R/4,R/2]$. For small $R$, every group variance is interior to $[0,2]$.
In each case, $q_1-q_2$ is a nonzero constant times $s_1$, and the
profile distances are comparable to distances in the indicated coordinates.
Under the uniform law on these coordinates, $q_1-q_2$ has a bounded
density. A profile ball of radius $r$ restricts each free coordinate
to an interval of length at most $Cr$. Restricting $q_1-q_2$ to an
interval of length $\epsilon$ also restricts $s_1$ to an interval of
length at most $C\epsilon$. Thus, the joint mass is at most
$Cr^{d-1}\min(r,\epsilon)$. If $\nu$ is known, the radius is
constant, so $\nu$ is constant. Let $m<2d$, let $\epsilon_n\downarrow0$ and let $\xi>0$ be fixed with
$2\xi<1$. By Lemma~\ref{shared:few} and \eqref{eq:bins}, for every estimator $\widehat c$, the prior probability of $|\widehat c-(q_1-q_2)|\le\epsilon_n$ is at most $2\xi+o(1)$. As in Step~2 of the proof of Theorem~\ref{th:count}, this
precludes uniform consistency. Thus, the minimum number of matrices is $2d$. This number is equal to two if $\nu$ is known and four otherwise.
\end{namedproof}

\section{Upper bounds at and near the recovery boundary}\label{app:infer}

Recall the cutoffs in \eqref{inf:horizons}. The search extends to $J_*$
because the estimator need not know $T$. In each model, write $\fb$ for
the true unit profile and $\gb$ for a candidate. Use $t_j$ from
Appendix~\ref{app:common} for $1\le j\le J_*$.

\begin{namedproof}{Proof of Lemma~\ref{shared:upper}}
\textit{Step 1. Conditional means and covariances.}
In the HCSBM, use the lists of Lemma~\ref{geo:net} and maximize
\eqref{eq:est} over $1\le j\le J_*$ together with the choice $j=0$. Resolve ties in a fixed order. Use the same auxiliary draws and path
matrices from \eqref{gr:pathsdef} within each replicate throughout. In replicate $i$, normalize a matrix
as in \eqref{gr:matrix}, using the estimate $\widehat\etab$ of Lemma~\ref{gr:fit} from the same replicate, called its degree fit, for the centering and the
candidate moments and interaction from the common list. Discard entries with a failed normalization and skip empty lists.
We need a candidate close to the true profile only for $j\le J$, even when we search up to a much larger $J_*$.

In the three-group model, use the lists in the statement, $q_1-q_2$
in place of $C_{ab}$ and the diagonal weight $\Hcb_\gb$ with
entry $g_l$ on rows in group $l$. Use the same objective and tie rule.

In the HCSBM, let $\wb_i$ denote the feature direction in replicate $i$. We apply
Lemmas~\ref{gr:fit}, \ref{gr:paths} and \ref{geo:net}, and require
$|\|\wb_i\|^2/p-1|\le n^{-1/3}$ in each replicate. All these events hold with probability
tending to one. By \eqref{gr:lipschitz}, changing the degree fit between
replicates changes the profile by $O(\sqrt{(\log n)/n})$. Let $\Xb_i$ be the vector $\xb$ of signed loadings in replicate $i$ divided by $\sqrt n$ and set $\varsigma_{i\gb}\coloneqq \nu \Xb_i^\top\Hcb_{i\gb}\Xb_i\|\wb_i\|^2/p$. By \eqref{gr:mixed} and the preceding bounds, for any two
list entries $\gb,\gb^\prime$ and for the truth,
\begin{align}
 \varsigma_{i\gb}&=\sqrt\lambda\,\langle \fb,\gb\rangle+O(n^{-1/3}),&
 n^{-1}\operatorname{tr}(\Hcb_{i\gb}\Hcb_{i\gb'})
 &=\langle \gb,\gb'\rangle+O(n^{-1/3}).\label{inf:profile}
\end{align}

In the three-group model, by Chebyshev's inequality, in each replicate, the three group averages
of $x_i^2$ and $\|\wb\|^2/p$ differ from their expectations
by at most $n^{-1/3}$ with probability tending to one. With $\Xb\coloneqq \xb/\sqrt n$ and $\Ub\coloneqq \wb/\sqrt{p}$, since $\nu\|\qb\|=1$,
\[
 \nu \Xb^\top\Hcb_\gb \Xb\|\Ub\|^2=\nu\langle \qb,\gb\rangle+O(n^{-1/3})
 =\langle \qb/\|\qb\|,\gb\rangle+O(n^{-1/3})
\]
uniformly over candidates. The second identity in \eqref{inf:profile}
holds without an error term and $\Hcb_\gb$ has operator norm at most two. We call $n^{-1}\operatorname{tr}(\Hb\Hb')$ the \emph{normalized mixed trace} of two weight matrices $\Hb,\Hb'$.
To bound the inner products of two profiles from below, we use that each variance vector lies in the convex
hull of the permutations of $(2,1,0)$. Any two such permutations have
Euclidean inner product at least one. Since the group inner product divides
by three and each norm is at most $\sqrt2$, the normalized inner products
are at least $1/6$.

We condition on all variables except the $m$ feature noise matrices.
In \eqref{sc:center}, we use $\Xb_i$ and $\Ub_i\coloneqq \wb_i/\sqrt{p}$.
Use $L\coloneqq \log n$ and $M\coloneqq 4^{J_*}$ in Lemma~\ref{sc:score}.
The trace and norm bounds in \eqref{sc:hyp} follow from \eqref{gr:mixed}
in the HCSBM and the diagonal bounds in the three-group model, using the direction norms in both cases. By \eqref{inf:profile},
\[
 |\varsigma_{i\gb}|\le\sqrt\lambda+O(n^{-1/3})\le1+C n^{-1/3}\log n .
\]
Let $a\coloneqq Mn^{-1/3}L^2$ as in \eqref{sc:center}. Since $\mathcal T=(\log n)/6+O(1)$, we have
\[
 a(\log n)^5=4^{J_*}n^{-1/3}(\log n)^7
 \le C e^{-2\mathcal T^{1/4}}(\log n)^7=o(1).
\]

Use $N_j$ from \eqref{lik:res-scores}, with the true profile and with the
same centering, auxiliary draws and path matrices as for the lists. We use
this notation for the upper bound with the fitted centering, and for
the lower bound with the true centering. In both cases, the matrix for a
given candidate in each replicate stays unchanged over all orders.
For an entry $\gb$ at spacing $2^{-j}$, let $h\coloneqq \max\{i\in\{0,\ldots,j\}:\|\gb-\fb\|\le2^{-i}\}$, with $h\coloneqq 0$ if the set is empty. The covariance
in \eqref{sc:cov} between the centered $V_j(\gb)$ and $N_h$ is $t_h+O(1)$.
Indeed, only orders $k\le4^h$ contribute, and $|1-v^k|\le k|1-v|$ for $|v|\le1$.
Summing this inequality with weights $1/(2k)$, we find that replacing the normalized mixed trace by one
changes the covariance by at most $C4^h(4^{-h}+n^{-1/3})=O(1)$. Thus, the variance in \eqref{sc:cov} for the difference
between the centered $V_j(\gb)$ and $N_h$ is $t_j-t_h+O(1)$.

For the conditional mean, we need only $\E[V_j(\gb)]\le t_h+C$ for $1\le j\le J_*$.
Indeed, by Lemma~\ref{geo:inverse}, the HCSBM profiles at a common degree law
have uniformly positive inner products. For the three groups, we have the
lower bound $1/6$. The fit error in \eqref{inf:profile} tends to zero.
Thus, $0\le\varsigma_{i\gb}\le\langle \fb,\gb\rangle+C(\log n/n)^{1/3}$, even if
$1-\lambda$ is much larger than $(\log n/n)^{1/3}$.
Since $4^{J_*}(\log n/n)^{1/3}=o(1)$, we have
$\varsigma_{i\gb}^k\le\langle \fb,\gb\rangle^k+Ck(\log n/n)^{1/3}$ for $k\le4^{J_*}$.
Summing with weights $1/(2k)$ costs $o(1)$. If $h<j$, then
$\|\fb-\gb\|>2^{-h-1}$, so the contribution of the orders $k>4^h$ from the inner
product is bounded by $C\sum_{k>4^h}e^{-ck4^{-h}}/k\le C$.
We also need an entry that scores nearly as high as the true profile. For $1\le j\le J$, let $\gb_j$ be an entry nearest to $\fb$ in the list at spacing $2^{-j}$.
By Lemma~\ref{geo:net}(ii) or the covering hypothesis of Lemma~\ref{shared:upper}(ii), $\|\gb_j-\fb\|\le C2^{-j}$.
Since $4^J(|\lambda-1|+n^{-1/3})=o(1)$, the conditional mean of $V_j(\gb_j)$ is $t_j+O(1)$. The variance in \eqref{sc:cov}
for $V_j(\gb_j)-N_j$ is bounded by a constant by the same calculation.

\textit{Step 2. Comparing candidates.}
Write $Q_j(\gb)$ for \eqref{eq:est}. With $y\coloneqq 4\log(1+T)$,
\eqref{sc:exp} gives
\[
 \Pr\{Q_j(\gb)>N_h+y\}\le C(1+j)^{-10}\exp\{-(t_j-t_h)/2-y\}.
\]
Indeed, the centered difference must exceed
$t_j-t_h+10\lceil\log_2(1+j)\rceil+y-C$, of order at most $\log n$.
By the local count in Lemma~\ref{geo:net}(i) or the counting hypothesis of Lemma~\ref{shared:upper}(ii), there are at most $C\exp\{d(s_j-s_h)\}$ entries
for each $h,j$. For $h=0$, we use a ball of radius two.
Since $(t_j-t_h)/2=d(s_j-s_h)+O(1)$, the exponential factors cancel.
There are at most $j+1$ choices of $h$, so the sum of the bounds is at most
$Ce^{-y}\sum_{j\ge1}(1+j)^{-9}=o(1)$. This includes all nonempty lists
above $J$ even if $T$ grows arbitrarily slowly.
By \eqref{sc:exp} with the other sign and bounded variance, with probability
tending to one, all $1\le j\le J$ also satisfy $Q_j(\gb_j)\ge N_j-C\log(1+T)$.

Let $l$ be the first integer with $s_l\ge \alpha T+C_4$ for a sufficiently
large constant $C_4$. For $h>l$, Lemma~\ref{geo:net}(i) or the Lipschitz bound on $q_1-q_2$ bounds the error by $C(2^{-h}+\sqrt{(\log n)/n})\le e^{-\alpha T}$. Thus, an error larger than $e^{-\alpha T}$ requires that $h\le l$ for the selected entry or that the search select $j=0$, where the objective is $N_0=0$. By the preceding comparisons, outside events of probability $o(1)$, the maximum of the objective is then at most $\max_{0\le j\le l}N_j+y$ and at least $N_j-C\log(1+T)$ for every $1\le j\le J$. Consequently, outside these events, such an error requires
\[
 \max_{0\le j\le l} N_j \ \ge\
 \max_{l\le j\le J} N_j-C\log(1+T).
\]
The preceding comparisons use only one-dimensional tail bounds.
We apply Corollary~\ref{sc:path} only to $N_1,\ldots,N_J$.
Since $J=O(T)$, we can replace $N_j$ by the values $W(t_j)$ of a standard Brownian motion $W$ simultaneously with
bounded error except on an event of probability $o(1)$. We have $\max_{1\le j\le J}(t_j-t_{j-1})/(mT)\to0$,
$t_J/(mT)\to1$ and $t_l/(mT)\to \alpha$.
By Brownian scaling and continuity, after division by $\sqrt{mT}$, the two
maxima converge jointly in distribution to $M_1,M_2$ of Lemma~\ref{app:brownian}.
Since $\log(1+T)/\sqrt{mT}\to0$ and the limiting maxima differ almost surely, \eqref{eq:max} gives the upper bound after averaging over the conditioning.

\textit{Step 3. Computation.}
For the estimator in the HCSBM, use Lemmas~\ref{gr:fit}, \ref{gr:paths}, \ref{geo:net} and \ref{sc:compute}.
There are polynomially many weights and $4^{J_*}\le n^{1/3}$.
By doubling and comparing with $n$, we find $\lceil\log_2 n\rceil$.
Two square roots then give $\mathcal T^{1/4}$. Comparing with multiples
of $\log 2$ gives $J_*$, and the integer penalty requires only doubling
and comparisons. The ceiling changes $\mathcal T$ by at most $(\log 2)/6$
and ensures $J_*\ge J(T)$. Thus, for fixed $\ell$, the search uses polynomially many
real arithmetic operations, comparisons, square roots and random bits.
\end{namedproof}

\section{Lower bounds for the probability of error}\label{app:lower}

\subsection{Integration over intervals}
For a law $\theta$, write $\fb_\theta$ for its profile. We use $s_j,t_j,J$ from Appendix~\ref{app:common}.
In the HCSBM, we take the cube of Lemma~\ref{geo:cube}. When $\lambda$
changes, we multiply every $\nu$ on the cube by $\sqrt\lambda$, so that
the profile, covariance and prior in the original coordinates stay fixed.
Each known parameter is still constant on the cube. We can use the same
cube if the learner knows $\etab$ and, whenever $\bar r$ is known, the
entire marginal law of $b$. We give the learner the auxiliary draws at the
true $\etab$. Their conditional law given the graph is the same for all laws on the cube.
By Lemma~\ref{geo:cube}, each $q_a(i)\ge2/3$ and hence
their weighted average $q(k)$ is at least $2/3$.
Thus, Lemma~\ref{lik:angle} applies to every pair with a constant prefactor.
In the three-group model, use the prior of Lemma~\ref{shared:few}.
By Lemma~\ref{lik:groups}, Gaussian integration gives the same bound
\eqref{lik:angular} at $\lambda=1$. In each model, we integrate over intervals
of the target, $C_{ab}$ or $q_1-q_2$.
We use the product reference law $\mathbb Q$ of Proposition~\ref{lik:product}
throughout \eqref{eq:bins}.

\begin{lemma}\phantomsection\label{inf:sum}
Let $0<\epsilon\le1$, $0<\xi<1$, $\lambda\to1$ and
$n(\lambda-1)_+^3\le c_0\log n$ with $0<c_0\le1$.
Let $L_I$ be as in Lemma~\ref{app:interval} with the restrictions of Proposition~\ref{lik:product} for $\eta=\xi$ and sufficiently large fixed $A$.
Include among these restrictions the conditions $N_j\le\kappa_j$ for $1\le j\le J$, where $N_j$ is the residual score in \eqref{lik:res-scores} and $|\kappa_j|\le C_b T$ for a fixed $C_b>0$. Set $\kappa_0\coloneqq 0$.
For any further restrictions on the observations and latent variables,
\begin{align}
 \sum_I \E_{\mathbb Q}[L_I^2]
 &\le C_{\xi,A}\sum_{j=0}^{J-1}
     e^{(m/2-d)s_j+\kappa_j}\min(1,\epsilon e^{s_j}) \notag\\
 &\quad+C_{\xi,A}(1+T)^m e^{mT-t_J/2-ds_J+\kappa_J}
 \exp\{C A^2 c_0^{1/3}\ind_{\{\lambda>1\}}\log n\}\notag\\
 &\quad+C_{\xi,A}n^{-2} .\label{inf:sumineq}
\end{align}
\end{lemma}
For any observable event $\mathcal A$, \eqref{eq:bins} bounds the prior probability of $|\widehat c-c(\theta)|\le\epsilon$ on $\mathcal A$ under all the restrictions in Lemma~\ref{inf:sum}.

\begin{namedproof}{Proof of Lemma~\ref{inf:sum}}
If the estimator is randomized, include its random draws in the observation, with the same conditional law given the data under $\mathbb Q$ and under every $\theta$. The argument for \eqref{eq:bins} applies since we only reduce the
densities by further restrictions. Each restricted density is specified
before choosing the other law. Thus, by Tonelli's theorem, the sum of
second moments is the integral of the product over independent prior draws
$\theta,\theta'$ whose target values lie in the same interval. Write $\Delta\coloneqq \|\fb_\theta-\fb_{\theta'}\|$ for the distance between their profiles. On each range in
\eqref{lik:shell}, we multiply $\exp(t_j/2+\kappa_j)$ by the bound
$C\exp(-ds_j)\min(1,\epsilon\exp(s_j))$ in \eqref{geo:volume} and use
$t_j=ms_j+O(1)$. For $j=0$, use the bounded density of the target. For $\Delta\le2^{-J}$, use \eqref{lik:ball} and the bound
$C e^{-ds_J}$ on its prior mass.
\end{namedproof}

\subsection{Proof of Lemma~\ref{shared:few}}
\begin{namedproof}{Proof of Lemma~\ref{shared:few}}
\textit{Step 1. Probability of exclusion.}
Use Proposition~\ref{lik:product} with initial restrictions excluding probability at most $\xi$.
Let $\zeta\coloneqq (d-m/2)/4>0$. For a fixed $L\ge1$, use $\kappa_j\coloneqq L+\zeta s_j$ for $j\ge1$.
Conditional on the initially retained variables in each model,
the residuals are pure noise. Since $J=O(T)$, by Corollary~\ref{sc:path} with $P_0=1$, there is a coupling of the scores with a standard Brownian motion $W$ such that $\max_{1\le j\le J}|N_j-W(t_j)|\le1$ with probability $1-o(1)$.
Since $t_j\le C j$, the normal tail probabilities above $L-1+\zeta s_j$ are
dominated by a geometric series for $L\ge1$. Thus, their sum tends to zero
as $L\to\infty$. Therefore, the probability that any restriction fails is
at most $2\xi+o(1)$ for $L$ sufficiently large, including the additional
restrictions on the residuals in Proposition~\ref{lik:product}.

\textit{Step 2. Sum of second moments.}
Take $\epsilon=\epsilon_n\downarrow0$. The terms of the first sum in \eqref{inf:sumineq} are at most
$C_L\exp(-3\zeta s_j)$. For each fixed $j$, $\min(1,\epsilon_n e^{s_j})\to0$.
Thus, by the dominated convergence theorem, the sum tends to zero.
The second term of \eqref{inf:sumineq} bounds the contribution of $\Delta\le2^{-J}$. Without the term containing $c_0$, its exponent is
$-3\zeta T+O(T^{1/4})+L$. For $\lambda>1$, we have $\log n=6T$.
Choose $A$ as in Proposition~\ref{lik:product}, then $c_0$ small enough
that $6CA^2 c_0^{1/3}<\zeta$, independently of $\xi$. Thus, the second term of \eqref{inf:sumineq} also tends to zero.
\end{namedproof}

\subsection{Proof of Lemma~\ref{shared:early}}
\begin{namedproof}{Proof of Lemma~\ref{shared:early}}
\textit{Step 1. An observable event.}
We have $m=2d$, $\epsilon=e^{-\alpha T}$ and $\lambda\le1$. For fixed $0<\xi<1$, we use Proposition~\ref{lik:product} with initial restrictions excluding probability at most $\xi$. Let
$l\coloneqq \lfloor(\alpha T-T^{3/4})/\log 2\rfloor$ and $S\coloneqq \sqrt{mT}$.
For $j\le l$, use a deterministic grid on the prior cube of spacing
$2^{-j}$ in its coordinates, including the ends. Its image contains at
most $C e^{ds_j}$ profiles and is within $C2^{-j}$ of every true profile
in the cube. We use the true $\etab$. It is the same for all laws on the cube. We omit entries with a failed
normalization or a violation in any replicate of the pure noise trace
conditions in \eqref{sc:hyp} with the constants of the initial
restrictions. For fixed $\omega>0$, let $\mathcal A(\omega)$ be the event that all graphs are simple and that for some remaining entry
$\gb$ and $1\le j\le l$,
$V_j(\gb)-t_j\ge \omega S$. Condition on the graph and
the auxiliary draws under $\mathbb Q$ and apply \eqref{sc:exp} to $V_j(\gb)$, whose feature matrices are pure noise under $\mathbb Q$, with
variance bound $t_j+1$. Since $t_j/2=ds_j+O(1)$,
\begin{equation}\label{inf:rare}
 \mathbb Q(\mathcal A(\omega))\le C(1+T)e^{-\omega S}.
\end{equation}
By \eqref{inf:profile} with the true centering, the bounded variance calculation in Step~1 of the proof of Lemma~\ref{shared:upper}
and \eqref{sc:exp} at $4\log(1+T)$, under every law in the cube, given any initially retained graph, auxiliary draws
and latent variables, the nearest entries $\gb_j$ to the true profile satisfy
\[
 \max_{1\le j\le l}|V_j(\gb_j)-t_j-N_j|=o_P(S)
\]
uniformly. We require the events of Lemmas~\ref{gr:paths} and~\ref{lik:angle} to hold simultaneously. Imposing the path bounds in addition to the initial restrictions increases the probability of exclusion by at most $o(1)$.
No score restriction has been imposed in this conditional calculation.

\textit{Step 2. Restricting the late scores.}
Choose $0<\eta_0<\min(1,b/4)$ and $K>4\eta_0$. For each interval
$[z,z+\eta_0)$ of a grid of width $\eta_0$ starting at $3\eta_0$
and contained in $[3\eta_0,K]$, further restrict to
\begin{equation}\label{inf:grid}
  S^{-1}\max_{0\le j\le l}N_j\in[z,z+\eta_0),\qquad
  S^{-1}\max_{l<j\le J}N_j\le z-2\eta_0 .
\end{equation}
Use $\kappa_j\coloneqq KS$ for $1\le j\le l$ and $\kappa_j\coloneqq (z-2\eta_0)S$ for $l<j\le J$.
In \eqref{inf:sumineq}, the terms with $j\le l$ sum to at most
$C(1+T)\exp(KS-T^{3/4})$. Since $mT-t_J/2-ds_J=O(T^{1/4})$, the remaining terms, including
the one for $\Delta\le2^{-J}$, sum to at most
\[
 C_{\xi,A}(1+T)^{m+1}
       \exp\{(z-2\eta_0)S+O(T^{1/4})\}+C_{\xi,A} n^{-2}.
\]
By \eqref{inf:rare}, multiplying by $\mathbb Q(\mathcal A(z-\eta_0))$
bounds this contribution to the product in \eqref{eq:bins} by
\[
 C_{\xi,A}(1+T)^{m+2}\exp\{-\eta_0 S+O(T^{1/4})\}+C_{\xi,A}n^{-2}=o(1).
\]
Thus, by \eqref{eq:bins}, the prior probability of $|\widehat C-C_{ab}|\le\epsilon$ on the restricted event inside
$\mathcal A(z-\eta_0)$ is $o(1)$ uniformly over all estimators. By Step~1, the part of \eqref{inf:grid}
outside this observable event has probability $o(1)$.

First, let $n\to\infty$ with $\xi,K,\eta_0$ fixed. There are finitely
many intervals, so the probability of $|\widehat C-C_{ab}|\le\epsilon$ on the union of the restricted events is $o(1)$.
If $S^{-1}\max_{0\le j\le l}N_j\in[3\eta_0,K-\eta_0)$, then
$\mathcal B_b$ implies \eqref{inf:grid} for one of the intervals,
since $b>3\eta_0$. The initial restrictions exclude probability at most $\xi+o(1)$
and the additional restrictions on the residuals exclude probability $o(1)$. Conditional on the initially
retained variables, Corollary~\ref{sc:path} with $P_0=1$ applies to
$N_1,\ldots,N_J$, with $J=O(T)$. By Brownian scaling,
$S^{-1}\max_{0\le j\le l}N_j$ converges in distribution to $\max_{0\le v\le \alpha} W(v)$, where $W$ is a standard Brownian motion.
By the reflection principle, this maximum has the law of $|G|$ for $G\sim\mathcal N(0,\alpha)$. Thus, the
limiting probability outside $[3\eta_0,K-\eta_0)$ tends to zero as
$\eta_0\downarrow0$ and $K\to\infty$. Finally, let $\xi$ decrease to
zero. This proves the assertion uniformly over estimators.
\end{namedproof}

\section{Mean squared error at the recovery boundary}\label{app:risk}
Both parts use two probability bounds. We first compare Gaussian vectors
with the same marginal variances. We then bound the probability that a
Brownian motion stays below a prescribed sequence of thresholds.

\begin{lemma}\phantomsection\label{risk:bounds}
(i) Let $\Xb,\Yb$ be centered Gaussian vectors of the same dimension with $\E[X_i^2]=\E[Y_i^2]>0$ for every $i$.
If $\E[X_iX_j]\le\E[Y_iY_j]$ for all $i\ne j$, then for every vector $\ab$ of thresholds,
$\Pr(X_i\le a_i\ \forall i)\le\Pr(Y_i\le a_i\ \forall i)$.

(ii) Let $l\ge1$ be an integer. Let $W$ be a standard Brownian motion, $v_0=0$ and
$c\le v_i-v_{i-1}\le C$ for $1\le i\le l$, with $c>0$.
For $b,A\ge0$, define $b_i\coloneqq b+A i^{1/4}$ and let $\sigma$ be the first
index with $W(v_i)>b_i$, or infinity if there is none.
Then $\Pr(\sigma>l)\le C_A(1+b)/\sqrt l$, where $C_A$ depends only on $A,c,C$.
\end{lemma}

\begin{namedproof}{Proof of Lemma~\ref{risk:bounds}}
\textit{Step 1. Comparison of Gaussian probabilities.}
Interpolate linearly between the two covariance matrices. By Gaussian integration by
parts, the derivative of the expectation of a smooth function is half the
sum of the covariance derivatives times the expected corresponding second
derivatives. For a product of smooth decreasing cutoffs in $[0,1]$, the
mixed derivatives in distinct coordinates are nonnegative. Since the variances agree and the covariances of $\Xb$ are at most those of $\Yb$, the expectation of this product does not decrease along the interpolation from $\Xb$ to $\Yb$. To pass to the indicators, we can first
add independent Gaussian noise of arbitrarily small variance and then
pass to the rectangle probabilities since the marginals have no atoms.

\textit{Step 2. The probability of staying below the thresholds.}
For $1\le j\le l$, since $b_0=b$ and $\E[W(v_{\sigma\wedge j})]=0$ by the optional stopping theorem, we have
\begin{align*}
 D_j&\coloneqq \E[(b_j-W(v_j))\ind_{\{\sigma>j\}}]\\
 &=b+\sum_{i=1}^j(b_i-b_{i-1})\Pr(\sigma\ge i)
   +\sum_{i=1}^j\E[(W(v_i)-b_i)\ind_{\{\sigma=i\}}].
\end{align*}
On $\{\sigma\ge i\}$, the increment needed to cross is nonnegative.
For an increment $Z$ and $x,y\ge0$, translating the normal density gives
$\Pr(Z>x+y)\le e^{-y^2/(2C)}\Pr(Z>x)$. Integrating in $y$ conditionally
on the past bounds the last sum by $C'\sum_{i=1}^j\Pr(\sigma=i)\le C'$.
Moreover, $\{\sigma>j\}$ and $\{W(v_j)\le-\sqrt{v_j}\}$ are decreasing
in the independent increments. Their joint probability is at least the
product of their probabilities. Indeed, for two decreasing functions of
one variable, the product of their differences at independent copies is
nonnegative and its expectation is twice their covariance. Conditioning
on successive increments gives the result since the conditional
probabilities remain decreasing.
On $\{\sigma>j\}$, the variable $b_j-W(v_j)$ is nonnegative, and it is at least $\sqrt{v_j}$ if $W(v_j)\le-\sqrt{v_j}$. Thus, $D_j\ge c'\sqrt j\,\Pr(\sigma>j)$. Substituting for
$\Pr(\sigma\ge i)$ when $i\ge2$ and iterating, we obtain
\begin{align*}
 D_j&\le b+C'+A+C''A\sum_{i=2}^j i^{-5/4}D_{i-1}\\
 &\le (b+C'+A)\prod_{i=2}^j(1+C''A i^{-5/4})\le C_A(1+b).
\end{align*}
Taking $j=l$ proves the assertion.
\end{namedproof}

\subsection{The shorter search}\label{app:risk-upper}

\begin{namedproof}{Proof of Lemma~\ref{shared:risk}(i)}
\textit{Step 1. Joint comparison of the scores.}
We search fewer lists so that we can compare all their scores jointly.
Let $\lambda=1$ and $m=2d$. We maximize \eqref{eq:est} over
$1\le j\le l$, where $l\coloneqq \lfloor\log_2 n/(40(d+2))\rfloor$, using the lists and
tie rule in Appendix~\ref{app:infer}. We use zero if there are no entries and clip the estimate to $[-1,1]$.
For large $n$, we have $l\asymp T$ and $l\le J$. Use the conditioning of
Step~1 of the proof of Lemma~\ref{shared:upper}. The bounds required in that step fail with probability $O(n^{-1})$.
Indeed, apply Lemmas~\ref{gr:fit} and~\ref{gr:paths} with $M=1$,
Lemma~\ref{geo:net} and the chi-squared tail bound for
$\|\wb_i\|^2/p$ at tolerance $n^{-1/3}$. The last probability is at most $2\exp(-cp n^{-2/3})=O(n^{-1})$.

Write $F_i$ for a centered score coordinate in \eqref{sc:center} and $G_i$ for its Gaussian counterpart with covariance matrix given by \eqref{sc:cov}. Use one coordinate for each network and list entry,
with coefficients $\ind_{\{k\le4^j\}}$. By Lemma~\ref{geo:net},
the number $q$ of coordinates and $M\coloneqq 4^l$ are both $O(n^{1/40})$.
By \eqref{inf:profile} and \eqref{gr:mixed}, we can take $L=1$ in
\eqref{sc:hyp}, so $a=Mn^{-1/3}$ satisfies $a(\log n)^5=o(1)$.
Use \eqref{sc:joint} with $\eta=n^{-1/40}$ and $u=1/m$.
Since $q^2a/\eta^2=O(n^{-5/24})$ and $qa=O(n^{-17/60})$, we obtain
\[
 \Pr\{\max_{i\le q}|F_i-G_i|>1/m\}
 \le C(q^2a/\eta^2+q e^{-c/\eta^2}+qa)=o(T^{-1/2}).
\]

For an entry $\gb$ at scale $j$, let $G_j^*(\gb)$ be the sum of the corresponding Gaussian coordinates over
networks. Write $\mu_j(\gb)$ for the conditional mean of $V_j(\gb)$,
$\rho_j\coloneqq 10\lceil\log_2(1+j)\rceil$ and
$R_j(\gb)\coloneqq G_j^*(\gb)+\mu_j(\gb)-t_j-\rho_j$. Thus, except on an event of
probability $o(T^{-1/2})$, all the scores in \eqref{eq:est} differ from
$R_j(\gb)$ by at most one. We use the Gaussian law without conditioning
on this event. By Lemma~\ref{geo:inverse} and \eqref{inf:profile}, the
normalized mixed traces are positive. By the Cauchy--Schwarz inequality,
they are at most one. Hence, by \eqref{sc:cov},
\[
 \operatorname{Var}(G_j^*(\gb))=t_j,\qquad
 0\le\operatorname{Cov}(G_i^*(\gb'),G_j^*(\gb))\le t_{\min(i,j)}.
\]

\textit{Step 2. The selected profile.}
For each $j$, choose $\gb_j$ as in Lemma~\ref{geo:net}(ii) and define
$R\coloneqq \max_{1\le j\le l}R_j(\gb_j)$. Let $W$ be a standard Brownian motion. By Step~1 of the proof of Lemma~\ref{shared:upper}, $\mu_j(\gb_j)\ge t_j-C$. Since
$\rho_j\le C'j^{1/4}$ and the increments of $t_j$ in \eqref{sc:horizon}
are bounded above and away from zero, Lemma~\ref{risk:bounds}(ii) gives, for $y\ge0$,
\[
 \Pr(R\le y)
 \le\Pr\{W(t_j)\le y+C+C'j^{1/4},\ 1\le j\le l\}
 \le C''(1+y)/\sqrt T .
\]
For $0<r\le1$, every $\gb$ with $\|\gb-\fb\|>r$ satisfies
$\langle \gb,\fb\rangle\le1-r^2/2$. By \eqref{inf:profile}, replacing
$\varsigma_{i\gb}$ by $\langle \gb,\fb\rangle$ in the mean costs
$O(4^l n^{-1/3})$ after summation. Thus, for these entries,
\[
 \mu_j(\gb)\le C+\frac m2\sum_{k\ge1}\frac{(1-r^2/2)^k}{k}
 \le b,\qquad b\coloneqq C_1+m\log(1/r)
\]
for a sufficiently large $C_1>0$.

On $\{R>b\}$, a selected entry at distance greater than $r$ must satisfy
$R_j(\gb)+2\ge R$ if every score in \eqref{eq:est} differs from the corresponding $R_j(\gb)$ by at most one. To bound the probability that $R>b$ and $R_j(\gb)+2\ge R$ for a given entry $\gb$,
we weight the Gaussian law by $\exp\{G_j^*(\gb)-t_j/2\}$. Completing the
square in independent standard normal variables representing the vector,
we see that this adds $\operatorname{Cov}(G_i^*(\gb_i),G_j^*(\gb))\ge0$
to each $G_i^*(\gb_i)$.
Thus, under this change of law, the expectation of
$\exp\{-\max(R,b)\}$ can only decrease. Since
$e^{-\max(R,b)}=\int_b^\infty e^{-y}\ind_{\{R\le y\}}\,dy$ and $\Pr(R\le y)\le C(1+y)/\sqrt T$ for $y\ge b$, we obtain
\begin{align*}
 \Pr\{R>b,\ R_j(\gb)+2\ge R\}
 &\le \E[\exp\{R_j(\gb)+2-\max(R,b)\}]\\
 &\le e^{b+2-t_j/2-\rho_j}\int_b^\infty e^{-y}\Pr(R\le y)\,dy\\
 &\le C e^{-t_j/2-\rho_j}(1+b)/\sqrt T .
\end{align*}
Since $m=2d$, the number of entries at $j$ is at most
$C2^{jd}\le C'e^{t_j/2}$ and $\sum_{j\ge1}e^{-\rho_j}<\infty$.
Summing over the entries and adding $\Pr(R\le b)$ and the coupling
error bounds the conditional probability of selecting a profile
$\widehat \gb$ with $\|\widehat \gb-\fb\|>r$ by $C(1+\log(1/r))/\sqrt T$.

Averaging over the conditioning adds $O(n^{-1})$ to this bound.
By Lemma~\ref{geo:net}(i) on the event of Step~1, the selected entry
satisfies the stated covariance bound. Since $|C_{ab}|\le1$, clipping
cannot increase the error.
\end{namedproof}
\subsection{Error at a fixed tolerance}\label{app:risk-lower}

\begin{namedproof}{Proof of Lemma~\ref{shared:risk}(ii)}
Let $m=2d$ and $\lambda=1$. We use the uniform prior $\Pi$ of
Lemma~\ref{geo:cube}. Let $\epsilon>0$ be the error tolerance. We impose restrictions that all hold with probability at least
$c_2/\sqrt T$ for a constant $c_2>0$. On the whole observation space, \eqref{eq:bins} bounds the prior probability of $|\widehat C-C_{ab}|\le\epsilon$ on the retained event by $2(\sum_I\E_{\mathbb Q}[L_I^2])^{1/2}$. We therefore need the sum to be smaller than $c_2^2/(4T)$.
For profiles a fixed distance apart, we obtain the factor
$1/T$ by requiring the cycle scores on both residual matrices to stay below a decreasing
boundary after the profiles separate.

\textit{Step 1. Probability of the restrictions.}
Use Proposition~\ref{lik:product} with initial restrictions excluding probability at most $1/2$,
the additional restrictions on the residuals and $\kappa_j\coloneqq b-a j^{1/4}$ for
$1\le j\le J$, where $a>2m$ is fixed and $b>1$ will depend on $a$.
Conditional on the initially retained variables, the residuals under
the generating law are pure noise. By Corollary~\ref{sc:path}
with $P_0=1$ and error $1/m$ per network, it suffices to bound below
the probability that $W(t_j)\le\kappa_j-1$ for all $j$, where $W$ is
a standard Brownian motion. Indeed, the coupling and the residual tests
cost $O(\exp(-T^{1/4}/4)+n^{-2})=o(T^{-1/2})$.

Let $V\coloneqq t_J\asymp T$ and $B\coloneqq b-1$. Since $t_j\ge c_1 j$ for a constant $c_1>0$, set
$D_*\coloneqq a c_1^{-1/4}$ and require $W(t)<B-D_*t^{1/4}$ for $0\le t\le V$.
By the reflection principle, the probability of staying below $B$ is asymptotic to
$\sqrt{2/\pi}\,B/\sqrt V$. Let $\sigma$ be the first time $t$ with
$W(t)=B-D_*t^{1/4}$. Since $\sigma$ is at most the first hitting time of $B$,
by the reflection principle and integration of the tail,
\[
 \Pr(\sigma>t)\le\min(1,CB/\sqrt t),\qquad
 \E[\sigma^{1/4}]\le C\sqrt B .
\]
It remains to bound the probability that the path reaches $B-D_*t^{1/4}$ but stays below $B$ through time $V$.
On $\{\sigma\le V/2\}$, by the strong Markov property and the reflection principle,
the conditional probability of remaining below $B$ after $\sigma$
is at most $CD_*\sigma^{1/4}/\sqrt V$. This costs at most
$CD_*\sqrt B/\sqrt V$. If $V/2<\sigma\le V$
and the path stays below $B$, its maximum on $[V/2,V]$ lies in
$[B-D_*V^{1/4},B]$. Given the path through $V/2$, this maximum has
density bounded by $C/\sqrt V$. Multiplying by the probability of
survival below $B$ through $V/2$ bounds the probability of this second case by $CD_*BV^{-3/4}$.
The constants $C$ are independent of $B$. Thus, for sufficiently
large fixed $B$, the probability of retaining all restrictions is at
least $c_2/\sqrt T$ for large $n$.

\textit{Step 2. Comparing the scores on two residual matrices.}
Let $\theta,\theta^\prime$ be two laws on the prior cube and let $\Delta$ be their profile distance. For $1\le j\le T^{1/8}$, consider $2^{-j-1}<\Delta\le2^{-j}$.
For $\Delta>1/2$, set $j\coloneqq 0$. Since $N_0=0$ and $b>1$, we have $N_0\le b$.
Condition on both initially retained draws and give the Gaussian matrix the sum of their conditional means as its mean, as in
Step~1 of the proof of Proposition~\ref{lik:product}.
By Lemma~\ref{geo:inverse} and \eqref{lik:gamma}, the coefficients
$\varsigma$ for both residuals are positive for large $n$. Thus, by
Lemma~\ref{sc:score}(i), the conditional means of both residual scores at scale $i$ are nondecreasing in $i$.
At $i=j$, each of these means is at least $t_j-C$, including when $j=0$.

Apply Corollary~\ref{sc:path} jointly to the two centered paths,
with the same noise in each network and the two different translations
in \eqref{lik:gamma}. The hypotheses \eqref{sc:hyp} hold as in
Proposition~\ref{lik:product}, and there are only $2mJ$ coordinates.
Up to an additive probability $C\exp(-T^{1/4}/4)$, we can bound the
probability of the restrictions by the probability that the two
Gaussian paths $B_i^\theta,B_i^{\theta'}$ for laws $\theta,\theta'$ stay below
$y_j\coloneqq b-a j^{1/4}+C+1-t_j$ for $j\le i\le J$.
Each path is a Brownian motion at times $t_i$. By \eqref{sc:cov},
the pair has independent increments over disjoint ranges of orders.
By \eqref{gr:mixed} and Lemma~\ref{geo:inverse}, the normalized mixed
trace in each network lies in $[0,1-c4^{-j}]$, since
$n^{-1/3}=o(4^{-j})$. Hence, for $i,l>j$,
\[
 \operatorname{Cov}(B_i^\theta-B_j^\theta,B_l^{\theta'}-B_j^{\theta'})
 \le m\sum_{k>4^j}\frac{\exp(-ck4^{-j})}{2k}\le C_3 .
\]

Condition on the Gaussian paths through $j$, with
$u_\theta\coloneqq y_j-B_j^\theta\ge0$ and $u_{\theta'}\coloneqq y_j-B_j^{\theta'}\ge0$.
We choose a fixed integer $h$ with $t_{j+h}-t_j\ge C_3+1$ for all $j$.
Keep the later constraints only for $i\ge j+h$. Replace the increments
from $j$ to $i$ by
\[
 G+W_\theta(t_i-t_j-C_3),\qquad G+W_{\theta'}(t_i-t_j-C_3),
\]
where $G\sim \mathcal N(0,C_3)$ and the two standard Brownian motions and $G$
are independent. This preserves both marginal covariance matrices and
does not decrease any cross covariance. Thus, Lemma~\ref{risk:bounds}(i)
gives an upper bound. Given $G$, apply Lemma~\ref{risk:bounds}(ii)
with $A=0$ to each path with
constant boundary $(u_\theta-G)_+$ or $(u_{\theta'}-G)_+$. Indeed, at least $cT$
times remain and the gaps, including the first, are bounded above
and away from zero. Multiplying the two bounds and integrating
over $G$ gives a bound $C\{(1+u_\theta)^2+(1+u_{\theta'})^2\}/T$.
For each summand, discard the constraint on the other path at $j$.
Since $(1+u)^2\le C e^u$ for $u\ge0$,
\[
 \E[(1+u_\theta)^2\ind_{\{u_\theta\ge0\}}]
 \le C e^{y_j+t_j/2}\le C' e^{b-a j^{1/4}-t_j/2}.
\]
The same estimate holds for $\theta'$. Thus, for the two paths, we replace the upper bound in \eqref{lik:barrier} by
\[
 C T^{-1}e^{b-a j^{1/4}-t_j/2}+C\exp(-T^{1/4}/4).
\]

\textit{Step 3. The sum over intervals.}
For each range of $\Delta$ in Step~2, the integral of the right side of \eqref{lik:angular} over $[0,\sqrt p]$ is at most $C/\Delta$ per network, as in Step~2 of the proof of Proposition~\ref{lik:product}. Since $\Delta>2^{-j-1}$ and $t_j=ms_j+O(1)$, the product of the $m$ integrals is at most $Ce^{t_j}$.
Use \eqref{lik:joint} with the conditional probability bound of Step~2.
For pairs in the same interval of length
$\epsilon$, apply \eqref{geo:volume}, using the bounded marginal density
of $C_{ab}$ at $j=0$. Since $ds_j=t_j/2+O(1)$, the contribution to
$\sum_I\E_{\mathbb Q}[L_I^2]$ from $j\le T^{1/8}$ is at most
\[
 \frac{C}{T}\sum_{j\ge0}e^{-a j^{1/4}}\min(1,\epsilon e^{s_j})
 + C(1+T)\exp\{CT^{1/8}-T^{1/4}/4\}.
\]
For $T^{1/8}<j<J$, the corresponding terms in \eqref{inf:sumineq}
sum to at most $C(1+T)e^{-aT^{1/32}}=o(1/T)$.
For $\Delta\le2^{-J}$, we have $mT-t_J/2-ds_J=mT^{1/4}+O(1)$ and
$J^{1/4}\sim(T/\log 2)^{1/4}$. Since $a>2m$, by \eqref{inf:sumineq},
this range of distances also contributes $o(1/T)$.

Since the series $\sum_{j\ge0}e^{-a j^{1/4}}$ converges, the dominated convergence theorem gives
\[
 \sum_{j\ge0}e^{-a j^{1/4}}\min(1,\epsilon e^{s_j})\to0
 \qquad\text{as }\epsilon\downarrow0.
\]
We choose a fixed $\epsilon_0>0$ so small that,
for all large $n$, $\sum_I\E_{\mathbb Q}[L_I^2]\le c_2^2/(16T)$.
By \eqref{eq:bins}, the prior probability of $|\widehat C-C_{ab}|\le\epsilon_0$
on the retained draws is at most $c_2/(2\sqrt T)$ for every estimator.
Since the retained draws have prior probability at least $c_2/\sqrt T$ by Step~1, we obtain
\[
 \int\Pr_\theta(|\widehat C-C_{ab}|>\epsilon_0)\,d\Pi(\theta)
 \ge \frac{c_2}{2\sqrt T}.
\]
\end{namedproof}

\section{Estimation below the recovery boundary}\label{app:deficit}

For fixed $0<\lambda<1$, we bound the Fisher information in one network uniformly
in $n$, including the contribution of rare latent draws. For comparison,
\citet{castilloOrbanz} give minimax bounds
for a connectivity parameter in one sparse block model.
Along the segment in Lemma~\ref{shared:tv}, the graph has the same distribution at every point.

\begin{namedproof}{Proof of Lemma~\ref{shared:tv}}
\textit{Step 1. Varying the covariance while keeping $\tau,\nu,\bar r$ fixed.}
We may even give the learner all the propensities $a_i$.
Revealing them may increase the information on each sign.
We choose the laws close enough to independence that the experiment
with revealed propensities still satisfies \eqref{df:margin} below.
Use Lemma~\ref{geo:cube} with all three parameters known. Hold fixed all but the
first coordinate on an interior segment and write $C_{ab}(s)=C_*-s$
for $s\in I\coloneqq [0,s_0]$. The graph law and the marginal law of $b$ are constant.
If $\nu_c$ is the common recovery threshold for the feature strength on this segment,
use $\nu=\sqrt\lambda\,\nu_c$ to obtain laws in $\Theta_\lambda$.
By the construction in Lemma~\ref{geo:cube}, the three conditional
probabilities at each propensity are positive and smooth. On the compact
segment, they are bounded below and have bounded derivatives through order three.

Write $q_{a,s}(j)\coloneqq \E_s[b\mid a=a^{(j)}]$ and $r_{a,s}(j)\coloneqq \E_s[\sqrt b\mid a=a^{(j)}]$. Set
\[
 r_0\coloneqq D\tau^2,\qquad B=r_0\E[a^2],\qquad
 \chi\coloneqq r_0/(1-B),\qquad \bar r=\E[\sqrt b].
\]
For a second parameter $t$, define
\[
 H_{st}\coloneqq \sum_j\pi_j q_{a,s}(j)q_{a,t}(j),\qquad J_{st}\coloneqq \sum_j\pi_j a^{(j)}r_{a,s}(j)r_{a,t}(j).
\]
As the cube approaches independence, $H_{st}\to1$, $J_{st}\to\bar r^2$
and $\nu^2\to\lambda/(1+\chi\bar r^4)$ uniformly over the segment.
Since $\lambda<1$ is fixed, we can choose the whole cube sufficiently
close to independence that, for some $\kappa>0$,
\begin{equation}\label{df:margin}
 \sup_{s,t\in I}\nu^2(H_{st}+\chi J_{st}^2)\le 1-\kappa .
\end{equation}
The constant $s_0$ may depend on $1-\lambda$.

\textit{Step 2. Bounding a product of likelihoods.}
Define a reference law $Q$ for the observed propensities, graph and features. Under $Q$, the propensities have their true law. Given the propensities, we draw the edges independently with $A_{ij}\mid \ab\sim\operatorname{Bernoulli}(\varrho_{ij})$ for $i<j$, where $\varrho_{ij}\coloneqq Da_i a_j/n$.
Independently of the graph and propensities, we draw $Y_{ij}\overset{\mathrm{i.i.d.}}{\sim}\mathcal N(0,1)$. Under the generating law at $s$, let $\mathcal A_0$ be the event that all
empirical propensity frequencies are within $n^{-1/3}$ of their
expectations and $|\|\wb\|^2/p-1|\le n^{-1/3}$. By Hoeffding's inequality
and the chi-squared tail bound with $p\ge \gamma_- n$ degrees of freedom,
we have $\Pr_s(\mathcal A_0^c)\le C\exp(-c n^{1/3})$.

To bound the likelihood product, we also restrict the frequencies of the pairs $(a_i,b_i)$.
For a sufficiently small fixed $\delta>0$, let $\mathcal G$ be the event that each frequency differs by at most $\delta$ from its probability at $s=0$.
By continuity, we can shorten $I$ so that each probability changes by at most $\delta/2$ on $I$.
By Hoeffding's inequality, $\sup_{s\in I}\Pr_s(\mathcal G^c)\le Ce^{-cn}$.
Thus, we can use the same event $\mathcal A\coloneqq\mathcal A_0\cap\mathcal G$ for every $s$ when differentiating the likelihood.
Let $L_s$ be the subdensity relative to $Q$ obtained by retaining $\mathcal A$ and integrating out the signs, loadings and direction.

To compute $\E_Q[L_sL_t]$, use two independent latent draws given the
propensities, with parameters $s$ and $t$, respectively. Write $\E_{s,t}$ for expectation over the propensities and both draws and use primes for the second draw. Define
\[
 \sigma_i\coloneqq z_i z_i',\quad W_i\coloneqq \sqrt{b_i b'_i},\quad
 e_\wb\coloneqq \frac{\|\wb\|\|\wb'\|}{p},\quad y\coloneqq \sqrt{p}\,\frac{\wb^\top \wb'}{\|\wb\|\|\wb'\|},
 \quad \beta\coloneqq \frac{\nu e_\wb y}{\sqrt n}.
\]
For each edge, the likelihood ratio given the signs is
$1+\tau z_i z_j(A_{ij}-\varrho_{ij})/(1-\varrho_{ij})$. Integrating the two
edge likelihoods and completing the Gaussian square gives
\begin{equation}\label{df:product}
 \E_Q[L_s L_t]=
 \E_{s,t}\left[\ind_{\mathcal A}\ind_{\mathcal A'}
 \prod_{i<j}(1+t_{ij}\sigma_i\sigma_j)
 \exp\left(\beta\sum_i W_i\sigma_i\right)\right],
 \qquad t_{ij}\coloneqq \frac{\tau^2\varrho_{ij}}{1-\varrho_{ij}} .
\end{equation}
We bound the integrand in $y$, including its density, by $Ce^{-cy^2}$.
To control the derivatives in Step~3, we also prove this bound when we replace the exponential in \eqref{df:product} by
\begin{equation}\label{df:modified}
 \exp\left((1+\epsilon)\beta\sum_i W_i\sigma_i+\epsilon n\beta^2\right)
\end{equation}
for sufficiently small fixed $\epsilon>0$.

Since $t_{ij}=r_0 a_i a_j/n+O(n^{-2})$ uniformly and
$\log(1+u)\le u$, the graph product is bounded by
$C\exp\{r_0(\sum_i a_i\sigma_i)^2/(2n)\}$. Represent the latter
exponential as the expectation of
$\exp\{\sqrt{r_0/n}\,h\sum_i a_i\sigma_i\}$ for an independent $h\sim\mathcal N(0,1)$. Given the propensities, $\sigma_i\overset{\mathrm{i.i.d.}}{\sim}\operatorname{Unif}\{-1,1\}$ independently of the $W_i$. We need to bound
the resulting hyperbolic cosines.
Condition on the first loading vector and drop the restriction $\mathcal G'$ on the second draw to obtain an upper bound.
For each $i$, let $j_i$ be the index such that $a_i=a^{(j_i)}$. Define $m_l\coloneqq\E_{s,t}[W_i^l\mid a_i,b_i]$ for $l\ge1$.
Then, $m_1=\sqrt{b_i}\,r_{a,t}(j_i)$ and $m_2=b_i q_{a,t}(j_i)$.
Since $q_{a,t}(j_i)\ge2/3$, we have $W_i^2\le2b_i\le3m_2$.
Thus, $m_{l+2}\le3m_2m_l$ for every $l\ge1$. Starting from $m_2$ and $m_1$, respectively, we obtain, for every integer $j\ge1$,
\[
 m_{2j}\le(2j-1)!!\,m_2^j,\qquad
 m_{2j+1}\le(2j+1)!!\,m_1m_2^j .
\]
For $u_1,u_2\in\mathbb R$, comparing the power series for the two hyperbolic functions and using $|\tanh u|\le|u|$ and $\cosh u\le\exp(u^2/2)$, we obtain
\begin{equation}\label{df:cosh}
\begin{aligned}
 \E_{s,t}[\cosh(u_1+u_2W_i)\mid a_i,b_i]
 &\le e^{m_2 u_2^2/2}
       \{\cosh u_1+m_1|u_2\sinh u_1|\}\\
 &\le\exp\{(u_1^2+2m_1|u_1u_2|+m_2 u_2^2)/2\}.
\end{aligned}
\end{equation}

To average the conditional moments over the vertices, define
\[
 \widehat H\coloneqq \frac1n\sum_i b_i q_{a,t}(j_i),\qquad
 \widehat J\coloneqq \frac1n\sum_i a_i\sqrt{b_i}\,r_{a,t}(j_i).
\]
Their expectations are $H_{st}$ and $J_{st}$. On $\mathcal G$, each empirical frequency differs from its probability at $s$ by at most $3\delta/2$.
Since the support is finite and the summands are bounded, $|\widehat H-H_{st}|+|\widehat J-J_{st}|\le C\delta$.
Set $B_n\coloneqq r_0\sum_i a_i^2/n$ and $\nu_\epsilon\coloneqq (1+\epsilon)\nu e_\wb$.
Applying \eqref{df:cosh} with $u_1=\sqrt{r_0/n}\,a_i h$ and $u_2=(1+\epsilon)\beta$, we bound the product averaged over the signs and second loadings, including the additional exponential, by a constant times
\[
 \exp\left\{\frac12\left(
 B_n h^2+2\sqrt{r_0}\,\nu_\epsilon\widehat J|hy|
 +\{\nu_\epsilon^2\widehat H+2\epsilon\nu^2e_\wb^2\}y^2\right)\right\}.
\]
By rotation invariance, the conditional density of $y$ given the
direction lengths is proportional to $(1-y^2/p)_+^{(p-3)/2}$.
Its normalizing factor stays bounded by integration over $[-1,1]$,
and $\log(1-u)\le-u$ bounds the density by $C e^{-y^2/2}$.
For sufficiently small $\delta>0$ and $\epsilon\ge0$ and all sufficiently large $n$, by \eqref{df:margin}
and the restrictions in \eqref{df:product},
\[
 1-B_n\ge c,\qquad
 1-\nu_\epsilon^2\left(\widehat H+\frac{r_0\widehat J^2}{1-B_n}\right)
       -2\epsilon\nu^2e_\wb^2\ge\kappa/2 .
\]
Completing the square in $|h|$ in each quadrant and integrating over $h$ gives the bound $Ce^{-cy^2}$ uniformly in the retained direction lengths.

\textit{Step 3. Derivatives of the subdensity.}
For any fixed $n$, the restriction on the direction bounds all mean
matrices. The finite conditional mixtures have smooth weights with
bounded derivatives on $I$. Hence, we can differentiate under the
integrals and, for $j=1,2,3$,
\begin{equation}\label{df:der}
 \E_Q[(\partial_s^j L_s)^2]
 =\left.\partial_s^j\partial_t^j \E_Q[L_s L_t]\right|_{t=s}.
\end{equation}
In \eqref{df:product}, only the conditional loading probabilities depend on $s,t$.
By the product rule and the positive lower bound in Step~1, the absolute mixed derivative of their product is at most $Cn^{2j}$ times the product.
Since the integrand is nonnegative for large $n$, Step~2 with $\epsilon=0$ bounds the contribution from $|y|>n^{1/8}$ in absolute value by
\[
 Cn^6\int_{|y|>n^{1/8}}e^{-cy^2}\,dy=o(1).
\]

For $|y|\le n^{1/8}$, we temporarily omit $\mathcal G$ and $\mathcal G'$ to recover independence across vertices given the propensities.
We bound the error both for the mixed derivative and for the product in \eqref{df:product} with the exponential in \eqref{df:modified}.
On $\mathcal A_0\cap\mathcal A_0'$, we have $|\beta|\le Cn^{-3/8}$, so both exponentials are at most $\exp(Cn^{5/8})$.
Given the propensities, the signs are independent of the two loading events.
By the Gaussian integral in Step~2 and $\cosh u\le e^{u^2/2}$, the sign average of the graph product is at most $C(1-B_n)^{-1/2}\le C$ on $\mathcal A_0$.
Averaging over the propensities and using the bound on $\Pr_s(\mathcal G^c)$ uniformly on $I$, we obtain an error of at most
$Cn^6\exp(Cn^{5/8}-cn)=o(1)$ in both cases.

With the loading restrictions omitted, expand the graph product over subsets of edges.
After averaging the signs and loadings, each subset contributes the
product of its $t_{ij}$ times one factor at each vertex. At a vertex
of even degree in the subset, the factor is
$\E_{s,t}[\cosh(|\beta|W_i)\mid a_i]$. At a vertex of odd degree, it
is $\E_{s,t}[\sinh(|\beta|W_i)\mid a_i]$. Indeed, the number $k$ of
odd degrees is even, so replacing $\beta$ by $|\beta|$ leaves the
product unchanged. All the terms are nonnegative.

For derivatives of positive order up to three in each parameter,
the absolute derivative of an odd factor is at most a constant times
that factor, since the row probabilities have bounded derivatives
and a positive lower bound. For an even factor, first subtract the
constant one. Since $|y|\le\sqrt{p}$, on the retained event,
we have $|\beta|\le C\sqrt{\gamma_+}$ and hence
$\cosh(|\beta|W_i)-1\le C\beta^2$. Thus, every such derivative of
an even factor is at most $C\beta^2$ times the factor in absolute value.
Each distinct differentiated vertex has at most $k$ choices in the
odd case and at most $n$ in the even case. By the product rule,
the absolute mixed derivative of each summand in this expansion is at
most that term times
\[
 C(1+k+n\beta^2)^{2j}\le C_\epsilon
       (1+\epsilon)^k\exp(\epsilon n\beta^2).
\]
Increasing $|\beta|$ by the factor $1+\epsilon$ increases each odd
factor by at least this factor and preserves or increases the even
factors. Thus, after summing over edge subsets, we can bound the absolute mixed derivative by a constant times the integral in \eqref{df:product} with the exponential in \eqref{df:modified}.
Restoring $\mathcal G$ and $\mathcal G'$ in this integral costs at most $Cn^6\exp(Cn^{5/8}-cn)=o(1)$.
Integrating the bound $Ce^{-cy^2}$ in Step~2 and applying \eqref{df:der}, we obtain
\begin{equation}\label{df:derbound}
 \sup_{s\in I}\E_Q[|\partial_s^j L_s|]
 \le\sup_{s\in I}\{\E_Q[(\partial_s^j L_s)^2]\}^{1/2}\le C
 \qquad(j=1,2,3).
\end{equation}

\textit{Step 4. Information and total variation.}
For each observation, write $f(s)\coloneqq L_s$ and $M_*\coloneqq \sup_{t\in I}|f''(t)|$.
By the fundamental theorem of calculus and \eqref{df:derbound},
\[
 \E_Q[M_*]\le\E_Q[|f''(0)|]+\int_I\E_Q[|f'''(t)|]\,dt\le C .
\]
Let $\rho\coloneqq s_0/4$ and $\rho\le s\le3\rho$. For $f'(s)\ne0$, choose
$u\coloneqq \min\{\rho,|f'(s)|/M_*\}$, taking $u\coloneqq \rho$ when $M_*=0$.
Because $f$ is nonnegative, expanding at $s$ and evaluating at
$s-u\,\operatorname{sign}(f'(s))$ gives
$f(s)\ge u|f'(s)|-M_*u^2/2\ge u|f'(s)|/2$.
Hence,
\[
 \frac{f'(s)^2}{f(s)}\le 2M_*+2|f'(s)|/\rho ,
\]
with $0/0\coloneqq 0$. By \eqref{df:derbound}, the integral of this quotient
is bounded uniformly.

Enlarge the observation by revealing the indicator of $\mathcal A$
and, on $\mathcal A^c$, all latent variables. On $\mathcal A$, the contribution to the Fisher information is
$\E_Q[f'(s)^2/f(s)]$. On $\mathcal A^c$, the derivative of the log density is the sum of
the log derivatives of the conditional loading probabilities.
Each summand is bounded, so the absolute score is at most $Cn$.
Thus, the contribution from $\mathcal A^c$ is at most $Cn^2\Pr_s(\mathcal A^c)=o(1)$.
The score of the full enlarged experiment has mean zero since its density integrates to one and we may differentiate under the integral as in Step~3.
By independence, the information in the product of $m$ enlarged experiments is at most $Cm$.

For the product density $f_s^{(m)}$ under a common dominating measure,
the squared $L^2$ norm of $\partial_s\sqrt{f_s^{(m)}}$ is one quarter
of this information. The support is independent of $s$ since the
conditional probabilities stay positive. By integration in $s$ and
the Cauchy--Schwarz inequality, the total variation distance between
laws at $s,t\in[\rho,3\rho]$ is at most
\[
 \|\sqrt{f_s^{(m)}}-\sqrt{f_t^{(m)}}\|_2\le C\sqrt m\,|s-t|.
\]
The interval $[\rho,3\rho]$ has positive length independent of $m,n$.
Since discarding the additional observations cannot increase total
variation distance, this proves the bound for the original experiment.
\end{namedproof}

\section{Estimation above the recovery boundary}\label{gr:searchapp}

\begin{namedproof}{Proof of Lemma~\ref{shared:trial}}
Let $C_0\coloneqq c_2^3$, so that $\rho=c_2\rho_n=(C_0\log n/n)^{1/3}$. Suppose $\lambda-1\ge\rho$. We attenuate the features and increase the fraction of signal retained until a candidate passes a test. At each trial, we start from one independent random direction and multiply alternately by the attenuated feature matrix and its transpose, as in \eqref{pr:query}. The noise in these multiplications, or queries, can then generate a detectable alignment with the feature direction. We show that this occurs for a candidate close to the truth before any distant candidate passes the test.

\textit{Step 1. A grid of profiles.}
Write $\etab\coloneqq (\pib,\yb)$ with $y_i\coloneqq Da^{(i)}$. We use hats for quantities computed from the degree fit $\widehat\etab\coloneqq (\widehat\pib,\widehat \yb)$ in Lemma~\ref{gr:fit}. To use the geometry of Lemma~\ref{geo:inverse}, we normalize the candidate moments at the fitted degree law. On a grid of multiples of $1/n$ in $[0,2]^\ell\times[0,\sqrt2]^\ell\times[-1,1]$, take triples $(\ub,\vb,t)$ and define $d_\ub\coloneqq \widehat\pib^\top \ub$. For $d_\ub\ge1/2$, keep
\[
 \eb\coloneqq (\qb_a^\circ,\rb_a^\circ,t),\qquad (\qb_a^\circ,\rb_a^\circ)\coloneqq (\ub/d_\ub,\vb/\sqrt{d_\ub})
\]
if it satisfies the enlarged bounds of Lemma~\ref{geo:inverse} at $\widehat\etab$. We choose the enlargement so that $\widehat c_g t^2\le B_1<1$ as in Lemma~\ref{gr:paths}, with fixed slack around the original bounds. For $\Rb_\etab(\eb)$ as in \eqref{eq:profile}, let $\fb_\etab(\eb)\coloneqq \Rb_\etab(\eb)/\|\Rb_\etab(\eb)\|$. Write $\fb_\eb\coloneqq \fb_{\widehat\etab}(\eb)$ for the profile of the candidate and $\fb\coloneqq \fb_\etab(\qb_a,\rb_a,\tau)$ for the truth.

Consider the common event of \eqref{gr:fitprob} and \eqref{gr:mixed} with $M=4$ and $\etab^\circ=\widehat\etab$. Round $\qb_a$ up, $\rb_a$ down and $\tau$ toward zero on the grid. For this entry, $d_\ub=1+O(\sqrt{\log n/n})$ since $\pib^\top \qb_a=1$. Rounding preserves $v_i^2\le u_i$, and the normalization preserves $(r_a^\circ(i))^2\le q_a^\circ(i)$. Also, $\pib^\top \rb_a\ge1/\sqrt2$ since $\sqrt b\ge b/\sqrt2$. Thus, for large $n$, the normalized entry $\eb_*$ satisfies the enlarged bounds, including $\widehat\pib^\top \rb_a^\circ\ge1/8$. By Lemma~\ref{geo:inverse},
\[
 \|\fb_{\eb_*}-\fb\|\le C\sqrt{\log n/n},\qquad
 \langle \fb,\fb_\eb\rangle\ge\langle \fb_{\eb_*},\fb_\eb\rangle-\|\fb_{\eb_*}-\fb\|\ge c>0.
\]
The last inequality compares two profiles at the same fitted degree law.

For each retained candidate, use $\Hcb_\eb$ in \eqref{gr:matrix} with $g=\widehat \Wb \qb_a^\circ$ and $h=\widehat \Wb \rb_a^\circ$, where $\widehat \Wb$ is the fitted conditional probability matrix in \eqref{gr:degree}. Since $\sum_k\widehat\varpi_k g(k)=1$, the coordinates of the vector in \eqref{gr:profile} for paths of length zero have norm at least one. Thus, \eqref{gr:mixed} applies simultaneously to these bounded degree functions. We skip entries with normalization $Z_\eb<1/2$ or with $\operatorname{tr}(\Hcb_\eb^4)/n$ above the bound in \eqref{gr:mixed}. On the common event, we skip none for large $n$.

\textit{Step 2. The search.}
Let $r$ be the largest power of two with $nr^3\le(C_0/8)(\log 2)\lfloor\log_2 n\rfloor$. Thus, $r\le\rho/2$ and $R\coloneqq nr^3\ge(C_0/128)\log n$ for large $n$. Choose $\sigma_0>0$ such that $\sigma_0\lambda\le1/2$ throughout the model class. Take a grid of $O(n)$ values of $\sigma$, called levels, from $\sigma_0$ to one including both endpoints, with mesh at most $1/n$. A trial is a pair of a level $\sigma$ and a candidate $\eb$. At each level, form
\[
 \Yb_\sigma\coloneqq \sigma^{1/4}\Yb+\sqrt{1-\sqrt\sigma}\,\Zb',
\]
where $\Zb'$ is an $n\times p$ matrix independent of all other variables with $Z'_{ij}\overset{\mathrm{i.i.d.}}{\sim}\mathcal N(0,1)$. We use the same $\Zb'$ at all levels.

Let $\beta,b_*>0$ be small fixed constants chosen in Step~4. For each level $\sigma$ and candidate $\eb$, we run $J\coloneqq \lfloor\beta nr^2\rfloor$ query pairs in \eqref{pr:query} with $\Mb=\Yb_\sigma$, $\Hb=\Hcb_\eb$, scale $r$ and a fresh normalized standard Gaussian vector $\qb_0\in\mathbb R^p$. We use $D_*$ from Lemma~\ref{pr:recursion} as specified in Step~4. We split the steps into consecutive blocks of length $L\coloneqq \lfloor1/(10r)\rfloor$, ignoring the last incomplete block. We accept if, for some complete block $\mathcal I$, the statistic in \eqref{pr:stat} satisfies
\begin{equation}\label{gr:accept}
 T_{\mathcal I}/L>b_*^2r^2/10.
\end{equation}
We use the first accepting level and break ties by a fixed ordering of the grid. The stopping rules below apply only to the proof.

\textit{Step 3. The coefficients of the recursion.}
Condition on the graph, the auxiliary draws and the latent variables. For each trial, the noise in $\Yb_\sigma$ has independent standard normal entries. In the notation of Appendix~\ref{app:probes}, the mean is $\sqrt N\,\alpha \svec \tb_\wb^\top$, where
\[
 \svec\coloneqq \xb/\sqrt n,\qquad \tb_\wb\coloneqq \wb/\|\wb\|,\qquad
 \alpha\coloneqq \sqrt{\nu\sqrt\sigma}\,\|\wb\|/\sqrt p .
\]
We intersect the event of Step~1 with $|\|\wb\|^2/p-1|\le c_1r$ for sufficiently small fixed $c_1>0$. By the chi-squared tail bound and Lemmas~\ref{gr:fit} and~\ref{gr:paths}, the complement has probability $O(n^{-4})$. Since $n^{-1/3}=o(r)$, by \eqref{gr:mixed} and Step~1, on this event
\begin{equation}\label{gr:coefficient}
 \varsigma\coloneqq \alpha^2\svec^\top\Hcb_\eb \svec\ge0,\qquad
 \left|\varsigma-\sqrt{\sigma\lambda}\,(1-\|\fb_\eb-\fb\|^2/2)\right|\le r/40 .
\end{equation}

Let $\sigma_*$ be the first level with $\sigma_*\lambda\ge1+r$. It exists since $\lambda\ge1+\rho$, and $\sigma_*\lambda\le1+1.01r$ since $\lambda$ is bounded and the mesh is $o(r)$. Up to this level, candidates with $\|\fb_\eb-\fb\|\ge2\sqrt r$ have $\varsigma\le(1+0.505r)(1-2r)+r/40\le1-r$. At $(\sigma_*,\eb_*)$, we have $1+0.4r\le\varsigma\le1+0.6r$. We need to distinguish only these two ranges. By \eqref{gr:mixed} and $\operatorname{tr}(\Hcb_\eb^2)=n$, we can take a common $B_*$ in \eqref{pr:cond} for all trials through $\sigma_*$.

\textit{Step 4. Fluctuations from one start.}
We analyze each trial separately, including its starting vector in $\mathcal F_0$ and conditioning only on its own queries. The constants $\kappa$, $v_-$ and $V$ are those of Lemma~\ref{pr:recursion}. We apply Lemma~\ref{pr:recursion} with $\vartheta=1/100$, $m=J$ and $\xi=u_*/\sqrt R$, where $0<u_*\le1$ and $u_*^2\le v_-$ for the lower variance constant in the lemma. Take $\beta$ at most the bound in the lemma and small enough that $\beta u_*^2\le\kappa$. Then $Jr\xi^2\le\kappa$. Write $h_i\coloneqq \tb_\wb^\top \qb_i$ and $X_i\coloneqq \sqrt{nr}\,h_i$. Rescaling the increments and remainders in \eqref{pr:rec} by $\sqrt{nr}$, we obtain
\begin{equation}\label{gr:run}
 \begin{aligned}
 X_{i+1}&=\varsigma X_i+Z_i+E_i,& |E_i|&\le 0.01r(|X_i|+u_*),\\
 Z_i\mid\mathcal F_i&\sim\mathcal N(0,\upsilon_i r),& v_-&\le \upsilon_i\le V .
 \end{aligned}
\end{equation}
The conditional law holds before checking the current remainder. The probability that any remainder bound fails before stopping is at most $CJ\exp(-cu_*^2/r)$.

For $\varsigma\le1-r$, let $\chi\coloneqq 1$ and stop the analysis at $|h_i|\ge b_*r/10$. For $1+0.4r\le\varsigma\le1+0.6r$, let $\chi\coloneqq -1$ and stop at $|h_i|\ge b_*r$. Let $B_i\coloneqq r\sum_{j<i}X_j^2$. In either case, also stop at $i=J$ or when $B_i\ge\kappa R/2$. For $0<b_*<1/4$, before this stop, we have $\sum_{j\le i}h_j^2\le\kappa r/2+b_*^2r^2<\kappa r$ for large $n$. Thus, the recursion applies.

Let $\E_i^*$ denote conditional integration given $\mathcal F_i$ over outcomes satisfying the current remainder bound. Write $y\coloneqq \varsigma X_i+Z_i$ and $z\coloneqq \chi+0.05r$. By \eqref{gr:run} and $2|yE_i|\le 0.05r y^2+E_i^2/(0.05r)$, on these outcomes, we have
\[
 \chi X_{i+1}^2\le z y^2+0.01r(X_i^2+u_*^2).
\]
For $\psi>0$ with $\psi V\le 0.02$, integrating the upper bound over the full conditional Gaussian law yields
\begin{align}
 \log\E_i^*[\exp(\psi\chi X_{i+1}^2)]
 &\le -\tfrac12\log(1-2\psi z\upsilon_i r)
 +\frac{\psi z\varsigma^2X_i^2}{1-2\psi z\upsilon_i r}+0.01\psi r(X_i^2+u_*^2)\nonumber\\
 &\le \psi\{(\chi-r/2)X_i^2+D_\chi r\},
 \label{gr:runmoment}
\end{align}
where $D_1\coloneqq 3V$ and $D_{-1}\coloneqq -v_-/2$. Indeed, after division by $\psi$, the coefficient of $X_i^2$ is largest at $\varsigma=1-r$ or $\varsigma=1+0.4r$, respectively. Its derivative at $r=0$ is at most $-2+0.06+0.04$ or $-0.8+0.06+0.04$. The term independent of $X_i$ after division by $\psi$ is at most $(\chi \upsilon_i+0.01u_*^2)r+O(r^2)$.

By \eqref{gr:runmoment}, the process
\begin{equation}\label{gr:supermartingale}
 \exp\{\psi(\chi X_i^2+B_i/4-D_\chi ri)\}
\end{equation}
is a nonnegative supermartingale if we freeze it at the analysis stop and set it to zero on the first failed remainder check before that stop. For the uniform spherical start, $\E[h_0^{2j}]\le(2j-1)!!/p^j$ for integers $j\ge1$. Thus, for large $n$, the initial expectation is at most $(1-2\psi nr/p)^{-1/2}\le2$. Choose $\beta$ also satisfying $3V\beta<\kappa/16$, then take $b_*^2<\min\{\kappa/16,v_-\beta/8,1/16\}$.

\textit{Step 5. Rejection of distant candidates.}
For $\chi=1$, if $B_i\ge\kappa R/2$ at the stop, then the exponent is at least $\psi\kappa R/16$ on paths without a failed check. Thus, the probability of such a stop is at most $2e^{-\psi\kappa R/16}$. To bound the probability that $|h_i|\ge b_*r/10$ at each step, let $M_i$ be the expectation of $\exp(\psi X_i^2)$ on paths with no failed check and no stop strictly before $i$. By \eqref{gr:runmoment} and Jensen's inequality,
\[
 M_{i+1}\le e^{3\psi Vr}M_i^{1-r/2}.
\]
Hence, $M_i\le\max\{2,e^{6\psi V}\}$, and the probability of crossing $b_*r/10$ on these paths is at most $C(J+1)e^{-\psi b_*^2R/100}$.

If neither threshold is reached before $J$, the average of $\alpha^2 h_i^2\svec^\top \Fb_i \svec$ over each complete block is at most $2b_*^2r^2/100$ on the event in \eqref{pr:rec}. By Lemma~\ref{pr:recursion}(ii), with tolerance $b_*^2/80$ in \eqref{pr:energy}, the difference between this average and the observed average is at most $b_*^2r^2/80$ except with probability $CJ e^{-c/r}+2e^{-cR}$ per block, since $L\ge1/(20r)$. Thus, \eqref{gr:accept} fails outside these exceptional events.

\textit{Step 6. Acceptance near the truth.}
At $(\sigma_*,\eb_*)$, we have $\chi=-1$. We say that a crossing occurs at the first step $i$ with $|h_i|\ge b_*r$. If no crossing has occurred by the stop, then $X_i^2\le b_*^2R$ there. If the cumulative sum triggers the stop, then $B_i/4\ge\kappa R/8$. At the last step, $v_-rJ/2\ge v_-\beta R/4$ for large $n$. Since the supermartingale in \eqref{gr:supermartingale} has initial expectation at most two, the probability of neither a crossing nor a failed check is at most
\[
 2\exp\{-\psi R(\min\{\kappa/8,v_-\beta/4\}-b_*^2)\}.
\]

To detect the crossing using only the observations, we use a preceding block. Except with probability $Ce^{-cp b_*^2r^2}$, we have $|h_0|\le b_*r/8$. By the exponential tail bound for the conditionally Gaussian increments in \eqref{gr:run}, the sum of the increments $Z_j/\sqrt{nr}$ over every interval of at most $2L$ steps has magnitude at most $b_*r/8$ except with probability $CJ^2e^{-c b_*^2R}$. Indeed, we apply this tail bound to each deterministic interval and take a union bound. Before the first crossing, the drift and remainder in $h_j$ together have magnitude at most $0.7b_*r^2$ per step since $\xi=o(b_*)$. If $i$ is the crossing index, then for $\max(0,i-2L)\le j<i$,
\[
 |h_i-h_j|\le b_*r/8+2L(0.7b_*r^2)<b_*r/2 .
\]
Thus, $i>2L$ and the preceding $2L$ steps contain a complete block with $|h_j|>b_*r/2$ throughout. By \eqref{pr:rec}, we have $\alpha^2\svec^\top \Fb_j \svec\ge1/2$ on this block. Applying the block bound in Step~5 to all deterministic blocks before selecting this one, we obtain $T_{\mathcal I}/L\ge(1/8-1/80)b_*^2r^2>b_*^2r^2/10$.

\textit{Step 7. Uniformity and computation.}
Each trial has $O(R)$ complete blocks. By Steps~4, 5 and~6, the probability of accepting any given distant candidate through $\sigma_*$ or missing $\eb_*$ at $\sigma_*$ is bounded by a polynomial factor times $e^{-cR}+e^{-c/r}+e^{-cnr^2}$, with constants chosen before $C_0$. We can generate all trials in advance, so a union bound over $O(n^{2\ell+2})$ trials suffices. Taking $C_0$ sufficiently large, we obtain a total conditional failure probability of $O(n^{-3})$. Including the common event of Step~3, with probability at least $1-Cn^{-2}$, the search accepts by $\sigma_*$ and the first accepted profile is within $2\sqrt r<2\sqrt\rho$ of $\fb$.

For fixed $\ell$, the grids have polynomial size and $J=O(n^{1/3}(\log n)^{2/3})$. We find the dyadic scale and integer lengths by comparisons and doubling. We use the positive approximations to $\widehat \Wb$ in Step~7 of the proof of Lemma~\ref{gr:paths}, normalized by rows. By \eqref{gr:profile}, their error in \eqref{gr:coefficient} is $o(r)$ and can be absorbed by choosing $c_1$ small. Each query, including the inversion defining $\Kb$ and the convention for zero denominators in Appendix~\ref{app:probes}, takes polynomially many operations.
\end{namedproof}

\section{Path matrices when the propensity law is unknown}\label{gr:appendix}

The degree of a vertex gives information about its propensity. We use the degrees both to estimate the population distribution of propensities and to center the adjacency entries along each path. The path matrices will then approximate inner products between the profiles in \eqref{eq:profile}. We need this conclusion simultaneously for all candidates, including those chosen from the same graph.

\subsection{Estimating the propensity distribution}

For $a^{(1)}<\cdots<a^{(\ell)}$, write $\pi_i\coloneqq \Pr(a=a^{(i)})$ and $y_i\coloneqq Da^{(i)}$. Set $\etab\coloneqq (\pib,\yb)$. Since $\E[a]=1$, we have
\[
 D=\sum_i\pi_i y_i,\qquad c_g=D\E[a^2]=D^{-1}\sum_i\pi_i y_i^2 .
\]
We say that a vertex with propensity $a^{(i)}$ has type $i$. Its limiting degree has law $K\mid a=a^{(i)}\sim\operatorname{Pois}(y_i)$. Write $\phi_k(y)$ for the Poisson probability of $k$ at mean $y$ and $W_{ki}$ for the conditional probability of type $i$ given degree $k$. Then
\begin{equation}\label{gr:degree}
 \phi_k(y)\coloneqq e^{-y}y^k/k!,\qquad
 \varpi_k=\sum_i\pi_i\phi_k(y_i),\qquad
 \varpi_k^*=k\varpi_k/D,\qquad W_{ki}\coloneqq \pi_i\phi_k(y_i)/\varpi_k .
\end{equation}
For fitting, we enlarge the compact bounds on $\etab$ by halving the positive lower bounds on the probabilities, the gaps and $y_1$, and doubling the upper bound on $y_\ell$. We retain the simplex constraint.

\begin{lemma}\phantomsection\label{gr:fit}
(i) There exists an estimator $\widehat\etab$ based on the degrees with at most $Cn^{2\ell-1}$ possible values in the enlarged set.
For every fixed $M>0$,
\begin{equation}\label{gr:fitprob}
 \Pr\!\left\{\|\widehat\etab-\etab\|>C_M\sqrt{\log n/n}\right\}\le C_M n^{-M}.
\end{equation}
(ii) For any two points $\etab,\etab'$ of the enlarged set and the corresponding probabilities in \eqref{gr:degree},
\begin{equation}\label{gr:lipschitz}
 \|\sqrt{\varpib'}-\sqrt \varpib\|_2+\|\sqrt{(\varpib')^*}-\sqrt{\varpib^*}\|_2+
 \sup_{k,i}|W'_{ki}-W_{ki}|\le C\|\etab'-\etab\| .
\end{equation}
\end{lemma}

\begin{namedproof}{Proof of Lemma~\ref{gr:fit}}
\textit{Step 1. Inverting the first degree probabilities.}
Let $\Pb(\etab)\coloneqq (\varpi_0,\ldots,\varpi_{2\ell-1})$. The numbers $k!\varpi_k$ are the moments of the measure with masses $v_i\coloneqq \pi_i e^{-y_i}$ at $y_i$. The difference of two such measures has at most $2\ell$ support points. If the first $2\ell$ moments, starting with order zero, agree, interpolation on the union of the supports shows that the difference is zero. Thus, $\Pb$ identifies $\etab$.

For the derivative, we may treat the coordinates $v_i,y_i$ as free. The columns in the moment map at type $i$ are $(y_i^k)_k$ and $(k v_i y_i^{k-1})_k$. A vector in the left kernel defines a polynomial of degree at most $2\ell-1$ that vanishes along with its derivative at each of the $\ell$ locations. Hence, the derivative is invertible. The change of coordinates is smooth with smooth inverse. By compactness and Taylor's formula, $\Pb$ has a uniform lower Lipschitz bound in a neighborhood of each point. By compactness and injectivity, the bound also holds for separated pairs. Thus,
\begin{equation}\label{gr:inverse}
 c\|\etab-\etab'\|\le\|\Pb(\etab)-\Pb(\etab')\|\le C\|\etab-\etab'\|.
\end{equation}

\textit{Step 2. Degree averages.}
Let $k_v$ be the degree of vertex $v$. For a function $F$ with $|F|\le1$ and $b_v'=1$ or $b_v'=z_v$, consider $H\coloneqq n^{-1}\sum_v b_v'F(k_v)$. Given the propensities and signs, we expose the edges one at a time. Each martingale difference for $H$ is a centered Bernoulli random variable times a predictable coefficient of magnitude at most $4/n$. Since the edge probabilities are at most $C/n$, the sum of the conditional variances is at most $C/n$. Changing one vertex's propensity and sign changes the conditional mean of $H$ by $O(1/n)$. Indeed, if we generate the edges in both cases from the same independent $\operatorname{Unif}[0,1]$ variables, the expected number of changed incident edges is bounded. Applying Bernstein's inequality for martingales conditionally and the bounded differences inequality to the conditional mean, we get
\begin{equation}\label{gr:avg}
 \Pr\{|H-\E[H]|>t\}\le C e^{-cnt^2},\qquad 0<t\le1 .
\end{equation}
Given the type $i$ and sign at one vertex, its degree has law $\operatorname{Bin}(n-1,y_i/n)$, since we integrate out all other vertices. This law differs from $\operatorname{Pois}(y_i)$ by $O(1/n)$ in total variation. Thus, $\E[H]$ differs from $\E[F(K)]$ by $O(1/n)$ if $b_v'=1$ and is zero if $b_v'=z_v$.

\textit{Step 3. The estimator.}
Let $\bar \varpi_k$ denote the observed degree frequency at $k$. Let $\widehat\etab$ minimize the Euclidean distance between $\Pb$ and $(\bar \varpi_0,\ldots,\bar \varpi_{2\ell-1})$ over the points of the enlarged set with locations and probabilities in multiples of $1/n$. Resolve ties in a fixed order. There is a grid point within $C/n$ of the truth by rounding, with the last weight determined by the others. For an arithmetic implementation, replace $e^{-y}$ by $(1-y/n^J)^{n^J}$ with a fixed integer $J\ge 2$. Expanding the logarithm shows that the relative error is $O(n^{-J})$. By comparison with the rounded point and \eqref{gr:inverse}, $\|\widehat\etab-\etab\|$ is at most $C(n^{-1}+\max_{k<2\ell}|\bar \varpi_k-\varpi_k|)$. Equation~\eqref{gr:avg} proves \eqref{gr:fitprob}.

\textit{Step 4. Dependence on the estimated parameters.}
Let $\partial$ denote differentiation in any unit direction. Then $|\partial \varpi_k|\le C(1+k)\varpi_k$ and $|\partial \varpi^*_k|\le C(1+k)\varpi^*_k$. By the Poisson moment bounds, the derivatives of the square roots are bounded in square-sum norm. Moreover, $|\partial W_{ki}|\le C(1+k)W_{ki}$. Since the gaps are bounded below, $W_{ki}\le C(1-c)^k$ for $i<\ell$. Use $\sum_i W_{ki}=1$ for the last column. Integrating along the segment between the two parameters proves \eqref{gr:lipschitz}.
\end{namedproof}

\subsection{Path matrices}

For two bounded degree functions $g,h$ and a trial graph interaction $t$, write $\Rb_\etab[g,h,t]$ for the vector with coordinates
\begin{equation}\label{gr:profile}
 \begin{aligned}
 \Rb_\etab[g,h,t]_{0,k}&\coloneqq \sqrt{\varpi_k}\,g(k),\\
 \Rb_\etab[g,h,t]_{j,k,l}&\coloneqq \sqrt{D c_g^{j-1}}\,t^j\sqrt{\varpi_k^*\varpi_l^*}\,h(k)h(l)
       \qquad (j,k,l\ge1).
 \end{aligned}
\end{equation}
For $\eb=(\qb_a,\rb_a,t)$, we recover $\Rb_\etab(\eb)$ in \eqref{eq:profile} by taking $g=\Wb \qb_a$ and $h=\Wb \rb_a$, where $\Wb\coloneqq (W_{ki})_{k\ge0,\,1\le i\le\ell}$. We write $\fb$ for the corresponding unit vector at the generating law, with degree functions $q,r$ and graph interaction $\tau$. At any fixed bound $c_g t^2\le B'<1$, the vector in \eqref{gr:profile} is Lipschitz in $\etab,t$ and the bounded degree functions in supremum norm. Indeed, by \eqref{gr:lipschitz}, it suffices to bound the derivatives of $\sqrt{D c_g^{j-1}}\,t^j$ in square-sum norm. Locally their squares are bounded by $Cj^2(B'')^{j-1}$ for any fixed $B''\in(B',1)$. Normalization preserves the Lipschitz bound where the vector norm is bounded away from zero.

Let $B_0<1$ be the bound on $c_g\tau^2$. Choose $B_0<B_1<B_2<1$ and set $L\coloneqq \min\{j\ge1:n B_2^{3j}\le1\}$ over integers $j$. Let $\etab^\circ$ denote either the true $\etab$ or the estimate in Lemma~\ref{gr:fit}. Use a superscript $\circ$ on the functions of this parameter. Given the graph, sample independent indices $J_v$ with $\Pr(J_v=i\mid \Ab)=W^\circ_{k_v i}$ and set $h_v^\circ\coloneqq y^\circ_{J_v}/D^\circ$. We call $h_v^\circ$ the \emph{auxiliary propensity} of vertex $v$. The auxiliary propensities are draws from the conditional distribution in the Poisson experiment of \eqref{gr:degree}. Every candidate in one network uses the same draws. Define $\Pb(t)_{vv}\coloneqq 0$ and, for $v\ne w$, define
\begin{equation}\label{gr:pathsdef}
 \Pb(t)_{vw}\coloneqq \sum_{j=1}^{L}t^j
 \sum_{\substack{v=v_0,\ldots,v_j=w\\\text{all distinct}}}
 \prod_{i=1}^j
 \left(A_{v_{i-1}v_i}-D^\circ h_{v_{i-1}}^\circ h_{v_i}^\circ/n\right).
\end{equation}
The paths can use absent edges. For a candidate $\eb$ with degree functions $g,h$ and interaction $t$, let $\Db_g$ be diagonal with entries $g(k_v)$ and similarly for $\Db_h$. Define
\begin{equation}\label{gr:matrix}
 \begin{aligned}
 \Kb_\eb&\coloneqq \Db_g+\Db_h\Pb(t)\Db_h,& Z_\eb&\coloneqq \operatorname{tr}(\Kb_\eb^2)/n,\\
 \Hcb_\eb&\coloneqq \Kb_\eb/\sqrt{Z_\eb},&
 \fb_\eb&\coloneqq \Rb_{\etab^\circ}[g,h,t]/\|\Rb_{\etab^\circ}[g,h,t]\|.
 \end{aligned}
\end{equation}
We use these normalizations where the divisors are positive. At a fitted law, we omit candidates with $c_g^\circ t^2\ge1$ since the sum of squared coordinates in \eqref{gr:profile} over positive path lengths is a geometric series with ratio $c_g^\circ t^2$.

\begin{lemma}\phantomsection\label{gr:paths}
Let $\Xb\coloneqq (z_v\sqrt{b_v/n})_{v=1}^n$ and let $\nu$ be the true feature strength.
Consider candidates with uniformly bounded degree functions $g,h$, with $\|\Rb_{\etab^\circ}[g,h,t]\|$ bounded below by a fixed positive constant, $|t|\le1$ and $\min(c_g,c_g^\circ)t^2\le B_1$.
For each fixed $M>0$, there is an event determined by the graph, the vertex variables and the auxiliary draws with probability at least $1-O_M(n^{-M})$.
On this event, simultaneously for all such candidates $\eb,\eb'$,
\begin{equation}\label{gr:mixed}
 \begin{aligned}
 Z_\eb&=\|\Rb_{\etab^\circ}[g,h,t]\|^2+O(n^{-1/3}),\\
 \nu \Xb^\top\Hcb_\eb \Xb&=\sqrt\lambda\,\langle \fb,\fb_\eb\rangle+O(n^{-1/3}),\\
 n^{-1}\operatorname{tr}(\Hcb_\eb\Hcb_{\eb'})
   &=\langle \fb_\eb,\fb_{\eb'}\rangle+O(n^{-1/3}),\\
 \|\Hcb_\eb \Xb\|+\|\Hcb_\eb^2 \Xb\|+n^{-1}\operatorname{tr}(\Hcb_\eb^4)
 &\le C.
 \end{aligned}
\end{equation}

\end{lemma}

The proof also gives a randomized algorithm for \eqref{gr:pathsdef} that uses polynomially many operations and satisfies \eqref{gr:mixed} with the same probability bound.

\begin{namedproof}{Proof of Lemma~\ref{gr:paths}}
\textit{Step 1. Interchanging two propensities.}
We first use $\etab^\circ=\etab$. To treat fitting later, we allow $\etab$ in the enlarged set and $c_g\tau^2\le B_2$. We permit any conditional loading laws on $[0,2]$ in the calculation of the unnormalized moments. In particular, the unconditional mean of the loading may differ from one after changing the type probabilities. Set $t_*\coloneqq \min(1,\sqrt{B_2/c_g})$. In the first five steps, we allow all interactions $|t|\le t_*$.

The draws $h_v^\circ$ depend on the graph through the degrees. To compute moments, we compare this joint law with one under which the $h_v^\circ$ are independent and generate the graph. Write $P$ for the joint law of the original vertex variables, the graph and the draws $h_v^\circ$. Under a comparison law $\widetilde P$, generate $h_v^\circ$ independently from the propensity distribution, draw $z_v\overset{\mathrm{i.i.d.}}{\sim}\operatorname{Unif}\{-1,1\}$ independently of the propensities and use $(\hb^\circ,\zb,\tau)$ to generate the graph. Given $(\hb^\circ,\zb,\Ab)$, draw the original propensity indices independently with probabilities $W_{k_v i}$, then draw the loadings from their conditional laws given these indices. Write $a(v)$ for the original propensity at vertex $v$. For $\svec\in\{\ab,\hb^\circ\}$, let $\varrho_{vw}(\svec)\coloneqq Ds(v)s(w)(1+\tau z_vz_w)/n$, using $h^\circ(v)\coloneqq h_v^\circ$. In the density ratio, the observed edge factors cancel against factors in \eqref{gr:degree}. Hence,
\[
 \frac{dP}{d\widetilde P}=\frac{F(\ab)}{F(\hb^\circ)},\qquad
 F(\svec)\coloneqq \exp\left(D\sum_v s(v)\right)
 \prod_{v<w:A_{vw}=0}\{1-\varrho_{vw}(\svec)\}.
\]
With $O(n)$ edges, expanding the logarithm and omitting the diagonal and the observed edges costs $O(1)$ uniformly. Consequently,
\begin{equation}\label{gr:comparison}
 \log F(\svec)=Dn/2-\frac{D}{2n}\left(\sum_v s(v)-n\right)^2
             -\frac{D\tau}{2n}\left(\sum_v z_v s(v)\right)^2+O(1).
\end{equation}
Under $P$, the edge count exceeds a suitable multiple of $n$ with exponentially small probability since all conditional edge probabilities are at most $C/n$. For $\svec=\ab$, by Hoeffding's inequality, the two sums inside the squares are $O_M(\sqrt{n\log n})$ outside probability $O(n^{-M})$. For $\svec=\hb^\circ$, use Hoeffding's inequality conditional on the graph and the signs, then \eqref{gr:avg} applied after rescaling to the bounded function $k\mapsto\sum_i W_{ki}a^{(i)}$. Its mixed Poisson mean is one. Thus, by \eqref{gr:comparison}, for some finite $k_M$ and every event $E$,
\begin{equation}\label{gr:transfer}
 P(E)\le C_Mn^{-M}+n^{k_M}\widetilde P(E).
\end{equation}
For this reason, we prove tail bounds of arbitrarily high polynomial order under $\widetilde P$.

\textit{Step 2. The effect of deleting a vertex.}
Under $\widetilde P$, realize $\sqrt{b_v}$ as a bounded function of $k_v$ and a $\operatorname{Unif}[0,1]$ variable at vertex $v$, independent across vertices and of the graph, signs and auxiliary propensities. For every fixed integer $b\ge1$, we need a bound of order $1/n$ on the $L^{2b}$ norm, written $\|\cdot\|_{2b}$, of the change caused by deleting a vertex. For $1\le j\le4$, consider either scalar
\begin{equation}\label{gr:forms}
 G\coloneqq \Xb^\top \Kb_1\cdots \Kb_j \Xb
 \qquad\text{or}\qquad G\coloneqq n^{-1}\operatorname{tr}(\Kb_1\cdots \Kb_j),
\end{equation}
where the matrices in \eqref{gr:matrix} can use different deterministic degree functions and interactions. A term of \eqref{gr:forms} is a normalized walk of at most $j$ consecutive simple paths. Diagonal factors have length zero. Only the ends of the paths use degrees. In the open walk, include $z_v\sqrt{b_v}$ at each endpoint in the functions of the degrees, signs and uniform variables at those vertices.

Let $G^{[-i]}$ be the value of $G$ computed from the graph after deleting vertex $i$, keeping $n,L$ and the auxiliary draws at the remaining vertices unchanged. Reevaluate the loadings at the reduced degrees with the same uniform variables. A walk through $i$ contributes its entire term to $G-G^{[-i]}$. For a walk avoiding $i$, write $I$ for its distinct vertices whose degrees enter the term and $\db,\db^-$ for the degree vectors there before and after deletion, respectively. By the finite difference formula, the change in the product $f_0$ of the degree factors is
\begin{equation}\label{gr:delete}
 f_0(\db)-f_0(\db^-)=\sum_{\varnothing\ne J\subseteq I}
  \left(\prod_{v\in J} A_{iv}\right)
  \left(\prod_{v\in J}\Delta_v\right) f_0(\db^-),
\end{equation}
where $\Delta_v$ is the forward difference in coordinate $v$. Each term in \eqref{gr:delete} connects the walk to $i$. Every term in a positive integer power of the deletion difference therefore has a connected union of edges, even when an added edge coincides with an edge of another walk.

\textit{Step 3. Summing the walk patterns.}
Consider one walk for the mean of $G$, or $k$ walks for the $k$th moment of $G-G^{[-i]}$, where $k$ is fixed. Write $T_0$ for the total number of edge traversals by the paths, $e_0$ for the number of distinct edges including the added edges, $V_0$ for the number of vertices and $g_0\coloneqq e_0-V_0+1$. Mark the path ends and the ends of added edges, including vertex $i$ for a deletion. Each simple path visits a vertex at most once. Thus, a bounded number of edges touch the marked vertices.

Condition on all auxiliary propensities, signs and uniform variables used for the loadings. The degrees in each term depend only on edges incident to marked vertices. Integrate the other path edges before taking absolute values. For one such edge $\{v,w\}$, write $\varrho_0'\coloneqq Dh_v^\circ h_w^\circ/n$ and $\sigma\coloneqq z_vz_w$. With one traversal, the conditional mean of $A_{vw}-\varrho_0'$ is $\varrho_0'\tau\sigma$. Including the interaction weight, its magnitude is at most $\varrho_0't_*^2$. With $l\ge2$ traversals, the conditional absolute moment including the weights is at most
\[
 t_*^l\left\{\varrho_0'(1+\tau\sigma)(1-\varrho_0')^l+(\varrho_0')^l\right\}
 \le \varrho_0't_*^2(1+\tau\sigma)(1+C/n),
\]
since $1-|\tau|$ is bounded below. Bound the degree functions and differences by constants. Each edge touching a mark costs at most $C \varrho_0'$ even with an additional factor $A_{vw}$. The omitted factors $t_*^2$ at such edges cost a constant since $t_*$ is bounded below.

The average over the signs of the product of the remaining factors $1+\tau\sigma$ is at most $2^{g_0}$. Indeed, expansion leaves only even subgraphs. Each is determined by the edges outside a spanning tree, since a tree contains no nonempty even subgraph. Every leaf is marked, and the sum of the degrees minus two per vertex is $2g_0-2$. Thus, at most $C_{j,k}(g_0+1)$ vertices have degree different from two. Each degree-two vertex contributes $\E[a^2]$ when we integrate the propensity factors, and all other moments have bounded order. There are at most $n^{V_0}$ embeddings. Since $c_gt_*^2\le B_2$, the absolute expectation summed over embeddings of each pattern, before the $k$ normalizations, is bounded by
\begin{equation}\label{gr:cost}
 C_{j,k}^{g_0+1}n^{1-g_0}B_2^{e_0}.
\end{equation}
For the moments of $G-G^{[-i]}$, prescribing $i$ saves a further factor $1/n$. This also covers an isolated vertex.

Mark the vertices of degree different from two as well, and suppress the remaining chains. The resulting graph has $O_{j,k}(g_0+1)$ edges and vertices. Record the incidences, the marks, the chain lengths, the added edges and the ordered directed uses of chains by each simple path. A simple path uses each chain at most once. Thus, the number of patterns is bounded by $(C_{j,k}(1+T_0))^{C_{j,k}(g_0+1)}$. Since $T_0/(jk)\le e_0$ and $T_0\le jkL$, the sum in \eqref{gr:cost} over $g_0$ is bounded by a geometric series with ratio at most $(C_{j,k}(1+jkL))^{C_{j,k}}/n=o(1)$. The remaining polynomial in $T_0$ is summable against $B_2^{T_0/(jk)}$. For $g_0\ge1$, the first factor of the ratio saves $1/n$ at the cost of another polynomial in $T_0$. Consequently, with $\widetilde\E$ and the norms taken under $\widetilde P$,
\begin{equation}\label{gr:moment}
 |\widetilde\E[G]|\le C_j,\qquad
 \|G-G^{[-i]}\|_{2b}\le C_{j,b}/n\quad(b\ge1\text{ a fixed integer}).
\end{equation}
The terms of the mean with $g_0\ge1$ contribute $O(1/n)$. For the second inequality, we expanded the even power with $k=2b$, including all $2b$ normalizations.

\textit{Step 4. Simultaneous fluctuations.}
Generate the comparison graph from independent vertex blocks containing $h_i^\circ,z_i$, the uniform variable used for the loading and one independent $\operatorname{Unif}[0,1]$ variable to generate each edge indicator between $i$ and a larger index. The variable $G^{[-i]}$ uses only the other blocks. Let $\mathcal G_i$ be the $\sigma$-field of the first $i$ blocks. By \eqref{gr:moment}, the Doob increments
\[
 D_i\coloneqq \widetilde\E[G-G^{[-i]}\mid\mathcal G_i]-
     \widetilde\E[G-G^{[-i]}\mid\mathcal G_{i-1}]
\]
satisfy $\|D_i\|_{2b}\le C_{j,b}/n$. Write $H_l\coloneqq \sum_{i\le l}D_i$, $U_*\coloneqq \max_l\|H_l\|_{2b}$ and $V_*^2\coloneqq \sum_i\|D_i\|_{2b}^2$. Expand $H_i^{2b}-H_{i-1}^{2b}$ and take expectations. The linear term vanishes conditionally. Summing to a maximizing $l$ and applying H\"older's inequality to the other terms gives
\[
 U_*^{2b}\le\sum_{k=2}^{2b}\binom{2b}{k}U_*^{2b-k}V_*^k,\qquad
 \|G-\widetilde\E[G]\|_{2b}\le U_*\le C_bV_*\le C_{j,b}n^{-1/2}.
\]

By binomial tail bounds, the probability of a degree larger than $\log n$ is smaller than any fixed inverse power of $n$. Truncate the deterministic functions there and expand them in degree indicators. Expand each path factor in lengths, leaving $t_*^l$ on paths of length $l$ and taking $(t/t_*)^l$ as a bounded coefficient. The number of terms is at most $C_j(1+\log n)^{3j}$. The moment argument applies to each term with the same bounds. Hence, the $L^{2b}$ norm of the supremum of the centered truncated forms is at most $C_{j,b}n^{-1/2}(1+\log n)^{3j}$. For the means, we use \eqref{gr:moment} on the truncated functions directly. With $b$ sufficiently large, Markov's inequality and \eqref{gr:transfer} give simultaneous deviations from these means of order $n^{-1/3}$ under $P$, with any prescribed inverse polynomial probability of failure. The suprema are measurable by continuity in the finitely many degree values at each $n$ and by the uniform summability of the population tails in \eqref{gr:profile}.

\textit{Step 5. Identifying the two means.}
We calculate the means under $\widetilde P$ for $\Xb^\top \Kb_\eb \Xb$ and $n^{-1}\operatorname{tr}(\Kb_\eb \Kb_{\eb'})$, with $\eb'$ using degree functions $g',h'$ and interaction $t'$. The omitted mixed Poisson tails above $\log n$ are smaller than every fixed inverse power. The diagonal contributions are $\langle q,g\rangle_\varpi+O(1/n)$ and $\langle g,g'\rangle_\varpi+O(1/n)$ by the one-vertex binomial formula and the conditional loading law. For an open path, the endpoint signs multiply to the product of its edge signs. At the two endpoints, the functions after averaging the loadings are $rh$. For the trace, we need two paths with common endpoints. By Step~3, we can discard the unions of paths with $g_0\ge1$ at a cost of $O(1/n)$. In a tree, the paths coincide up to reversal and the endpoint functions are $hh'$.

For a path from $v$ to $w$ of length $j\ge1$, condition on its auxiliary propensities, signs and path edges. Replace the external contributions to the two endpoint degrees by independent variables with laws $\operatorname{Pois}(Dh_v^\circ)$ and $\operatorname{Pois}(Dh_w^\circ)$. Indeed, after integrating the variables at a vertex outside the path, its marginal probabilities of connection to the two endpoints are $Dh_v^\circ/n,Dh_w^\circ/n$, and the joint probability is $O(n^{-2})$. The pair of indicators differs from two independent Poisson increments by $O(n^{-2})$ in total variation. These pairs are independent over outside vertices. Omitting chords and the missing increments for path vertices costs $O((1+j)/n)$, so the joint error has this order. The error is independent of the interior edge indicators given the variables at the path vertices and the endpoint edge indicators. Thus, we integrate the centered interior factors first as in Step~3. By \eqref{gr:cost} with the endpoint edges marked, the total error after embedding and normalization is at most $C(1+j)B_2^j/n$.

The edge signs on a tree are independent and fair. For a path edge with indicator $A_0$, sign $\sigma$ and propensity factor $\varrho_0'$, let $F$ be a function of $A_0$. It may include the endpoint functions with the other path indicators and replacement Poisson variables held fixed. Averaging over the sign and indicator gives
\begin{equation}\label{gr:edge}
\begin{aligned}
 \widetilde\E[\sigma(A_0-\varrho_0')F(A_0)\mid \hb^\circ]
    &=\tau \varrho_0'\{(1-\varrho_0')F(1)+\varrho_0'F(0)\},\\
 \widetilde\E[(A_0-\varrho_0')^2 F(A_0)\mid \hb^\circ]
    &=\varrho_0'(1-\varrho_0')\{(1-\varrho_0')F(1)+\varrho_0'F(0)\}.
\end{aligned}
\end{equation}
The identities include the case $j=1$ when both endpoints use the same indicator. Since $\varrho_0'=O(1/n)$, the expression in braces is equal to $F(1)$ up to an error $O(1/n)$. Thus, the path edge at each endpoint counts as present in the degree of that endpoint. Let $K\mid a\sim\operatorname{Pois}(Da)$. By Poisson size bias, for any bounded function $F$ on the nonnegative integers,
\[
 \E[a F(1+K)]=D^{-1}\E[K F(K)]=\E_{\varpi^*}[F(K)] .
\]
The $j-1$ interior propensities each contribute $\E[a^2]$. By \eqref{gr:edge}, the leading terms at length $j$ for the open form and the trace are respectively
\[
 D c_g^{j-1}(\tau t)^j\langle r,h\rangle_{\varpi^*}^2,\qquad
 D c_g^{j-1}(tt')^j\langle h,h'\rangle_{\varpi^*}^2.
\]
Write $(n)_{j+1}\coloneqq n(n-1)\cdots(n-j)$. Replacing the factors $1-\varrho_0'$ and the embedding fraction $(n)_{j+1}/n^{j+1}$ by one costs $O(1/n)$ after summation since $\sum_j(1+j)^2 B_2^j<\infty$. The omitted path tails cost $O(B_2^L)=O(n^{-1/3})$. Combining this calculation with Step~4 gives
\begin{equation}\label{gr:raw}
 \begin{aligned}
 \Xb^\top \Kb_\eb \Xb&=\langle \Rb_\etab[q,r,\tau],\Rb_\etab[g,h,t]\rangle+O(n^{-1/3}),\\
 \operatorname{tr}(\Kb_\eb \Kb_{\eb'})/n
   &=\langle \Rb_\etab[g,h,t],\Rb_\etab[g',h',t']\rangle+O(n^{-1/3}).
 \end{aligned}
\end{equation}
Step~4 applied to the open forms of orders two and four gives bounded $\|\Kb_\eb \Xb\|$ and $\|\Kb_\eb^2\Xb\|$. It also gives bounded $n^{-1}\operatorname{tr}(\Kb_\eb^j)$ for $j=2,4$.

\textit{Step 6. Using the fit from the same graph.}
For each deterministic grid point $\etab'$ in the ball of \eqref{gr:fitprob}, let $P_{\etab,\etab'}$ generate the data at $\etab$ and use $\etab'$ for the auxiliary draws. Compare this law with $P_{\etab',\etab'}$ on the type indices, signs, loadings, edges and auxiliary indices. We keep the interaction and the conditional loading laws at each type unchanged. The two laws have common support on these variables even for singular conditional loading distributions. Under $P_{\etab',\etab'}$, the argument of Steps~1 to~5 applies with $c_g'$ in place of $c_g$, since $c_g'\tau^2\le B_2$ for large $n$. Since $c_g=\sum_i\pi_i y_i^2/D$ with $D=\sum_i\pi_i y_i$ bounded away from zero, we have $|c_g'-c_g|=O_M(\sqrt{\log n/n})$. Thus, for $|t|\le1$ and $\min(c_g,c_g')t^2\le B_1$, we have $\max(c_g,c_g')t^2\le B_1+|c_g'-c_g|\le B_2$ for large $n$.

Let $b'\coloneqq \|\etab'-\etab\|$. Given the indices and signs, the edge probabilities $\varrho,\varrho'$ at any pair lie in $[c/n,C/n]$ and differ by at most $Cb'/n$. The second moment under $\varrho'$ of the ratio for one edge is $1+(\varrho-\varrho')^2/(\varrho'(1-\varrho'))\le1+C(b')^2/n$. The conditional law for the auxiliary indices cancels. Multiplying over edges and then averaging the squared ratio of the type probabilities, we obtain
\begin{equation}\label{gr:grid}
 \E_{\etab',\etab'}\!\left[\left(\frac{dP_{\etab,\etab'}}{dP_{\etab',\etab'}}\right)^2\right]
 \le \exp(Cn(b')^2)\left(1+\sum_i\frac{(\pi_i-\pi_i')^2}{\pi_i'}\right)^n
 \le n^{k'_M}
\end{equation}
for a finite $k'_M$. Let $E_{\etab'}$ denote failure of the bounds of Step~5 at $\etab'$. The probability of failure is at most $C_H n^{-H}$ under $P_{\etab',\etab'}$ for an arbitrarily large fixed $H$. By \eqref{gr:fitprob}, \eqref{gr:grid} and the Cauchy--Schwarz inequality,
\[
 \begin{aligned}
 \Pr\{\text{failure at the fitted point}\}
 &\le C_M n^{-M}+\sum_{\etab'\text{ in the ball}}
 P_{\etab,\etab'}(E_{\etab'},\widehat\etab=\etab')\\
 &\le C_M n^{-M}+C_H n^{2\ell-1+(k'_M-H)/2}.
 \end{aligned}
\]
Choose $H>k'_M+2M+4\ell$. By \eqref{gr:lipschitz} and \eqref{gr:profile}, the generating vector in \eqref{gr:raw} evaluated at the grid point differs from the true one by $O_M(\sqrt{\log n/n})=o(n^{-1/3})$. Leave both candidate vectors at the grid point. Setting $\eb'=\eb$ in \eqref{gr:raw} bounds $Z_\eb$ away from zero. Now, dividing by $\sqrt{Z_\eb}$ and $\sqrt{Z_{\eb'}}$ as in \eqref{gr:matrix} and using $\nu\|\Rb_\etab[q,r,\tau]\|=\sqrt\lambda$ proves \eqref{gr:mixed} for both choices of $\etab^\circ$.

\textit{Step 7. Computing the matrices.}
Choose $C_a$ so that every centering term in \eqref{gr:pathsdef} is at most $C_a/n$. Let $T_j$ be the sum over ordered simple paths of length $j$ of the products of $A_{vw}+C_a/n$. Conditional on the propensities and signs, the edges along each such path are independent. Hence, $\E[T_j]\le n C_b^j$ for a fixed $C_b\ge1$. Since $L=O(\log n)$, by Markov's inequality, we have $\max_{j\le L}T_j\le n^{b_M}$ outside probability $O(n^{-M})$ for a fixed $b_M$.

We use color-coding \citep{alon}, as in the computation of self-avoiding walks for spike estimation \citep{dingPaths}. At length $j$, draw the vertex colors independently from $\operatorname{Unif}\{1,\ldots,j+1\}$. Sum the paths visiting all colors and divide by $\rho_j\coloneqq (j+1)!/(j+1)^{j+1}$. Use the same coloring in both directions. For each starting vertex, store the sum of products at each possible last vertex and set of used colors. To extend the path by an edge, multiply by its centered weight and add the term to the new state if the new color has not been used. This takes at most $Cn^3(j+1)2^{j+1}$ operations per coloring. Conditional on the graph and the draws, the matrix is unbiased for the coefficient of $t^j$ in \eqref{gr:pathsdef}. Its Frobenius norm is at most $T_j/\rho_j\le n^{b_M}e^{j+1}$ on the stated event. For the average of $R$ independent colorings, the conditional mean squared Frobenius error is thus at most $n^{2b_M}e^{2L+2}/R$. By choosing $R$ a sufficiently large fixed power of $n$, Markov's inequality at tolerance $n^{-4}/L$ and a sum over lengths cost $O(n^{-M})$. The Frobenius error of $\Pb(t)$ is then at most $n^{-4}$ for all $|t|\le1$. Since $n^{-1}\operatorname{tr}(\Kb_\eb^4)$ is bounded by Step~5, we have $\|\Kb_\eb\|_{\mathrm{op}}\le Cn^{1/4}$. Thus, telescoping products of at most four factors changes the normalized traces and open forms by $O(n^{-4+3/4})$. Since $Z_\eb$ is bounded away from zero, the same error order holds after normalization.

Finally, the positive exponential approximations in Step~3 of the proof of Lemma~\ref{gr:fit} change every conditional probability in \eqref{gr:degree} by $O(n^{-J})$, uniformly in the degree, where $J$ is the fixed integer in that step. At the selected point, use a uniform binary grid of mesh at most $n^{-J}$ for the cumulative probabilities. With $J>M+2$, the probability of a coupling failure at any vertex is $O(n^{-M})$. To sample colors uniformly, use rejection from binary words with acceptance probability at least $1/2$. After a polynomial cap on the number of attempts per draw, the probability of exhausting the attempts anywhere is smaller than every fixed inverse power of $n$. This gives the asserted polynomial computation.
\end{namedproof}

\section{Profiles and candidate lists}\label{app:geometry}

We use the probabilities in \eqref{gr:degree}. Recall that $q_a(i)$ and $r_a(i)$
are the conditional means of $b$ and $\sqrt b$ at propensity $a^{(i)}$.

\subsection{Recovering the moments}

For $\eb=(\qb_a,\rb_a,t)$ at a given $\etab$, write $q\coloneqq \Wb \qb_a$, $r\coloneqq \Wb \rb_a$ and use
\eqref{eq:profile} with $t$ in place of $\tau$. Write $\fb_\etab(\eb)\coloneqq \Rb_\etab(\eb)/\|\Rb_\etab(\eb)\|$. Allow a small fixed
enlargement of the bounds on $|t|$ and $c_gt^2$, still strictly between
zero and one and within the bounds of Lemma~\ref{gr:paths}. For the lists
below, allow $0\le q_a(i)\le4$, $0\le r_a(i)\le2$, $r_a(i)^2\le q_a(i)$,
$\pib^\top \qb_a=1$ and $\pib^\top \rb_a\ge1/8$. Define
$E_i\coloneqq \pi_i q_a(i)$ and $F_i\coloneqq \pi_i r_a(i)$ and write $\Eb\coloneqq (E_i)_i$ and $\Fb\coloneqq (F_i)_i$ in this section.

\begin{lemma}\phantomsection\label{geo:inverse}
Let $\etab$ and $\eb=(\qb_a,\rb_a,t)$ range over the enlarged sets defined before this lemma. Then the map $(\etab,\eb)\mapsto(\etab,\fb_\etab(\eb))$ is Lipschitz and has a Lipschitz inverse on its image.
There exists $c>0$ such that $\langle \fb_\etab(\eb),\fb_\etab(\eb')\rangle\ge c$ for all $\etab,\eb,\eb'$ in these sets.
\end{lemma}

\begin{namedproof}{Proof of Lemma~\ref{geo:inverse}}
By \eqref{gr:lipschitz} and \eqref{gr:profile}, the forward map is
Lipschitz, since $\|q\|_\varpi\ge1$. From the unit profile we recover
\[
 \Phi^{-1/2}=\sum_k\sqrt{\varpi_k}\,f_{0,k},\qquad
 t=\frac{f_{2,1,1}}{\sqrt{c_g}f_{1,1,1}} .
\]
For any of the first $\ell$ positive degrees $k$, $r(k)$ has a positive
uniform lower bound. Indeed, each $\phi_k(y_i)/\varpi_k$ has such a bound and
$\sum_i F_i\ge1/8$. Thus, we can use this formula for $t$ and positive square
roots in $R_{1,k,k}= \sqrt D\,t \varpi_k^* r(k)^2$. We recover $q(k)$ directly for
$0\le k<\ell$. Multiplying either conditional moment by $\varpi_k k!$ gives
a linear combination of the powers $y_i^k$ with coefficients
$e^{-y_i}E_i$ or $e^{-y_i}F_i$. Since $y_1$ and the gaps between the $y_i$ are bounded below, the two Vandermonde matrices are
uniformly invertible.
This proves the inverse assertion.

To prove the last assertion, consider at a common degree law two triples $(q,r,t)$ and $(q^\prime,r^\prime,t^\prime)$. Suppose $r^2\le q$,
$(r')^2\le q'$ and both path series converge. Write
$H_0\coloneqq \langle q,q'\rangle_\varpi$ and $J_0\coloneqq \langle r,r'\rangle_{\varpi^*}$.
By the Cauchy--Schwarz inequality,
\[
 J_0^2\le D^{-2}\E[K^2]\E[r(K)^2r'(K)^2]\le (1+c_g)H_0/D .
\]
Summing the series and using this bound when $tt'<0$ gives, for $|tt'|\le1$,
\begin{equation}\label{geo:positive}
 \langle \Rb_\etab[q,r,t],\Rb_\etab[q',r',t']\rangle
 =H_0+\frac{Dtt'J_0^2}{1-c_gtt'}
 \ge H_0\frac{1-|tt'|}{1+c_g|tt'|}.
\end{equation}
The degree-zero term gives $H_0\ge c$. Both norms are bounded above and $|tt'|$ is bounded away from one. Thus, dividing \eqref{geo:positive} by the product of the two norms proves the last assertion.
\end{namedproof}

\subsection{Families with fixed values of the known parameters}

We first verify the upper bound on the number of free coordinates in \eqref{eq:dimension} for a given $D$ and propensity distribution.
Since every $\pi_i$ is positive, we may replace $\qb_a,\rb_a$ by $\Eb,\Fb$ in the count. The two mean constraints determine $E_\ell$ and $F_\ell$ from the remaining $2\ell+u-2$ coordinates.
With the other coordinates held fixed, varying $E_1$ changes $E_\ell$ by the opposite amount.
In particular, $q(0)$ has nonzero slope $(e^{-Da^{(1)}}-e^{-Da^{(\ell)}})/\varpi_0$.
Thus, $\Phi$ is a strictly convex quadratic in $E_1$, since $q$ is affine in $E_1$ and $r$ stays fixed.
For each choice of the other $2\ell+u-3$ coordinates, the equation $\Phi=\nu^{-2}$ leaves at most two choices for $E_1$.
Consequently, at most $2\ell+u-3$ coordinates can vary freely, even at a double root.
The next lemma shows that this bound is attained.

For any admissible $D$ and propensity distribution, choose either sign of $\tau$ and take $|\tau|$ in the interior of the corresponding interval in Section~\ref{sec:class}.
Let $b\sim\operatorname{Unif}\{0,1,2\}$ independently of $a$. Since $\E[b]=1$, setting $\nu=\nu_c$ gives a parameter $\theta_*\in\Theta_1$.
At $\theta_*$, we have $q(k)=1$ and $r(k)=\bar r$ for every $k$.
\begin{lemma}\phantomsection\label{geo:cube}
For each choice of known parameters in \eqref{eq:given}, every neighborhood of $\theta_*$ contains a smooth family in $\Theta_1$ indexed by a closed $d$-dimensional cube of positive side length.
The first coordinate is $C_{ab}$ and is strictly negative.
All laws agree on $\etab$ and the known parameters and satisfy $q_a(i)\ge2/3$ for every $i$.
If $\bar r$ is known, then all laws have the same marginal law of $b$.
Let $\Pi$ be the uniform probability measure on the cube.
For every $\theta$ in the cube and every $0<r_0,\epsilon\le1$,
\begin{equation}\label{geo:volume}
 \Pi\{\theta':\|\fb_{\theta'}-\fb_\theta\|\le r_0,\ 
 |C_{ab}(\theta')-C_{ab}(\theta)|\le\epsilon\}
 \le C r_0^d\min(1,\epsilon/r_0).
\end{equation}
\end{lemma}

\begin{namedproof}{Proof of Lemma~\ref{geo:cube}}
\textit{Step 1. Local parameters.}
Multiply the joint probabilities of $(a,b)$ under $\theta_*$ by
$1-\kappa(a-1)(b-1)$ for sufficiently small fixed $\kappa>0$.
Both marginals stay unchanged and the covariance becomes
$-\kappa\operatorname{Var}(a)\operatorname{Var}(b)$. Set $\nu=\Phi^{-1/2}$ for the perturbed law and take the values of the known parameters from this law. Since $\sqrt b$ is strictly concave, it agrees with an affine function of $b$ at no more than two points. Hence, the three functions
$1,b,\sqrt b$ on the three loading values are linearly independent. Thus, nearby $q_a(i),r_a(i)$ determine positive conditional probabilities.
The constraints are $\sum_i E_i=1$ and, when $\bar r$ is known, $\sum_i F_i=\bar r$.
When $\bar r$ is known, the total mass, the mean and $\bar r$ determine
the whole marginal. Eliminate the last entry in each constrained sum.
In the rest of this section, write $\sbmm{\xi}$ for the remaining coordinates. They have dimension
$d_{\sbmm{\xi}}\coloneqq 2\ell-2+\ind_{\{\bar r\text{ unknown}\}}$.

\textit{Step 2. The constraint on $\Phi$.}
Write $t$ for the value of $\tau$ along the family. If $\nu$ is unknown, choose $\nu=\nu_c$. We can vary $\sbmm{\xi}$ and,
when $\tau$ is unknown, $t$. If $\nu$ is known and $\tau$ is unknown, vary $\sbmm{\xi}$ and
use the original sign in
\begin{equation}\label{geo:tau}
 t^2=\frac{\nu^{-2}-\|q\|_\varpi^2}
 {D\|r\|_{\varpi^*}^4+c_g(\nu^{-2}-\|q\|_\varpi^2)} .
\end{equation}
Both the numerator and the denominator are strictly positive locally.
If both $\tau$ and $\nu$ are known, vary $\Fb$ along the difference of the first
and last coordinate vectors. Since $\sum_k \varpi_k^*r(k)=\sum_i a^{(i)}F_i$,
at independence, the derivative of $\Phi$ is
\[
 4D\tau^2\bar r^3(a^{(1)}-a^{(\ell)})/(1-B)\ne0 .
\]
It stays nonzero at the perturbed point. By the implicit function theorem,
we can eliminate this coordinate while retaining all the free $E_i$.
In each case, the remaining dimension is $d$.

Since $C_{ab}=\sum_i a^{(i)}E_i-1$ has derivative
$a^{(1)}-a^{(\ell)}$ in the first free $\Eb$ coordinate, use $C_{ab}$
in its place. Choose a closed cube small enough to preserve strict
negativity and all interior conditions. By Lemma~\ref{geo:inverse},
profile distance on this cube is comparable to Euclidean distance in
its coordinates. Intersect a coordinate box of side $Cr_0$ with a strip
of width $2\epsilon$ in the first coordinate to obtain \eqref{geo:volume}.
\end{namedproof}

\subsection{Lists of candidate profiles at a given spacing}

We use a common list in all networks. The estimate $\widehat\etab$ used for
the list comes from the first graph. For each network, we use its own fit in the
centering of \eqref{gr:pathsdef}. Recall the cutoffs in \eqref{inf:horizons}.
The actual value of $T$ in \eqref{eq:T} enters only the analysis.

\begin{lemma}\phantomsection\label{geo:net}
For a fixed $C_1>0$, let $\lambda\to1$ and $(\lambda-1)_+\le C_1(\log n/n)^{1/3}$.
For each $1\le j\le J(\mathcal T)$, let $s\coloneqq 2^{-j}$.
There exist lists of at most $Cs^{-d}$ entries computed from the degrees and the known parameters independently of the feature noise.

Outside an event of probability $O(n^{-1})$, the following bounds hold simultaneously for all $j$.
\begin{enumerate}
\item[(i)] A ball of radius $R\ge s$ contains at most $C(R/s)^d$ entries.
Each entry $\gb$ has a bounded covariance estimate $\widehat C(\gb)$ with
\[
 |\widehat C(\gb)-C_{ab}|\le C(\|\fb-\gb\|+\sqrt{(\log n)/n}).
\]
\item[(ii)] For $j\le J(T)$, some entry is within $Cs$ of $\fb$.
\end{enumerate}
\end{lemma}

For fixed $\ell$, the construction in the proof uses polynomially many operations.

\begin{namedproof}{Proof of Lemma~\ref{geo:net}}
\textit{Step 1. The grid.}
Use hats for quantities at the fitted degree parameter, with $\widehat a^{(i)}\coloneqq \widehat y_i/\widehat D$. Recall $B_1$ from Appendix~\ref{gr:appendix}. Use \eqref{gr:fitprob} with $M=1$. When $\tau$ is known, return empty
lists if $\widehat c_g\tau^2>B_1$. This keeps the denominator $1-\widehat c_g\tau^2$ of $\Phi$ at the fitted law
positive in Step~2. Since $B_0<B_1$, we have $\widehat c_g\tau^2\le B_1$ for large $n$ on the complement of the event in \eqref{gr:fitprob}. For $1\le j\le J(T)$, we have
\begin{equation}\label{geo:slack}
 |\lambda-1|+\|\widehat\etab-\etab\|=o(s^2).
\end{equation}
Indeed, $(1-\lambda)_+\le e^{-2T}$ and
$4^{J(\mathcal T)}(\log n/n)^{1/3}=o(1)$.
Take a rectangular grid of spacing $s$ in a fixed box of the free coordinates
$\sbmm{\xi}$ from Lemma~\ref{geo:cube}, with room on all sides of the feasible range.
Restore the eliminated entries by subtraction and require
$\sum_i F_i\ge1/(2\sqrt2)$. Since $\sqrt b\ge b/\sqrt2$, a nearest point
satisfies this requirement at sufficiently small spacing. We give the construction at such spacings and repeat the first
resulting list at the coarser ones.
This costs a bounded factor in the counts and the approximation error.

If both $\tau$ and $\nu$ are known, apply the restriction \eqref{geo:grid} of Step~2 before
modifying $\sbmm{\xi}$. In all cases, divide $E_i,F_i$ by $\widehat\pi_i$ and
clip the results to $[0,2]$ and $[0,\sqrt2]$, respectively. Increase
$q_a(i)$ to $\max(q_a(i),r_a(i)^2)$. Let $\mu\coloneqq \widehat\pib^\top \qb_a$. Require $1/2\le\mu\le2$
and $\widehat\pib^\top \rb_a\ge1/(3\sqrt2)$. Replace $\qb_a,\rb_a$ by $\qb_a/\mu,\rb_a/\sqrt\mu$.
Discard the point if the resulting mass coordinates
$(\widehat\pi_i q_a(i),\widehat\pi_i r_a(i))_i$ differ from the original ones by
more than $C_2 s$. By \eqref{geo:slack}, the bounds on the true moments and the Lipschitz
bounds for these operations near a feasible point, a nearest grid point
changes by at most this amount for a sufficiently large $C_2$.

If $\tau$ is known, use $t=\tau$. If neither $\tau$ nor $\nu$ is known, include a grid
of spacing $s$ for $t$. If $\nu$ is known and $\tau$ is unknown,
use \eqref{geo:tau} with both signs at the fitted law and modified
moments. Discard invalid divisions and square roots. In every case, check
the slightly enlarged bounds on $t$ at the fit. The numerator and denominator
in \eqref{geo:tau} are bounded away from zero near the true law at $\lambda=1$.
Since the right-hand side at the true law uses $\lambda/\nu^2$ in place of $\nu^{-2}$,
by \eqref{geo:slack}, the resulting error at a nearest point is $O(s)$.

\textit{Step 2. Known graph interaction and feature strength.}
The derivative of $\Phi$ used to eliminate a coordinate in the proof of Lemma~\ref{geo:cube} can vanish away from the independent law.
To bound the count even at a minimum, we use curvature along grid lines.
In the original affine coordinates $\sbmm{\xi}$, let $G(\sbmm{\xi})$ be $\Phi$ at the fit
and the given $t$, summing degrees only through $\lceil\log_2 n\rceil$.
Since the Poisson means and the coordinates are bounded, the truncation error through two derivatives is smaller than every fixed
inverse power of $n$.
Uniformly on the box with $\sum_i F_i\ge1/(2\sqrt2)$, we have
$c\Ib\preceq\nabla^2G\preceq C\Ib$. For the $\Eb$ block, use the invertible
Vandermonde matrix applied to $(e^{-y_i}E_i)_i$ in the proof of Lemma~\ref{geo:inverse}. For the $\Fb$ block, since $\|\Fb\|\ge c$, the
matrix applied to $(e^{-y_i}F_i)_i$ in that proof gives a lower bound on $\|r\|_{\varpi^*}$.
The second derivative of $\|r\|_{\varpi^*}^4$ in direction $h$ is at least
$4\|r\|_{\varpi^*}^2\|h\|_{\varpi^*}^2$. These bounds remain valid on the affine
subspace and allow negative grid coordinates before clipping.

For a sufficiently large constant $C_3>0$, keep only grid points satisfying
\begin{equation}\label{geo:grid}
 |G(\sbmm{\xi})-\nu^{-2}|\le C_3(s\|\nabla G(\sbmm{\xi})\|+s^2).
\end{equation}
By Taylor's formula at a nearest grid point and \eqref{geo:slack}, such
a point passes for sufficiently large $C_3$. Group the retained points
by a largest absolute partial derivative and its sign, breaking ties in
a fixed order. Along a grid line in this coordinate, oriented to make
the derivative nonnegative at the group members, let $g_0$ denote the
restriction of $G$. For two such members $v<w$, set $l\coloneqq w-v$ and
$P\coloneqq g_0'(w)$. The second derivative bounds give
\[
 P\ge cl,\qquad P\le g_0'(v)+Cl,\qquad
 g_0(w)-g_0(v)\ge l g_0'(v)+cl^2/2\ge c' l P .
\]
By \eqref{geo:grid}, the difference is at most $C(sP+s^2)$.
Consequently, $l\le C s$ and each line contributes a bounded number in
each group, even at a minimum of $G$.

\textit{Step 3. Counting nearby profiles and estimating covariance.}
Use the modified moments and fitted law for the profile $\gb$ and return
$\widehat C(\gb)\coloneqq \sum_i\widehat\pi_i\widehat a^{(i)}q_a(i)-1$. By Lemma~\ref{geo:inverse}
and \eqref{gr:fitprob}, we have the stated error bound, and the nearest
point construction gives part~(ii). By Lemma~\ref{geo:inverse}, in a ball of radius $R\ge s$, the modified mass
coordinates vary by at most $CR$.
Since we discard points whose mass coordinates change by more than $C_2s$, the original grid coordinates lie in
a box of side $C'R$. When we know both $\tau$ and $\nu$, the line count
uses $d_{\sbmm{\xi}}-1$ remaining coordinates. When exactly one of $\tau$ and $\nu$ is known, there are
$d_{\sbmm{\xi}}$ coordinates and at most two choices for $t$ per point. Otherwise, there are $d_{\sbmm{\xi}}+1$ coordinates including $t$. These numbers of coordinates
are all equal to $d$ in their respective cases. This proves part~(i)
and the total count by taking $R=2$. To enforce the size bound on every input, discard any list with more than $Cs^{-d}$ entries, with $C$ chosen by this count.

Use the exponential approximation from Step~3 of the proof of Lemma~\ref{gr:fit} with relative
error $O(n^{-4})$ for the finite sums, derivatives and conditional moments.
Since the probabilities enter ratios with positive denominators, relative
errors of this size change each conditional type probability by $O(n^{-4})$.
The constants in these bounds, including $C_3$ in \eqref{geo:grid},
absorb these errors. We need not compute any infinite profile. The sizes of the
raw grids are polynomial since the dimension is fixed and $s\ge n^{-1/6}$.
\end{namedproof}

\section{Comparing cycle scores on the same feature matrix}\label{sc:appendix}

The estimator compares many candidates on the same data. We need a tail
bound for a difference of scores, since the scores of nearby candidates
have a large covariance. To bound the probability that the estimation error exceeds a
prescribed tolerance, we also need the joint law of scores at different orders. For comparison, \citet{feldSodin}
study products of traces of Chebyshev polynomials of order up to $O(n^{1/3})$
in their analysis of eigenvalues at the spectral edge. We need different
weights on the same noise matrix. We give the tail bound and the joint comparison conditional
on the graph and the latent variables.
In particular, they apply when a score uses a residual in a product of
likelihoods.

\subsection{Conditional estimates}

For fixed $m$, let $\Zb_1,\ldots,\Zb_m$ be $n\times p$ matrices with $(\Zb_s)_{ij}\overset{\mathrm{i.i.d.}}{\sim}\mathcal N(0,1)$ over all $s,i,j$.
Recall that $\gamma_n=p/n\in[\gamma_-,\gamma_+]$ and $N=\sqrt{np}$. For a
polynomial $F$ in the matrix entries, write $:\!F\!:$ for the polynomial obtained by replacing, in each monomial, the $j$th power of
each distinct entry by the probabilists' Hermite polynomial of degree
$j$ in that entry. For integers $k,M\ge3$, a symmetric $n\times n$ weight matrix $\Hb$ and an $n\times p$ matrix $\Yb$, define
\begin{equation}\label{sc:orders}
 C_k(\Hb,\Yb)\coloneqq N^{-k}:\!\operatorname{tr}\{(\Hb \Yb \Yb^\top)^k\}\!:,\qquad
 S_M(\Hb,\Yb)\coloneqq \sum_{k=3}^M\frac{C_k(\Hb,\Yb)}{2k}.
\end{equation}
For each of $q$ score coordinates $i=1,\ldots,q$, we use a matrix of the form $\Yb_i=\Zb_{s(i)}+\sqrt{N\nu_i}\,\Xb_i \Ub_i^\top$,
where $s(i)\in\{1,\ldots,m\}$, $\nu_i\ge0$, $\Xb_i\in\mathbb R^n$ and $\Ub_i\in\mathbb R^{p}$. We include pure noise by taking $\nu_i=0$.
Let $\Hb_i$ be symmetric and define
$\varsigma_i\coloneqq \nu_i \Xb_i^\top \Hb_i \Xb_i\|\Ub_i\|^2$. Conditional on the quantities
other than the noise, assume that, for fixed $A\ge0$ and $L\coloneqq (\log n)^A$,
\begin{equation}\label{sc:hyp}
\begin{aligned}
 \operatorname{tr}(\Hb_i^2)&=n,\qquad
 \operatorname{tr}(\Hb_i^4)\le Cn,\qquad
 0\le\nu_i,\qquad \nu_i+\|\Xb_i\|+\|\Ub_i\|\le C,\\
 \|\Hb_i \Xb_i\|&\le CL,\qquad |\varsigma_i|\le 1+CLn^{-1/3}.
\end{aligned}
\end{equation}
For pure noise, take $\Xb_i=\Ub_i=0$. The conditional noise law must still be
the specified product Gaussian law. All bounds in this section hold
uniformly for these conditional choices. Constants may depend on the
fixed bounds, on $m$ and on the fixed exponents in the hypotheses.

For coefficients $|c_{ik}|\le C$, define the centered score vector $\Fb\coloneqq (F_i)_{i=1}^q$, the error parameter $a$ and the comparison covariance matrix $\Sigmab$ by
\begin{align}
 F_i&\coloneqq \sum_{k=3}^M c_{ik}\frac{C_k(\Hb_i,\Yb_i)-\varsigma_i^k}{2k},
     \qquad a\coloneqq M n^{-1/3}L^2,\label{sc:center}\\
 \Sigma_{ij}
 &\coloneqq \ind_{\{s(i)=s(j)\}}\sum_{k=3}^M\frac{c_{ik}c_{jk}}{2k}
       \left(\frac{\operatorname{tr}(\Hb_i\Hb_j)}{n}\right)^k .
       \label{sc:cov}
\end{align}
Let $\Fb^0\coloneqq (F_i^0)_{i=1}^q$ be the score vector in \eqref{sc:center} with $\Yb_i=\Zb_{s(i)}$ and $\varsigma_i=0$. Let $\Gb\sim\mathcal N(0,\Sigmab)$. The matrix $\Sigmab$ is
positive semidefinite. Indeed, for each replicate and order, the contributions to \eqref{sc:cov}
form the Gram matrix of
$c_{ik}(\Hb_i/\sqrt n)^{\otimes k}/\sqrt{2k}$ for that replicate.
We may use independent Gaussian vectors for different orders and replicates.

\begin{lemma}\phantomsection\label{sc:score}
Assume \eqref{sc:hyp} and $a(\log n)^5=o(1)$. Let $C_0>0$ be fixed.
\begin{enumerate}
\item[(i)] We have $\E[C_k(\Hb_i,\Yb_i)]=\varsigma_i^k$ for $3\le k\le M$.
For $2\le h\le C_0\log n$ even,
\begin{equation}\label{sc:mix}
 \E[|F_i-F_i^0|^h]\le C(Ch^5a)^{h/2}.
\end{equation}
\item[(ii)] Let $\bb\in\mathbb R^q$ have a bounded number of nonzero entries of bounded absolute value. Set $S\coloneqq \sum_i b_iF_i$ and let $v_0\ge\max(1,\bb^\top\Sigmab \bb)$.
For either sign,
\begin{align}
 \Pr\{\pm S\ge y\}&\le C\exp\{-y^2/(2v_0)\}
       &&(y\ge0,\ y^2/v_0\le C_0\log n),\label{sc:tail}\\
 \Pr\{\pm S\ge y\}&\le C\exp\{v_0/2-y\}
       &&(0\le y\le C_0\log n).\label{sc:exp}
\end{align}
\item[(iii)] Write $\mathcal L$ for the law of a random vector. Let $\Db\sim\mathcal N(0,\Ib_q)$ be independent of $\Fb^0$ and $\Gb$. For $\eta>0$,
\begin{equation}\label{sc:smooth}
 \TV\{\mathcal L(\Fb^0+\eta \Db),\mathcal L(\Gb+\eta \Db)\}
 \le C q^2a/\eta^2 .
\end{equation}
\end{enumerate}
\end{lemma}

\begin{namedproof}{Proof of Lemma~\ref{sc:score}}
\textit{Step 1. Pairs of traces.}
In a product of traces, label the factors separately, even when their
arguments agree. With an array of indeterminates $\ub_\ell$ for each trace
$\ell$ and argument $\Yb_{i_\ell}$, the Hermite generating function gives
\begin{align*}
 &\E\left[\prod_\ell
  \exp\{\langle \ub_\ell,\Yb_{i_\ell}\rangle_F-\|\ub_\ell\|_F^2/2\}\right]\\
 &\qquad=\exp\left\{\sum_\ell\langle \ub_\ell,\E[\Yb_{i_\ell}]\rangle_F
 +\sum_{\substack{\ell<j\\s(i_\ell)=s(i_j)}}\langle \ub_\ell,\ub_j\rangle_F
 \right\},
\end{align*}
where $\langle\cdot,\cdot\rangle_F$ is the Frobenius inner product.
By comparing coefficients, we can fill any subset of the entry positions
in each trace with the corresponding means. The other positions must be
paired across distinct traces of the same replicate. A pair identifies the
two row indices and the two column indices. We call a choice of mean
positions and a pairing a diagram. For a single trace, all positions must
use the mean. Since the mean matrix has rank at most one, its contribution
after the normalization $N^{-k}$ is $\varsigma_i^k$. This proves
$\E[C_k(\Hb_i,\Yb_i)]=\varsigma_i^k$. Centering a trace removes all diagrams using only
means for that trace.

A trace of order $k$ has $2k$ positions arranged on a cycle. Consecutive
positions are joined alternately by a row factor $\Hb_i$ and a column
identity. After identifying the indices in each pair, the row factors
give loops or paths with endpoints at means. The column identities
give separate loops or paths. If every factor on a trace belongs to a
loop of length two, matching one position forces the matches of the two
adjacent positions on its partner trace. Continuing around the cycle
gives a second trace of the same order with all its positions matched
to the first. We call this a complete pair. There are $2k$ choices
of the initial match and the two factor types determine the orientation.
Each choice gives $k$ column loops and $k$ row loops. After
normalization, its contribution is
\[
 N^{-2k}p^k\{\operatorname{tr}(\Hb_i\Hb_j)\}^k
 =\left(\frac{\operatorname{tr}(\Hb_i\Hb_j)}{n}\right)^k .
\]
We obtain \eqref{sc:cov} by multiplying by $c_{ik}c_{jk}/(2k)^2$ and
summing over the $2k$ choices and the orders.

\textit{Step 2. Traces left after removing complete pairs.}
Consider a product of $h$ centered sums. Suppose $b$ traces remain
after deleting every complete pair. We bound the absolute value of
each diagram after summing its matrix indices. Let $Q$ be the number
of noise pairs on these traces. Group each maximal run of consecutive
means into a block, and let $R$ be the number of these blocks.
Also group consecutive noise positions along the factors belonging to
loops of length two. Each resulting string is matched to a string of
the same length in another trace. A closed string would be part of a
complete pair. If $P$ denotes the number of pairs of strings, there
are $2P$ strings, and $b,R\le2P$. Indeed, each trace contains a noise
position and each run of means precedes a string.

A pair of strings of length $s$ accounts for $s-1$ loops of length
two. Thus, there are $Q-P$ such loops. Around each trace, we count the factors joining consecutive strings and blocks of means,
including the factor that closes a trace with a single string. There are $2P+R$ such factors in total. They form $R$ paths joining the $2R$ ends of the
mean blocks and a number of loops. In the rest of this proof, $\ell$ denotes this number. Every path has length at least two
since a single factor between means would be internal to a run.
A loop of length one would pair positions on the same trace.
The remaining loops have length at least three. Thus, the total number
of factors in excess of these minimum lengths is
\begin{equation}\label{sc:excess}
 e\coloneqq 2P-R-3\ell\ge0 .
\end{equation}

Normalize a nonzero $\Ub_i$ to unit length, absorbing its squared norm
into $\nu_i$. For a run of length $2s+1$, the internal factors and the
powers of $\sqrt{\nu_i}$ contribute $\sqrt{\nu_i}\varsigma_i^s$.
For length $2s$, they contribute either $\varsigma_i^s$ or
$\nu_i\varsigma_i^{s-1}$ according to the first factor type. Since
$ML n^{-1/3}=o(1)$, by \eqref{sc:hyp}, each contribution is bounded
in absolute value by a constant. This argument allows different
translations on different traces.

Consider the loops of length two in a pair of strings of length $s$.
Let $u$ be the number of row loops and let $v$ be the number of column
loops. Since the factor types alternate, $u+v=s-1$ and $|u-v|\le1$.
By \eqref{sc:hyp} and the Cauchy--Schwarz inequality, each row loop
contributes at most $n$ in absolute value. Each column loop contributes
$p$. Since $\gamma_n\in[\gamma_-,\gamma_+]$, we can bound the product for this pair by
\[
 n^up^v=N^{s-1}\gamma_n^{(v-u)/2}\le C N^{s-1}.
\]
Thus, all $Q-P$ loops of length two contribute at most $C^P N^{Q-P}$
in absolute value.

For a row loop of length $s\ge3$, write $\Hb'_1,\ldots,\Hb'_s$
for its successive matrices. By \eqref{sc:hyp} and the Cauchy--Schwarz
inequality applied to $(\Hb'_1)^2$ and $(\Hb'_2)^2$,
\[
 |\operatorname{tr}(\Hb'_1\cdots \Hb'_s)|
 \le\|\Hb'_1\Hb'_2\|_F\|\Hb'_3\|_F\prod_{j=4}^s\|\Hb'_j\|_{\mathrm{op}}
 \le C n(Cn^{1/4})^{s-3}.
\]
For a row path of length $s\ge2$, each endpoint uses $\Hb_i \Xb_i$ from
its own trace. Its absolute contribution is at most
$CL^2(Cn^{1/4})^{s-2}$. A column loop contributes $p\le \gamma_+ n$,
and the inner product at the ends of a column path has absolute value
at most one. The powers of $\sqrt N$ at the means cancel the trace
normalizations except for $N^{-Q}$. Since $N\asymp n$, by
\eqref{sc:excess}, the absolute contribution of the diagram is at most
\begin{equation}\label{sc:diagram}
 C^P L^{2R}N^{-Q} N^{Q-P} n^{\ell+e/4}
 \le (C')^P L^{2R}n^{-(P+R)/3-e/12}.
\end{equation}

\textit{Step 3. Summation over orders.}
Choose the $b$ remaining traces in at most $h^b$ ways. On each such trace, mark a block boundary as its starting point. This costs at most $2k$
and cancels the weight $1/(2k)$. A trace consisting of one open string
uses its closing factor as the boundary. The block types, first factor
types, divisions into traces and the bounded coefficients cost at most
$C^P$, since $b,R\le2P$. This also allows a bounded choice of coordinates
on each trace in part (ii). Pairing the strings and choosing their
orientations costs at most $(CP)^P$. The $P+R$ positive lengths,
counting matched strings once, determine the orders and have sum
at most $2bM$. The number of choices is at most
\[
 \binom{2bM}{P+R}\le
 \left(\frac{2\exp(1)bM}{P+R}\right)^{P+R}.
\]
The denominator absorbs $P^P$. By \eqref{sc:diagram},
$h^b b^{P+R}\le h^{5P}$ and
$(M n^{-1/3})^{P+R}L^{2R}=a^Pa^RL^{-2P}\le a^P$ for large $n$.
There are at most $(2P+1)^3$ choices of $b,R,\ell$ at a given $P$.
Since $(\log n)^5a=o(1)$, the total absolute contribution from the remaining traces, when
there are at least $b_0\ge1$ of them, is bounded by
\begin{equation}\label{sc:sum}
 \sum_{P\ge\lceil b_0/2\rceil}(2P+1)^3(Ch^5a)^P
 \le C(C'h^5a)^{\lceil b_0/2\rceil},
 \qquad 2\le h\le C_0\log n .
\end{equation}
In the expansion of $F_i-F_i^0$,
each trace uses at least one mean and at least one noise position.
No complete pair can occur, so \eqref{sc:sum} with $b_0=h$ proves
\eqref{sc:mix}.

\textit{Step 4. One-dimensional tails.}
Expand $S/\sqrt{v_0}$ in part (ii), using the coefficients
$b_i/\sqrt{v_0}$, where $\bb$ again denotes the coefficient vector. Sum the coordinate labels of each complete pair
before taking absolute values. By \eqref{sc:cov}, its contribution
is $\bb^\top\Sigmab \bb/v_0\le1$, even for differences with variance zero
in the Gaussian comparison. For even $h$, there are at most $(h-1)!!$
pairings on any given even subset of the traces. Use this bound for
the removed traces and apply \eqref{sc:sum} with $b_0=1$ to the
other traces. Including also the diagrams made entirely of complete
pairs, we obtain
\begin{equation}\label{sc:mom}
 \E[|S|^h]\le (1+Ch^5a)\,v_0^{h/2}(h-1)!! .
\end{equation}
When $y^2/v_0\ge2$, choose the nearest even $h$ to $y^2/v_0$, increasing
the fixed multiplier of $\log n$ in \eqref{sc:sum} if necessary.
By Stirling's formula, $(h-1)!!\le C(h/\exp(1))^{h/2}$.
Thus, Markov's inequality and \eqref{sc:mom} give \eqref{sc:tail},
since rounding changes the optimized exponent by a bounded amount.
For smaller $y^2/v_0$, use the bound one.
To prove \eqref{sc:exp} when $2y>v_0$, apply \eqref{sc:tail} with
$v_*\coloneqq y^2/(2y-v_0)\ge v_0$. Then, $y^2/v_*=2y-v_0\le 2C_0\log n$, so \eqref{sc:tail} applies with $2C_0$ in place of $C_0$.
For $2y\le v_0$, the bound one suffices.

\textit{Step 5. A joint comparison by differentiation.}
We compare $\Fb^0$ with $\Gb$ using two and four traces.
Write $\Zb$ for the concatenation of the $mnp$ noise entries. All gradients and the Laplacian $\Delta$ in this step act on these entries. Let $F^0_{ir}$ be the part of $F_i^0$ of total Hermite degree $r$ in
all the noise entries, and define
\[
 D_i^*\coloneqq \sum_{r\ge1}F^0_{ir}/r,\qquad
 \Gamma_{ij}\coloneqq \langle\nabla D_i^*,\nabla F^0_j\rangle .
\]
By the Hermite differential equation, the operator
$\langle \Zb,\nabla\rangle-\Delta$ is multiplication by $r$ on products of
Hermite polynomials of total degree $r$. Thus,
$(\langle \Zb,\nabla\rangle-\Delta)D_i^*=F_i^0$.
Gaussian integration by parts and the chain rule give, for a
continuously differentiable function $\psi$ with bounded derivatives,
\begin{equation}\label{sc:ibp}
 \E[F_i^0\psi(\Fb^0)]=\sum_j\E[\Gamma_{ij}\partial_j\psi(\Fb^0)],
 \qquad \E[\Gamma_{ij}]=\E[F_i^0 F_j^0].
\end{equation}
By \eqref{sc:sum} for two traces without a complete pair,
$|\E[\Gamma_{ij}]-\Sigma_{ij}|\le Ca$.

In $\E[\Gamma_{ij}^2]$, label the first two traces by 1 and 2, and
the other two by 3 and 4. Differentiation removes one position on
each trace. Each inner product identifies two removed positions,
so we can count them as a distinguished pair. For a given diagram,
let $r_u$ count the noise positions of trace $u$ and let $n_{uv}$
count pairs joining traces $u$ and $v$. The number of choices of
distinguished pairs, including the divisions in $D_i^*$, gives a
factor $n_{12}n_{34}/(r_1r_3)\le1$. By \eqref{sc:ibp}, the diagrams in the variance with
no pair joining trace 1 or 2 to trace 3 or 4 cancel. In
the other diagrams, the distinguished pair joins traces 1 and 2, so a complete pair involving trace 1 would have to consist of traces 1 and 2. No pair would then join trace 1 or 2 to
trace 3 or 4. The same argument excludes every complete pair. By
\eqref{sc:sum} with $b_0=h=4$,
\begin{equation}\label{sc:var}
 \operatorname{Var}(\Gamma_{ij})\le Ca^2,\qquad
 \E[|\Gamma_{ij}-\Sigma_{ij}|]\le C'a .
\end{equation}

Let $\Gb$ be independent of $\Zb$. To compare the two laws, define
$\Vb_u\coloneqq \sqrt u \Fb^0+\sqrt{1-u}\,\Gb$ for $0\le u\le1$.
Let $\varphi$ be a bounded twice continuously differentiable function
with bounded first and second derivatives. By \eqref{sc:ibp} and
Gaussian integration by parts in $\Gb$, for $0<u<1$, we have
\[
 \frac{d}{du}\E[\varphi(\Vb_u)]
 =\frac12\sum_{i,j}\E[(\Gamma_{ij}-\Sigma_{ij})
               \partial_{ij}\varphi(\Vb_u)] .
\]
By \eqref{sc:var}, integrating over $0<u<1$ gives
\[
 \left|\E[\varphi(\Vb_1)]-\E[\varphi(\Vb_0)]\right|
 \le Cq^2a\max_{i,j}\|\partial_{ij}\varphi\|_\infty.
\]
We convolve the indicator of a Borel set with the $\mathcal N(0,\eta^2 \Ib_q)$ density.
Each second derivative of this density has $L^1$ norm at most $C/\eta^2$, so the same bound holds for the supremum norm of the corresponding derivative of the convolution. Taking the supremum over the sets
proves \eqref{sc:smooth}.
\end{namedproof}

\subsection{Comparison over several orders}

Under the hypotheses of Lemma~\ref{sc:score}, for each $\eta>0$, we can
couple $\Fb,\Fb^0,\Gb$ so that for every $u>0$,
\begin{equation}\label{sc:joint}
 \Pr\{\max_{i\le q}\max(|F_i-G_i|,|F_i^0-G_i|)>u\}
 \le Cq^2a/\eta^2+4q e^{-u^2/(18\eta^2)}+Cqa/u^2 .
\end{equation}
Indeed, by \eqref{sc:smooth}, we can couple two smoothed vectors with the laws of $\Fb^0+\eta\Db$ and $\Gb+\eta\Db$ to agree except
with probability at most $Cq^2a/\eta^2$. Draw the original variables
conditionally on these vectors, preserving the joint law of $\Fb,\Fb^0$.
The second term bounds the probability that any smoothing perturbation
exceeds $u/3$ in absolute value. By \eqref{sc:mix} with $h=2$ and
Markov's inequality, the last term bounds the probability that any
$|F_i-F_i^0|$ exceeds $u/3$. The triangle inequality gives \eqref{sc:joint}.
We use the Gaussian marginal without conditioning on equality of the smoothed vectors.

Now, we apply \eqref{sc:joint} to sums that reuse the shorter orders at
each comparison. Disjoint ranges of orders give independent increments
in the Gaussian vector.

\begin{corollary}\phantomsection\label{sc:path}
Assume \eqref{sc:hyp}. Let $P_0>0$ be fixed, let $T\to\infty$ with $T\le(\log n)/6$
and define
\begin{equation}\label{sc:horizon}
 J\coloneqq \left\lfloor (T-P_0 T^{1/4})/\log 2\right\rfloor,
 \qquad M\coloneqq 4^J,\qquad t_j\coloneqq m\sum_{k=3}^{4^j}\frac1{2k}
 \quad(0\le j\le J).
\end{equation}
(i) If $q\le\exp(C T^{1/8})$, then there is a coupling of $\Fb,\Fb^0,\Gb$ in
\eqref{sc:center} and \eqref{sc:cov} under which
\begin{equation}\label{sc:coupling}
 \Pr\left\{\max_{i\le q}
     \max(|F_i-G_i|,|F_i^0-G_i|)>\epsilon\right\}
 \le C_\epsilon\exp(-P_0 T^{1/4}/4)
\end{equation}
for every fixed $\epsilon>0$.

(ii) If each replicate uses a single matrix $\Hb$ across orders, then the Gaussian variables corresponding to the centered sums of $S_{4^j}$ over the $m$ replicates have the joint law of a standard Brownian motion at times $t_j$.
\end{corollary}

\begin{namedproof}{Proof of Corollary~\ref{sc:path}}
For every fixed $D_0>0$ and sufficiently large $n$,
$a(\log n)^{D_0}\le\exp(-3P_0 T^{1/4}/2)$.
Indeed, if $T\le(\log n)/12$, then $M\le n^{1/6}$. Otherwise,
$Mn^{-1/3}\le\exp(-2P_0T^{1/4})$ by \eqref{sc:horizon} and $T\le(\log n)/6$, and
$T^{1/4}$ dominates $\log\log n$. In \eqref{sc:joint}, take $u=\epsilon$ and
$\eta=\exp(-P_0T^{1/4}/3)$. Since $\log q=O(T^{1/8})$, the first term
is at most $C\exp\{-5P_0T^{1/4}/6+O(T^{1/8})\}$ and the other two
terms are smaller for large $T$. This proves \eqref{sc:coupling}.
Finally, by \eqref{sc:cov}, disjoint ranges of orders
give independent Gaussian increments. For sums
through $4^j$ and $4^{j'}$ with unchanged weights, the covariance
summed over replicates is $t_{\min(j,j')}$, as required.
\end{namedproof}

\section{Computing the cycle scores}\label{sc:algorithm}

In \eqref{sc:orders}, the polynomial degree increases
with $n$. Even for a diagonal weight matrix, direct expansion by indices
would use $(np)^k$ terms at order $k$. When $\Hb=\Ib_n$, the expansion of
\citet[Prop.~3.1 of the preprint]{schatten} in traces of powers of $\Yb^\top \Yb$ uses integer
partitions and has a term exponential in $\sqrt k$ in its operation bound.
To compute the scores for a general symmetric weight matrix $\Hb$, we use a ratio of two determinants. In the calculation of the reciprocal of the denominator, two auxiliary Gaussian columns on each
side suffice. The resulting perturbation of the numerator has rank
at most four. Thus, we need derivatives of order at most four to combine
the two calculations.

\begin{lemma}\phantomsection\label{sc:compute}
Let $\Hb$ be a real symmetric $n\times n$ matrix and let $\Yb$ be a real
$n\times p$ matrix. Let $M\ge3$ be an integer. There exists an algorithm that evaluates all scores
$C_k(\Hb,\Yb)$ through order $M$ using one square root and polynomially many
exact real arithmetic operations in $n$, $p$ and $M$.
\end{lemma}

\begin{namedproof}{Proof of Lemma~\ref{sc:compute}}
\textit{Step 1. Generating function.}
Let $\Delta$ be the Laplacian in the entries of $\Yb$. On polynomials, the
series for $\mathcal W\coloneqq \exp(-\Delta/2)$ terminates. For an $n\times p$ matrix $\Ab$ of indeterminates, apply this operator to
the coefficients of $\exp(\langle \Yb,\Ab\rangle_F)$. By the Hermite generating function, $\mathcal W F=:\!F\!:$ for every polynomial $F$ in the entries of $\Yb$. For formal variables $s,t$, define
\[
 D_s(\Yb)\coloneqq \det(\Ib_{p}-s^2\Yb^\top \Hb \Yb),\qquad
 P_s(\Yb)\coloneqq \mathcal W D_s(\Yb),\qquad G_t(\Yb)\coloneqq \mathcal W(1/D_t(\Yb)).
\]
We apply $\mathcal W$ to formal power series coefficient by coefficient.
Since $D_0=1$, the coefficients of the reciprocal are polynomials.
Use the formula for $C_k$ in \eqref{sc:orders} also for $k=1,2$. We differentiate the determinant and expand
$(\Ib_{p}-t^2\Yb^\top \Hb \Yb)^{-1}$ at zero. Since
$\operatorname{tr}\{(\Yb^\top \Hb \Yb)^k\}=\operatorname{tr}\{(\Hb \Yb \Yb^\top)^k\}$,
we obtain
\begin{equation}\label{sc:generating}
 -\frac t2\left.\partial_s\,\mathcal W(D_s/D_t)\right|_{s=t}
 =\sum_{k\ge1}t^{2k}\mathcal W\operatorname{tr}\{(\Yb^\top \Hb \Yb)^k\}
 =\sum_{k\ge1} t^{2k}N^k C_k(\Hb,\Yb).
\end{equation}

\textit{Step 2. Derivatives of order at most four.}
For an ordered list $I$ of entry positions of $\Yb$, with repetitions
allowed, let $\partial_I$ denote the corresponding mixed derivative.
We show that
\begin{equation}\label{sc:four}
 \mathcal W(D_s/D_t)=\sum_{l=0}^4\frac{(-1)^l}{l!}
    \sum_{I:\,|I|=l}(\partial_I P_s)(\partial_I G_t).
\end{equation}
First, assume $\Hb$ is positive definite. Let $\Ub$ and $\Vb$ be independent
matrices of sizes $n\times 2$ and $p\times 2$, respectively.
For $j=1,2$, draw the columns $\Ub_{\cdot j}\overset{\mathrm{i.i.d.}}{\sim}\mathcal N(0,\Hb)$ and $\Vb_{\cdot j}\overset{\mathrm{i.i.d.}}{\sim}\mathcal N(0,\Ib_p)$. Set $\Ab\coloneqq \Ub \Vb^\top$. For one
column pair, integrating over the column of $\Ub$ and then the column of
$\Vb$ gives the inverse square root of $D_t(\Yb)$. Thus, near zero and hence coefficientwise,
\begin{equation}\label{sc:recip}
 1/D_t(\Yb)=\E[\exp(t\langle \Yb,\Ab\rangle_F)] .
\end{equation}
Moving $\Delta$ past this exponential adds
$2t\langle \Ab,\nabla\rangle_F+t^2\|\Ab\|_F^2$ to the operator on the
remaining factor. All three operators commute. Exponentiating and
using the translation by $-t\Ab$ gives
\begin{equation}\label{sc:translate}
 \mathcal W\{D_s(\Yb)\exp(t\langle \Yb,\Ab\rangle_F)\}
 =\exp(t\langle \Yb,\Ab\rangle_F-t^2\|\Ab\|_F^2/2)P_s(\Yb-t\Ab).
\end{equation}
By the block determinant formula,
\[
 D_s(\Yb)=\det\begin{pmatrix}\Ib_n&s\Hb \Yb\\s\Yb^\top&\Ib_{p}\end{pmatrix}.
\]
On replacing $\Yb$ by $\Yb+v\Ab$, the coefficient of $v$ in the block
matrix has rank at most four. By multilinearity in columns, the
determinant has degree at most four in $v$. Translation commutes
with $\mathcal W$, so the same bound holds for $P_s(\Yb+v\Ab)$.
In \eqref{sc:translate}, expand $P_s(\Yb-t\Ab)$ through order four and
average. By \eqref{sc:recip} and \eqref{sc:translate} at $s=0$,
the expectation of the exponential times a product of entries of $t\Ab$
indexed by $I$ is $\partial_I G_t$. This proves \eqref{sc:four}.
Both sides have coefficients polynomial in the independent entries
of $\Hb$. Since they agree on an open set, they agree on all real
symmetric matrices.

\textit{Step 3. The numerator.}
For scalar variables $u,v$, define
\[
 D_{s,u,v}\coloneqq \det\begin{pmatrix}
 \Ib_n+u\Hb & s\Hb \Yb\\s\Yb^\top & (1+v)\Ib_{p}
 \end{pmatrix}.
\]
To calculate its Laplacian, rotate the rows of $\Yb$ to diagonalize $\Hb$
with entries $h_i$. Such a rotation preserves the Laplacian.
We sum over $I\subseteq\{1,\ldots,n\}$ and $J\subseteq\{1,\ldots,p\}$
of equal size. Write $\Yb_{I,J}$ for the corresponding submatrix. By the Cauchy--Binet formula, we obtain
\[
 D_{s,u,v}=\sum_{|I|=|J|}
 (-s^2)^{|I|}\prod_{i\in I}h_i
 \left\{\prod_{i\notin I}(1+uh_i)\right\}(1+v)^{p-|J|}\det(\Yb_{I,J})^2 .
\]
The Laplacian of
a squared minor sums twice the squares of the minors formed by
deleting one row and one column, since a minor is affine in each
entry. For a given smaller minor, summing over the possible deleted
rows differentiates the product in $u$. Summing over deleted columns
differentiates the power of $1+v$. Restoring the additional
factor $-s^2$ gives $\Delta D_{s,u,v}=-2s^2\partial_u\partial_v D_{s,u,v}$.
Write $[u^jv^j]$ for extraction of the coefficient of $u^jv^j$. Thus, by the power series for $\mathcal W$,
\begin{equation}\label{sc:num}
 P_s(\Yb)=\sum_{j=0}^{\min(n,p)} s^{2j}j!\,[u^j v^j]D_{s,u,v}.
\end{equation}

\textit{Step 4. The reciprocal.}
We must account for the term $\|\Ab\|_F^2$ in \eqref{sc:translate}.
For $\Ub$ with columns $\Ub_{\cdot1},\Ub_{\cdot2}$, let
$\gb(\Ub)\coloneqq (\|\Ub_{\cdot1}\|^2,\|\Ub_{\cdot2}\|^2,\Ub_{\cdot1}^\top \Ub_{\cdot2})^\top$. By expanding the square,
\[
 \|\Ub \Vb^\top\|_F^2=\gb(\Ub)^\top\operatorname{diag}(1,1,2)\gb(\Vb).
\]
For two triples of variables $\xb,\yb$, define
\[
 \Sb(\xb)\coloneqq \begin{pmatrix}2x_1&x_3\\x_3&2x_2\end{pmatrix},\quad
 \Bb\coloneqq \begin{pmatrix}
 \Sb(\xb)\otimes \Ib_n &t \Ib_2\otimes \Yb\\
 t \Ib_2\otimes \Yb^\top & \Sb(\yb)\otimes \Ib_{p}
 \end{pmatrix}.
\]
Let $\Xib\coloneqq \operatorname{diag}(\Hb,\Hb,\Ib_{p},\Ib_{p})$. For positive
definite $\Hb$, the Gaussian integral with covariance $\Xib$ gives,
near the origin,
\[
 \det(\Ib_{2n+2p}-\Xib \Bb)^{-1/2}
 =\E[\exp\{t\langle \Yb,\Ab\rangle_F+\xb^\top \gb(\Ub)+\yb^\top \gb(\Vb)\}].
\]
Use the series with constant coefficient one. For a triple
$\alphab$ of nonnegative integers, let $|\alphab|\coloneqq \sum_i\alpha_i$ and
$\alphab!\coloneqq \prod_i\alpha_i!$. For a triple $\xb$, write $\xb^\alphab\coloneqq \prod_i x_i^{\alpha_i}$. Extracting $[\xb^\alphab \yb^\alphab]$
produces the moment of $\gb(\Ub)^\alphab \gb(\Vb)^\alphab$ in the exponential
weight with divisor $(\alphab!)^2$. The expansion of
$\exp(-t^2\|\Ab\|_F^2/2)$ needs divisor $\alphab!$ and the first two
entries have an additional factor $1/2$ in the exponent. Thus, by
\eqref{sc:translate} at $s=0$,
\begin{equation}\label{sc:denom}
 G_t(\Yb)=\sum_{\alphab\ge0}
 \frac{(-t^2)^{|\alphab|}\alphab!}{2^{\alpha_1+\alpha_2}}
 [\xb^\alphab \yb^\alphab]\det(\Ib_{2n+2p}-\Xib \Bb)^{-1/2}.
\end{equation}
As in Step~2, coefficientwise polynomial identities extend
\eqref{sc:denom} to all real symmetric $\Hb$.

\textit{Step 5. Number of operations.}
For each list $I=(i_1,\ldots,i_l)$ in \eqref{sc:four}, introduce variables $z_1,\ldots,z_l$ and replace $\Yb$
in \eqref{sc:num} and \eqref{sc:denom} by
$\Yb+\sum_{j=1}^l z_j \Eb_{i_j}$, where $\Eb_{i_j}$ has its only unit entry
at $i_j$ and zeros elsewhere. Extracting $[z_1\cdots z_l]$ computes
$\partial_I$ even when positions repeat. This uses at most four extra
variables and $O((np)^4)$ lists. In \eqref{sc:denom}, retain total degree
at most $2M$ in $t,\xb,\yb$ since replacing $\xb^\alphab \yb^\alphab$ by
$t^{2|\alphab|}$ preserves degree. For \eqref{sc:num}, the determinant
has degree $O(n+p)$. Each coefficient array has polynomial
size since the number of variables is bounded. We compute determinants
by Newton's identities using traces of powers and expand the inverse
square root at one by the binomial series through degree $2M$.
All these operations, including the multiplication, differentiation
and extraction in \eqref{sc:four} and \eqref{sc:generating}, have
polynomial cost. We compute $N=\sqrt{np}$ once. By
\eqref{sc:generating}, we divide the coefficient of $t^{2k}$ by $N^k$
to obtain $C_k(\Hb,\Yb)$.
\end{namedproof}

\section{Product of two likelihoods}\label{lik:angle-section}

To bound the probability of estimating the covariance within a prescribed tolerance, we retain the entire graph and feature matrix. For two population laws, we integrate the product of their densities at the \emph{same} observation. We first bound this integral at a given angle between the two unobserved directions. We then restrict each likelihood separately to reduce the contribution of nearly aligned directions.

Consider $\theta\coloneqq (D,\tau_\theta,\nu_\theta,v)$ and $\theta'\coloneqq (D,\tau_{\theta'},\nu_{\theta'},v')$ with the same propensity distribution and recovery parameter $\lambda$. The interactions $\tau_\theta,\tau_{\theta'}$ have the same sign. Let $c_g\coloneqq D\E[a^2]$. Use subscripts $\theta$ and $\theta^\prime$ on $q,r,\fb$ to distinguish the conditional means and profiles of the two laws. With the degree laws $\varpi,\varpi^*$, define
\begin{equation}\label{lik:inner}
 \begin{aligned}
 \rho&\coloneqq \tau_\theta\tau_{\theta'},& J_{\theta\theta'}&\coloneqq \langle r_\theta,r_{\theta'}\rangle_{\varpi^*},&
 S_{\theta\theta'}&\coloneqq \langle q_\theta,q_{\theta'}\rangle_\varpi+\frac{D\rho J_{\theta\theta'}^2}{1-c_g\rho},\\
 \Delta&\coloneqq \|\fb_\theta-\fb_{\theta'}\|,&
 \nu_\theta^2 S_{\theta\theta}&=\lambda,& \nu_\theta\nu_{\theta'} S_{\theta\theta'}&=\lambda(1-\Delta^2/2).
 \end{aligned}
\end{equation}
In particular, $S_{\theta\theta'}$ involves both interactions. Let $a_{\min}\coloneqq a^{(1)}$ and $a_{\max}\coloneqq a^{(\ell)}$. By $0\le b\le2$, $\E[b]=1$ and the bounds on the propensities,
\[
 \E_{\varpi^*}[r_\theta(K)]=\E_\theta[a\sqrt b]\ge a_{\min}/\sqrt2,\qquad
 \varpi_1 r_\theta(1)\ge D a_{\min}e^{-D a_{\max}}/\sqrt2.
\]
Thus, $J_{\theta\theta'}\ge c$ and $S_{\theta\theta}\ge1+c$. We consider $\lambda\le1+o(1)$. For covariance estimation, we impose the bounds of Section~\ref{sec:class}. For community recovery, we take $\theta^\prime=\theta$ under the bounds of Section~\ref{sec:boundary}.

Define the reference law $Q$ for one network as follows. We draw the degree vector $(k_1,\ldots,k_n)$ from $\varpi^{\otimes n}$ conditioned on $\sum_i k_i$ being even. We pair the labeled half-edges uniformly and record the resulting graph. Independently of the graph, we draw $Y_{ij}\overset{\mathrm{i.i.d.}}{\sim}\mathcal N(0,1)$. We include the auxiliary draws for the path matrices under all laws, with the same conditional distribution given the graph. As in \eqref{gr:pathsdef}, all candidates use the same sample from the conditional propensity distributions at the true degree law. We write $x_i\coloneqq z_i\sqrt{b_i}$, $\Xb\coloneqq \xb/\sqrt n$, $\Ub\coloneqq \wb/\sqrt{p}$ and
\[
 \Mb_\theta\coloneqq \sqrt{N\nu_\theta}\,\Xb \Ub^\top .
\]
Under $\theta$, the feature matrix $\Yb$ has conditional mean $\Mb_\theta$. A \emph{restriction} retains the joint law of the observations and latent variables on an event. Its observation marginal has density $L_\theta$ relative to $Q$, with integral equal to the probability retained.

In $\E_Q[L_\theta L_{\theta'}]$, use primes on the second latent draw. Let $\mathcal M_{\theta\theta'}$ denote the corresponding measure on the observation and the two latent draws, before integrating out either draw, and write $\mathcal M^y_{\theta\theta'}$ for its image under
\begin{equation}\label{lik:cosine}
 R\coloneqq \frac{\wb^\top \wb'}{\|\wb\|\|\wb'\|},\qquad y\coloneqq \sqrt{p}\,|R|.
\end{equation}

To see where further restrictions enter, write $g$ for the graph and
auxiliary draws, $\xi$ for the latent variables and $Q_G$ for the law
of $g$ under $Q$. Write the joint law before observing $\Yb$ as
$Q_G(dg)A_\theta(g,d\xi)$. The mass of $A_\theta(g,\cdot)$ is the marginal
density of $g$ relative to $Q_G$. For initial restrictions $\mathcal D_\theta,\mathcal D_{\theta'}$
on the two draws and a nonnegative function $F$, completing the square gives
\begin{equation}\label{lik:kernel}
\begin{aligned}
 \int F\,d\mathcal M_{\theta\theta'}
 &=\int Q_G(dg) A_\theta(g,d\xi) A_{\theta'}(g,d\xi')\,
 \ind_{\mathcal D_\theta}\ind_{\mathcal D_{\theta'}}e^{\langle \Mb_\theta,\Mb'_{\theta'}\rangle_F}\\
 &\qquad{}\times\E_\Zb[F(g,\xi,\xi',\Mb_\theta+\Mb'_{\theta'}+\Zb)] ,
\end{aligned}
\end{equation}
where $Z_{ij}\overset{\mathrm{i.i.d.}}{\sim}\mathcal N(0,1)$ and the inner product
in the exponent is the Frobenius inner product. We apply restrictions
involving $\Yb$ inside the expectation.

\subsection{A conditional moment bound}

The graph calculation uses the following inequality when both latent draws have the same law. The last term in \eqref{lik:loading-bound} may have either sign at a given degree. Its average over degrees vanishes.

\begin{lemma}\phantomsection\label{lik:loading}
Let $V,V'$ be independent with the same law on $[0,\sqrt 2]$. Let $0\le\alpha,\beta\le1$. Write $q\coloneqq \E[V^2]$, $r\coloneqq \E[V]$, $A\coloneqq \E[\cosh(\beta VV')\mid V]$ and $B\coloneqq \E[\sinh(\beta VV')\mid V]$. Then
\begin{equation}\label{lik:loading-bound}
 \E[\log(A+\alpha B)]\le
 \frac{\beta^2q^2}{2}+\log(1+\alpha\beta r^2)-\frac{3}{32}\beta^4(q-1).
\end{equation}
\end{lemma}

\begin{namedproof}{Proof of Lemma~\ref{lik:loading}}
The result at $\beta=0$ is immediate. Let $\beta>0$ and $M_j\coloneqq \E[V^j]$. For $t\in[0,2]$, the power series give
\[
 \cosh t\le1+t^2/2+t^4/20,\qquad
 \sinh t\le t+0.21t^3 .
\]
Indeed, after division by $t^4$ and $t^3$, the first two terms of the respective remainders contribute at most $1/24+4/720$ and $1/6+4/120$. The series starting at the next terms $16/8!$ and $16/7!$ at $t=2$ have successive ratios at most $4/56$.

\textit{Step 1. The even terms.}
For $u_0\coloneqq \beta^2 V^2 q/2$, use $\log t\le t-1$ and $e^{u_0}\ge1+u_0+u_0^2/2$ to obtain
\[
 \log A-u_0\le Ae^{-u_0}-1
 \le\frac{\beta^4 V^4(M_4/20-q^2/8)}{1+u_0+u_0^2/2}.
\]
Since $u_0\le q$ and $q^2\le M_4\le2q$, we have
\begin{equation}\label{lik:even}
 \frac{\E[\log A]-\beta^2q^2/2}{\beta^4}
 \le
 \begin{cases}
 q^2(0.8-q)_+/4,&0\le q<1,\\
 -q^3(q-0.8)/\{8(1+q+q^2/2)\},&1\le q\le2.
 \end{cases}
\end{equation}

\textit{Step 2. The odd terms.}
If $q=r^2$, then $V$ is constant and $B/A=\tanh(\beta r^2)\le\beta r^2$.
Thus, the odd contribution is at most $\log(1+\alpha\beta r^2)$.
For $q>r^2$, we have $q<2$. Let $D_0\coloneqq (0.21M_3-rq/2)_+$ and $y_0\coloneqq \alpha\beta$. Since $A\ge 1+u_0$, we have $B/A\le\beta Vr+\beta^3 V^3D_0$. By concavity of the logarithm and monotonicity of $t/(1+y_0rt)$,
\[
 \E[\log(1+\alpha B/A)-\log(1+y_0 rV)]
 \le \frac{y_0\beta^2D_0\sqrt2 q}{1+y_0r\sqrt2}.
\]
Integrating the derivative of $\log(1+t)$ between $a,b\ge0$ gives
\[
 \log(1+a)-\log(1+b)
 \le \frac{a-b}{1+b}-\frac{(a-b)^2}{2(1+b)(1+\max(a,b))}.
\]
Apply this with $a=y_0rV$ and $b=y_0r^2$. Combining the bounds gives
\begin{align*}
 &\E[\log(1+\alpha B/A)]-\log(1+y_0r^2)\\
 &\qquad\le\frac{y_0\beta^2D_0\sqrt2 q-y_0^2r^2(q-r^2)/\{2(1+y_0 r^2)\}}
 {1+y_0r\sqrt2}
 \le\frac{\beta^4 q^2D_0^2}{r^2(q-r^2)}.
\end{align*}
For the last inequality, let $a_0\coloneqq \beta^2D_0\sqrt2 q$ and $d_0\coloneqq r^2(q-r^2)$.
Completing the square bounds the numerator by
$a_0^2(1+y_0r^2)/(2d_0)$. Now use $1+y_0r^2\le1+y_0r\sqrt2$.

Let $C_0\coloneqq M_3-rq=\operatorname{Cov}(V,V^2)$. Since $0\le C_0\le r(2-q)$,
\[
 D_0=(0.21 C_0-0.29rq)_+
 \le C_0(0.42-0.5q)_+/(2-q).
\]
By the Cauchy--Schwarz inequality, $C_0^2\le(q-r^2)q(2-q)$. Since $r\ge q/\sqrt2$, it follows that
\begin{equation}\label{lik:odd}
 \frac{\E[\log(1+\alpha B/A)]-\log(1+y_0r^2)}{\beta^4}
 \le\frac{q(0.84-q)_+^2}{2(2-q)}.
\end{equation}
For constant $V$, the same bound holds by the first calculation in this step, with the right side taken as zero at $q=2$.

\textit{Step 3. Summing the bounds.}
For $q\ge1$, with $t\coloneqq q-1$,
\[
 4q^3(q-0.8)-3(q-1)(1+q+q^2/2)
 =0.8-1.1t+8.4t^2+11.3t^3+4t^4>0.
\]
For $0.84\le q<1$, both upper bounds in \eqref{lik:even} and \eqref{lik:odd} vanish. For $q<0.84$, replacing $0.8$ by $0.84$ in \eqref{lik:even} and multiplying by $32(2-q)$ reduces \eqref{lik:loading-bound} to
\[
 G(q)\coloneqq 3(1-q)(2-q)-8q(0.84-q)(1.68-q^2)\ge0.
\]
With $t\coloneqq q-0.6$, we have
\[
 G(q)=0.15936-0.216t+t^2(11.256-12.48t-8t^2).
\]
On $[-0.6,0.24]$, the concave quadratic in parentheses has minimum
$7.8$ at the right endpoint. The linear part is at least $0.10752$.
This proves \eqref{lik:loading-bound}.
\end{namedproof}

\subsection{A bound at each angle}

\begin{lemma}\phantomsection\label{lik:angle}
For each $0<\eta<1$ and each law, there exists an event of probability at least $1-\eta$ determined by the graph, auxiliary draws and latent variables.
On this event, we have \eqref{gr:mixed} and $|\|\Ub\|^2-1|\le C_\eta/\sqrt n$.
The restrictions to these events satisfy the following bounds simultaneously for all pairs $\theta,\theta'$ as in \eqref{lik:inner} for which either $\theta=\theta'$ or both laws satisfy $\inf_k q(k)\ge2/3$.

(i) For every such pair, the measure $\mathcal M^y_{\theta\theta'}$ in \eqref{lik:cosine} has a density that vanishes outside $[0,\sqrt{p}]$. On this interval,
\begin{equation}\label{lik:angular}
 \frac{d\mathcal M^y_{\theta\theta'}}{dy}
 \le C_\eta\left[
 \exp\left\{\left(\frac{\lambda-1}2+\frac{C_\eta}{\sqrt n}
                    -c\Delta^2\right)y^2-\frac{y^4}{4p}\right\}
 +e^{-cn}\right].
\end{equation}
(ii) Let $y\in[0,\sqrt p]$ be fixed.
Suppose that, for every pair of retained draws with $\sqrt p\,|R|=y$, the conditional probability of further restrictions under the Gaussian law with mean $\Mb_\theta+\Mb'_{\theta'}$ is at most $\psi(y)$.
Then the density at $y$ under these further restrictions is at most $\psi(y)$ times the right side of \eqref{lik:angular}.

Under the assumptions of Proposition~\ref{pr:recovery}(i), for $\theta^\prime=\theta$, the same conclusions hold except that we omit \eqref{gr:mixed}.
\end{lemma}

\begin{namedproof}{Proof of Lemma~\ref{lik:angle}}

\textit{Step 1. Restriction of the empirical distribution.}
We bound the error of empirical averages of smooth functions of the loading. Let $L_0\coloneqq \sum_i k_i$ be the sum of the observed degrees $k_i$, let $V_i\coloneqq \sqrt{b_i}$ and let $k\mid(a,b)\sim\operatorname{Pois}(Da)$ in the population. For each integer $j\ge0$ and $0\le t\le\sqrt2$, define
\[
 U_j(t)\coloneqq n^{-1}\sum_{i=1}^n\mathbf 1_{\{k_i=j,\ V_i\ge t\}}-
 \Pr_\theta(k=j,\sqrt b\ge t).
\]
For a constant $K_0=K_0(\eta)$, we require
\begin{align}
 |L_0-Dn|+\left|\sum_i a_i z_i\right|+\left|\sum_i k_i z_i\right|+
 \left|\|\wb\|^2-p\right|&\le K_0\sqrt n,\label{lik:signs}\\
 \sum_{j\ge0}(1+j)^2\left(|U_j(0)|+\int_0^{\sqrt 2}|U_j(t)|\,dt\right)
 &\le K_0/\sqrt n.\label{lik:emp}
\end{align}
In particular, $|L_0-Dn|\le K_0\sqrt n$. For a family of continuously differentiable functions $f_j$ on $[0,\sqrt2]$, by writing $f_j(V_i)=f_j(0)+\int_0^{V_i}f'_j(t)\,dt$, we see that \eqref{lik:emp} bounds the discrepancy of the empirical and population averages by $A K_0/\sqrt n$ whenever $|f_j(0)|+\sup_t|f'_j(t)|\le A(1+j)^2$.

To verify these restrictions, condition on the marks $(a_i,b_i)$ and signs $z_i$ of one or two specified vertices. For one vertex, the degree generating function is $(1+Da_i(s-1)/n)^{n-1}$. It differs from $\exp(Da_i(s-1))$ by $O(n^{-1})$ on $|s|\le2$. For two vertices $i,j$, each outside vertex contributes the factor
\[
 1+\frac{D}{n}\{a_i(s-1)+a_j(t-1)\}+O(n^{-2})
\]
on $|s|,|t|\le2$, since the probability of both edges is $O(n^{-2})$. These factors are independent across outside vertices and the direct edge contributes $1+O(n^{-1})$. Thus, the joint generating function differs from the product of the Poisson generating functions by $O(n^{-1})$ on this domain.

We can multiply by bounded functions of the specified marks and signs before averaging. By Cauchy's coefficient formula, the bias of the empirical frequency in $U_j(t)$ is at most $C2^{-j}/n$ in absolute value. The covariance of two distinct summands is at most $C4^{-j}/n$ in absolute value and each variance is at most $C2^{-j}$. Hence, $\|U_j(t)\|_{L^2}\le C2^{-j/2}/\sqrt n$. By the triangle inequality in $L^2$, the left side of \eqref{lik:emp} has second moment $O(1/n)$. In particular, $\E_\theta[(L_0/n-D)^2]=O(1/n)$. Using $z_i,z_j$ as multipliers and summing the coefficient bounds with weights $jj'$ for degrees $j,j'$ gives $\E_\theta[(\sum_i k_i z_i)^2]\le Cn$. By independence, the variance of $\sum_i a_i z_i$ is $n\E[a^2]$ and that of $\|\wb\|^2$ is $2p\le2\gamma_+ n$. By Markov's inequality, we can choose $K_0$ so that \eqref{lik:signs} and \eqref{lik:emp} hold with probability at least $1-\eta/2$.

For community recovery, we retain just \eqref{lik:signs} and \eqref{lik:emp}. The preceding estimates use the upper bounds on $D$ and $a$ and hold uniformly even when propensity values approach one another or their probabilities tend to zero. For covariance estimation, we also require \eqref{gr:mixed} simultaneously for all candidates. By Lemma~\ref{gr:paths}, this extra restriction excludes probability at most $\eta/2$ for sufficiently large $n$.

\textit{Step 2. The graph and Gaussian factors.}
Under $\theta$, the pair $(a,b)$ has law $v$. Given the degrees in the reference integral, we draw the pairs $(a_i,b_i)$ independently. At degree $j$, their conditional density with respect to $v$ is
\[
 \frac{a^j e^{-Da}}{\E_\theta[a^j e^{-Da}]}.
\]
We draw $z_i\overset{\mathrm{i.i.d.}}{\sim}\operatorname{Unif}\{-1,1\}$ and $\wb\sim\mathcal N(0,\Ib_p)$ independently of each other and of the degrees and marks. Let $\varrho_{\mathrm{even}}$ be the probability of even $L_0$ before conditioning and let $\varrho_{ij}\coloneqq Da_i a_j(1+\tau_\theta z_i z_j)/n$. A simple graph with edge set $\mathcal E$ has pairing probability $\prod_i k_i!/(L_0-1)!!$. On dividing by the reference probability, the factorials cancel against the Poisson masses. The graph factor inside the latent integral is
\begin{equation}\label{lik:graph}
 \varrho_{\mathrm{even}}\frac{(L_0-1)!!}{(Dn)^{L_0/2}}\exp\left(D\sum_i a_i\right)
 \prod_{i<j,\,ij\notin\mathcal E}(1-\varrho_{ij})\prod_{ij\in\mathcal E}(1+\tau_\theta z_i z_j).
\end{equation}
The conditional law of the auxiliary draws given the graph is the same under $\theta$ and $Q$, so it cancels from the ratio. The density vanishes on nonsimple graphs. Omitting the diagonal and the $L_0/2$ edges in the sum of the $\varrho_{ij}$ costs $O(1)$. By $\log(1-\varrho)\le-\varrho$ and \eqref{lik:signs}, the log of the exponential and nonedge factors in \eqref{lik:graph} is at most
\[
 \frac{Dn}2-\frac{D}{2n}\left(\sum_i a_i-n\right)^2
 -\frac{D\tau_\theta}{2n}\left(\sum_i a_i z_i\right)^2+O(1)
 \le Dn/2+O_\eta(1).
\]
This uses the restriction on $\sum_i a_i z_i$ when $\tau_\theta<0$. By Stirling's formula and $|L_0-Dn|\le K_0\sqrt n$, the log of all factors except the edge product is bounded by
\[
 \{Dn-L_0+L_0\log(L_0/(Dn))\}/2+O_\eta(1)=O_\eta(1).
\]

For the features, completing the square in the product of Gaussian likelihoods changes the conditional mean to $\Mb_\theta+\Mb'_{\theta'}$ and gives the factor
\begin{equation}\label{lik:gauss}
 \exp(\langle \Mb_\theta,\Mb'_{\theta'}\rangle_F)=
 \exp\left(\beta\sum_i V_iV'_i\sigma_i\right),\qquad
 \sigma_i\coloneqq z_i z'_i,\qquad \beta\coloneqq \sqrt{\nu_\theta\nu_{\theta'}}\frac{\|\wb\|\|\wb'\|}{N}R.
\end{equation}
We first bound the conditional probability of any additional restrictions at the actual mean $\Mb_\theta+\Mb'_{\theta'}$ by $\psi(y)$ as in part~(ii).
For $\theta=\theta'$, we will apply Lemma~\ref{lik:loading}, but $|\beta|$ can exceed one when $p>n$.
We therefore set $\beta_0\coloneqq \operatorname{sign}(\beta)\min\{|\beta|,1\}$ for $\theta=\theta'$ and $\beta_0\coloneqq \beta$ for $\theta\ne \theta'$.

We still retain \eqref{lik:emp} for both draws. Taking $f_j(t)=t^2$ for every $j$ and using $\E[b]=1$, we obtain
$n^{-1}\sum_i V_i^2=1+O_\eta(n^{-1/2})$, and the same estimate holds for the second draw.
By the Cauchy--Schwarz inequality, $\sum_i V_iV'_i\le n(1+o(1))$.
For $\theta=\theta'$, since $S_{\theta\theta}\ge1+c$ and $t-1\le(t^2-1)/2$ for $t\ge1$, we have
\begin{equation}\label{lik:truncate}
 (\beta-\beta_0)\sum_i V_iV'_i\sigma_i
 \le n(1+o(1))(|\beta|-1)_+
 \le \frac{nS_{\theta\theta}}2(\beta^2-\beta_0^2).
\end{equation}
Thus, to bound the exponent in \eqref{lik:gauss} from above, we can replace $\beta$ by $\beta_0$ and add $nS_{\theta\theta'}(\beta^2-\beta_0^2)/2$. For $\theta\ne \theta'$, this term is zero.

We can now drop \eqref{lik:emp} for the second draw. For covariance estimation, we also drop \eqref{gr:mixed} for both draws. In either case, we integrate out the common auxiliary variables. We extend the nonnegative product of edge factors to all pairings. We keep the restrictions on $\sum_i k_i z_i$ and $\sum_i k_i z'_i$ until we have averaged these factors.

\textit{Step 3. Averaging the pairing.}
For given signs, assign color $(z_i,z'_i)$ to each half-edge at vertex $i$. Let $\Nb$ be the vector of four color counts and let $\omega\coloneqq L_0^{-1}\sum_i k_i\sigma_i$. Let $W$ be the product of $(1+\tau_\theta z_iz_j)(1+\tau_{\theta'}z'_iz'_j)$ over the $L_0/2$ pairs in the pairing, where $i$ and $j$ are the vertices of the two half-edges. We use the function
\begin{equation}\label{lik:G}
 G(h)\coloneqq h\sum_i k_i\sigma_i-\frac{L_0}2\log\{1+(1+\rho^{-1})\sinh^2 h\}.
\end{equation}
Let $t\in[-1,1]$ solve $\omega=(1+\rho)t/(1+\rho t^2)$ and define $h_*\coloneqq \operatorname{arctanh}(\rho t)$. The map from $t$ to $\omega$ is strictly increasing onto $[-1,1]$. Let $0<\omega_0<1$ be fixed. Write $\E_{\mathrm{pair}}$ for expectation over the uniform pairing given the degrees and signs. We show that, under \eqref{lik:signs} for both draws,
\begin{equation}\label{lik:hist}
 \E_{\mathrm{pair}}[W]\le e^{G(h_*)}
 \begin{cases}
 C_\eta,&|\omega|\le\omega_0,\\
 \exp(o(n)),&|\omega|>\omega_0.
 \end{cases}
\end{equation}

Indeed, a random pairing has the same color distribution as independent uniform colors grouped in pairs conditional on $\Nb$. Write $(z,z^\prime)$ and $(\widetilde z,\widetilde z^\prime)$ for the two colors in a pair. Weighting the uniform law of a pair by $(1+\tau_\theta z\widetilde z)(1+\tau_{\theta'} z'\widetilde z')$ gives a probability law. Under this law, the two product signs $\sigma,\widetilde\sigma$ have mean zero and correlation $\rho$. Thus, $\E_{\mathrm{pair}}[W]$ is the ratio of the probabilities of $\Nb$ under independent weighted pairs and under uniform colors.

Let $I(\omega)\coloneqq \sum_{s=\pm1}(1+s\omega)\log(1+s\omega)/2$ with $0\log 0\coloneqq 0$. For uniform colors, the number of positive product signs is binomial with parameters $L_0,1/2$. Within each product sign group, the number of positive first signs has a binomial distribution with success probability $1/2$. Its departure from half the group size is $(\sum_i k_i z_i\pm\sum_i k_i z'_i)/4$. For $|\omega|\le\omega_0$, both groups have size of order $L_0$. By Stirling's formula, the denominator is at least $c_\eta L_0^{-3/2}e^{-L_0 I(\omega)}$. For all $\omega$, the four color frequencies differ from $(1+s_1s_2\omega)/4$ for color $(s_1,s_2)$ by $O_\eta(n^{-1/2})$. By continuity of entropy and the multinomial formula, the denominator is at least $\exp\{-L_0 I(\omega)-o(n)\}$ uniformly.

We further weight each pair in the numerator by
$(1+t\sigma)(1+t\widetilde\sigma)/(1+\rho t^2)$.
For $|\omega|\le\omega_0$, every ordered pair of colors has probability bounded below since $|\tau_\theta|,|\tau_{\theta'}|<1$ and $|t|$ is bounded away from one. We may therefore draw each pair from the uniform law with a fixed positive probability and from a residual law otherwise. By the binomial tail bound, except with exponentially small probability, at least $cL_0$ pairs come from the uniform law. By the multinomial formula and Stirling's formula, conditional on the indices of these pairs and the remaining colors, the largest atom of their color histogram is $O(L_0^{-3/2})$. For arbitrary $\omega$, we bound the tilted probability of $\Nb$ by one. To undo the tilt, we use $1+\omega\sigma=(1+t\sigma)(1+\rho t\sigma)/(1+\rho t^2)$. Thus,
\[
\begin{aligned}
 &L_0 I(\omega)-\sum_i k_i\log(1+t\sigma_i)+\frac{L_0}2\log(1+\rho t^2)\\
 &\qquad=\sum_i k_i\log(1+\rho t\sigma_i)-\frac{L_0}2\log(1+\rho t^2)=G(h_*).
\end{aligned}
\]
For the last equality, we use $\tanh h_*=\rho t$, so that
$\log(1+\rho t\sigma)=\sigma h_*-\log\cosh h_*$ and
$\cosh^2 h_*(1+\rho t^2)=1+(1+\rho^{-1})\sinh^2 h_*$.
Taking limits at the endpoints proves \eqref{lik:hist}.

For $|\omega|\le\omega_0$, we integrate over $h$ near zero. By differentiation in \eqref{lik:G}, $G'(h_*)=0$ and $|G''(h)|\le Cn$ on bounded intervals. Given a small $h_0>0$, choose $\omega_0$ so that $|\omega|\le\omega_0$ implies $|h_*|\le h_0/2$. By integrating over $|h-h_*|\le n^{-1/2}$, we obtain
\begin{equation}\label{lik:mesh}
 e^{G(h_*)}\le C\sqrt n\int_{-h_0}^{h_0}e^{G(h)}\,dh.
\end{equation}
For $|\omega|>\omega_0$, we bound $e^{G(h_*)}$ by the sum of $e^{G(h)}$ over the at most $L_0+1$ possible values of $h_*$ with $|\omega|>\omega_0$, all bounded away from zero. In either case, the integration or summation range now depends only on the degrees, so we may drop the restrictions on the signs.

\textit{Step 4. Averaging the signs and the second marks.}
We retain \eqref{lik:emp} for the first draw and the restrictions on the two Gaussian norms. In Steps~4 and~5, we treat $\beta$ as a free argument and in Step~6, we evaluate the bound at $\beta_0$.
Given the degrees, $\sigma_i\overset{\mathrm{i.i.d.}}{\sim}\operatorname{Unif}\{-1,1\}$ independently of the second marks. The second marks are conditionally independent across vertices.
We average the product of $\exp(G(h))$ and the exponential in \eqref{lik:gauss} over the signs and second marks. Let $V\coloneqq \sqrt b$ and draw $V'$ from the second law at degree $k$. The logarithm of this average divided by $n$ differs from
\begin{equation}\label{lik:pressure}
 F(h,\beta)\coloneqq \E_\theta\!\left[\log\E_{\theta'}[\cosh(kh+\beta V V')\mid k,V]\right]
 -\frac D2\log\{1+(1+\rho^{-1})\sinh^2 h\}
\end{equation}
by at most $C_\eta(h^2+\beta^2)/\sqrt n$. Indeed, since $VV'\le2$, the logarithm inside the expectation in \eqref{lik:pressure} is at most $(k|h|+2|\beta|)^2/2$, hence at most $C(1+k)^2(h^2+\beta^2)$. Its derivative in $V$ is a weighted average of $\beta V'\tanh(kh+\beta VV')$ and satisfies the same bound in absolute value. Thus, \eqref{lik:emp} bounds the error in the first term of \eqref{lik:pressure}, and \eqref{lik:signs} bounds the error from replacing $L_0/n$ by $D$ in the second term.
For each pair of laws, we seek a function $u\mapsto \mu_u$ on $[0,\infty)$ that locates the center of a quadratic upper bound. For $\theta=\theta'$ and $|\beta|\le1$, or for $\theta\ne \theta'$ and any $\beta\in\mathbb R$, we show that $\mu_u$ can be chosen so that
\begin{equation}\label{lik:Fbound}
 F(h,\beta)\le S_{\theta\theta'}\beta^2/2-c(|\beta|-\mu_{|h|})^2.
\end{equation}
In Step~5, we also show that $c_0 |h|\le \mu_{|h|}\le C_0 |h|$ for $h$ in the bounded integration range. We first reduce the calculation to the conditional loading law. We may replace $h,\beta$ by their absolute values in an upper bound. At degree $k$, write $\alpha\coloneqq \tanh(kh)$,
$A_V\coloneqq \E_{\theta'}[\cosh(\beta V V')\mid k,V]$ and
$B_V\coloneqq \E_{\theta'}[\sinh(\beta V V')\mid k,V]$.
With $c_k\coloneqq r_\theta(k)r_{\theta'}(k)$, we first consider different laws. In this case, we show that
\begin{equation}\label{lik:cross-load}
 \E_\theta[\log(A_V+\alpha B_V)\mid k]\le
 \frac{\beta^2}2 q_\theta(k)q_{\theta'}(k)+\log(1+\alpha\beta c_k).
\end{equation}

Let $q\coloneqq q_{\theta'}(k)$ and $r\coloneqq r_{\theta'}(k)$. Since $q\ge2/3$, we have $(V')^2\le3q$. For $j\ge1$, the conditional moments of orders $2j$ and $2j+1$ are at most $3^{j-1}q^j$ and $3^jr q^j$, respectively. Since $3^{j-1}\le(2j-1)!!$ and $3^j\le(2j+1)!!$, comparison of the power series gives
\[
 A_V+\alpha B_V\le \exp(\beta^2 V^2q/2)(1+\alpha\beta Vr).
\]
By Jensen's inequality, we obtain \eqref{lik:cross-load}.

For $\theta=\theta'$, we have $|\beta|\le1$ in \eqref{lik:Fbound}, so we can apply Lemma~\ref{lik:loading} to $V$ conditional on $k$. Then \eqref{lik:cross-load} holds with the additional term $-3\beta^4(q_\theta(k)-1)/32$ on the right. Its mean under $\varpi$ is zero since $\E_\theta[b]=1$.

\textit{Step 5. Maximization over $\beta$ and $h$.}
We need the negative square in \eqref{lik:Fbound} to integrate over $h$ in Step~6. Let $J\coloneqq J_{\theta\theta'}$, $B\coloneqq c_g\rho<1$ and $a_0\coloneqq D\rho J^2/(1-B)>0$. By factoring $\cosh(kh)$ out of the inner expectation in \eqref{lik:pressure} and averaging \eqref{lik:cross-load} with the correction for equal laws, we obtain
\[
\begin{aligned}
 F(h,\beta)-S_{\theta\theta'}\beta^2/2
 &\le \E[\log\{\cosh(kh)+\beta c_k\sinh(kh)\}]\\
 &\quad-\frac D2\log\{1+(1+\rho^{-1})\sinh^2h\}-\frac{a_0}2\beta^2.
\end{aligned}
\]
Write $P(h,\beta)$ for the right side with $h,\beta\ge0$. Its second derivative in $\beta$ is at most $-a_0$. Define $\mu_h$ as its unique maximizer over $\beta\ge0$. This maximizer is zero at $h=0$. For $h>0$, it is positive. With $t\coloneqq \tanh h$, using $\tanh(kh)\le kt$, we get
\begin{equation}\label{lik:stationary}
 a_0 \mu_h=\E\left[\frac{c_k\tanh(kh)}{1+\mu_h c_k\tanh(kh)}\right]
 < DJt,\qquad J\mu_h<(1-B)t/\rho.
\end{equation}
In particular, $\mu_h\le C_0h$ on bounded intervals. Retaining the term at $k=1$ in the expectation gives $\mu_h\ge c_0h$ on these intervals. Since the degree moments are finite, we may differentiate under the expectation. By the implicit function theorem, $\mu_h$ is differentiable for $h>0$.

Let $G_t(s)\coloneqq (t+s)/(1+ts)$. For $k\ge1$, the $h$ derivative of the logarithm inside the expectation divided by $k$ is
\[
 G_t\left(\frac{\tanh((k-1)h)+\beta c_k}{1+\beta c_k\tanh((k-1)h)}\right)
 \le G_t((k-1)t+\beta c_k).
\]
The function $G_t$ is increasing and concave on $[0,\infty)$. The derivative of $(D/2)\log\{1+(1+\rho^{-1})\sinh^2h\}$ in $h$, divided by $D$, is
$(1+\rho^{-1})t/(1+t^2/\rho)=G_t(t/\rho)$.
By Jensen's inequality with weights $k/D$ and $\E[k(k-1)]=D^2\E[a^2]$,
\[
 \frac1D\frac{d}{dh}P(h,\mu_h)\le G_t(D\E[a^2]t+J\mu_h)-G_t(t/\rho)<0.
\]
Indeed, by \eqref{lik:stationary},
$c_gt+J\mu_h<c_gt+(1-B)t/\rho=t/\rho$.
Thus, the maximum decreases from zero. Since $a_0$ is bounded below uniformly, the second derivative bound gives $P(h,\beta)\le-c(\beta-\mu_h)^2$. This proves \eqref{lik:Fbound}.

\textit{Step 6. The angular integral.}
Combining \eqref{lik:truncate} and \eqref{lik:Fbound} at $\beta_0$, we obtain
\[
 F(h,\beta_0)+\frac{S_{\theta\theta'}}2(\beta^2-\beta_0^2)
 \le\frac{S_{\theta\theta'}}2\beta^2-c(|\beta_0|-\mu_{|h|})^2 .
\]
After normalization, the two independent directions are uniform on the unit sphere in $\mathbb R^{p}$.
By slicing perpendicular to the first direction, the density of $R$ is proportional to $(1-R^2)^{(p-3)/2}$.
Integrating over $|R|\le p^{-1/2}$ bounds the normalizing factor by $C\sqrt{p}$.
By $\log(1-R^2)\le-R^2-R^4/2$, the density of $y$ on $[0,\sqrt{p}]$ is at most $C\exp\{-y^2/2-y^4/(4p)\}$.
By \eqref{lik:cosine} and \eqref{lik:gauss}, $n\beta^2=\nu_\theta\nu_{\theta'}\|\Ub\|^2\|\Ub'\|^2 y^2$. Hence, by \eqref{lik:inner} and \eqref{lik:signs},
\[
 n S_{\theta\theta'}\beta^2/2-y^2/2
  =\left\{\frac{\lambda-1}{2}-\frac{\lambda\Delta^2}{4}+O_\eta(n^{-1/2})\right\}y^2 .
\]
For $\theta^\prime=\theta$, we have $\Delta=0$, so this bound requires no positive lower bound on $\lambda$. For distinct laws, Section~\ref{sec:class} bounds $\lambda/4$ away from zero. Since $|h|\le C \mu_{|h|}$ and $n\beta_0^2\le n\beta^2\le Cy^2$, the error $C_\eta\sqrt n(h^2+\beta_0^2)$ from Step~4 is at most
\[
 \frac{cn}{2}(|\beta_0|-\mu_{|h|})^2+C_\eta y^2/\sqrt n
\]
for sufficiently large $n$, where $c$ is the constant in \eqref{lik:Fbound}. Thus, we retain half the negative quadratic term.

For $|\omega|>\omega_0$, we have $|h_*|\ge c_0'>0$. Since $|\beta_0|\le C\sqrt{\gamma_+}|R|$, for sufficiently small $|R|$, the remaining negative square is bounded away from zero in magnitude at $h_*$. When $|R|$ is bounded away from zero, the quartic term $-p |R|^4/4$ is at most $-cn$. Thus, the sum of all contributions with $|\omega|>\omega_0$, including the factor $\exp(o(n))$ in \eqref{lik:hist}, is exponentially small.

To integrate over $[-h_0,h_0]$, we differentiate \eqref{lik:stationary}. For $h\ge0$ in this interval, using the term at degree one in the numerator, we have
\[
 \mu_h'=
 \frac{\E[c_k k\operatorname{sech}^2(kh)/(1+\mu_hc_k\tanh(kh))^2]}
 {a_0+\E[(c_k\tanh(kh)/(1+\mu_hc_k\tanh(kh)))^2]}
 \ge c.
\]
Hence,
\[
 \sqrt n\int_{-h_0}^{h_0}\exp\{-cn(|\beta_0|-\mu_{|h|})^2\}\,dh\le C .
\]
This cancels the factor $\sqrt n$ in \eqref{lik:mesh}. Integrating over the remaining marks, degrees and norms against probability measures gives \eqref{lik:angular}. For part~(ii), the factor $\psi(y)$ from Step~2 remains unchanged throughout the integration at fixed $y$.
\end{namedproof}

\section{Testing the residual at a given angle}\label{app:probes}

In the product of two likelihoods, the mean of the Gaussian matrix is the sum of two rank-one matrices. We subtract the first matrix and use its right singular vector as the initial direction to test for the second matrix. When the absolute cosine of the directions has order $r$, a block of order $1/r$ pairs of matrix multiplications gives both error probabilities at most $C\exp(-cnr^3)$. We first analyze these multiplications, or queries, for arbitrary starting directions. We also use this calculation in the search of Appendix~\ref{gr:searchapp}, where the recovery parameter is greater than one. For orthogonal queries in the deformed Wigner model, see \citet{simchowitz}. In the rectangular model, each pair of queries consists of a column multiplication and a row multiplication with projections as in \eqref{pr:query}. In this section, $m$ denotes the number of query pairs.

\subsection{The recursion}

Let $\Zb$ be an $n\times p$ matrix with $Z_{ij}\overset{\mathrm{i.i.d.}}{\sim}\mathcal N(0,1)$. Let $\eb,\tb$ be unit vectors in $\mathbb R^{p}$, let $\svec\in\mathbb R^n$ and let $\alpha>0$. Let $\Hb$ be a symmetric $n\times n$ matrix. We take $\tb,\svec,\alpha,\Hb$ deterministic and $\eb$ independent of $\Zb$. We write $\|\cdot\|$ for the Euclidean norm and the induced matrix norm. For
\[
 \Mb=\Zb+\sqrt N\,\alpha \svec \tb^\top,\qquad \varsigma\coloneqq \alpha^2\svec^\top \Hb \svec,
\]
we study how $\varsigma$ affects the alignment of successive query vectors with $\tb$. At scale $r>0$, we assume that, for $B_*\ge\max\{2,\gamma_+,1/\gamma_-\}$ and $\omega>0$,
\begin{equation}\label{pr:cond}
 \begin{gathered}
 B_*^{-1}\le\alpha\le B_*,\qquad
 \|\svec\|+\|\Hb^2\svec\|+\operatorname{tr}(\Hb^4)/n\le B_*,\\
 \left|\operatorname{tr}(\Hb^2)/n-1\right|\le\omega r,\qquad
 0\le\varsigma\le 2.
 \end{gathered}
\end{equation}
For $D_*\ge1$, let $\Kb\coloneqq \Hb(\Ib+r^2\Hb^4/D_*^4)^{-1}$. This reduces the contribution of large eigenvalues of $\Hb$ to the fluctuations of each query. Let $m<\min(n,p)$ be the number of steps. Starting at $\qb_0\coloneqq \eb$, we multiply alternately by $\Mb$ and $\Mb^\top$ and project away the directions already used. We divide each product by the square root of its dimension so that the noise in both queries has expected squared norm close to one when $m=o(n)$. At step $i=0,\ldots,m-1$, let $\Wb_i$ collect the preceding row directions $\wb_0,\ldots,\wb_{i-1}$ and let $\Qb_i$ collect the column directions through $\qb_i$. Define the projections onto the orthogonal complements of their column spaces by
\[
 \begin{aligned}
 \Wb_i&\coloneqq (\wb_0,\ldots,\wb_{i-1}),& \Qb_i&\coloneqq (\qb_0,\ldots,\qb_i),\\
 \Pib_i&\coloneqq \Ib-\Wb_i\Wb_i^\top,& \Rb_i&\coloneqq \Ib-\Qb_i\Qb_i^\top,
 \end{aligned}
\]
where $\Wb_0$ has no columns. The queries are
\begin{equation}\label{pr:query}
 \begin{aligned}
 \ab_i&\coloneqq \Pib_i \Mb \qb_i/\sqrt n,& \vb_i&\coloneqq \Pib_i \Kb \ab_i,& \wb_i&\coloneqq \vb_i/\|\vb_i\|,\\
 \bb_i&\coloneqq \Rb_i \Mb^\top \wb_i/\sqrt{p},& \qb_{i+1}&\coloneqq \bb_i/\|\bb_i\|.
 \end{aligned}
\end{equation}
At a zero denominator, we project the coordinate vectors onto the corresponding orthogonal complement and normalize the first nonzero projection. For a deterministic block $\mathcal I\subseteq\{0,\ldots,m-1\}$, let
\begin{equation}\label{pr:stat}
 \Fb_i\coloneqq \Pib_i \Kb \Pib_i,\qquad
 T_{\mathcal I}\coloneqq \frac1{\sqrt{\gamma_n}}\sum_{i\in\mathcal I}
   \left(\ab_i^\top \Kb \ab_i-\frac{\operatorname{tr}(\Fb_i)}n\right).
\end{equation}

Write $h_i\coloneqq \tb^\top \qb_i$ and $d_i'\coloneqq \svec^\top \wb_i$. Let $\mathcal F_i$ be the $\sigma$-field generated by $\eb$ and the projected products before the column query at step $i$. Thus, $\qb_i$, $\Pib_i$ and $\Rb_i$ are $\mathcal F_i$-measurable. Since $N=\sqrt{np}$, the coefficients in the conditional means of the normalized column and row products are
\[
 \alpha_L\coloneqq \sqrt{N/n}\,\alpha=\gamma_n^{1/4}\alpha,\qquad
 \alpha_R\coloneqq \sqrt{N/p}\,\alpha=\gamma_n^{-1/4}\alpha.
\]
Thus, $\alpha_L\alpha_R=\alpha^2$ in a pair of queries and $\alpha_L^2/\sqrt{\gamma_n}=\alpha^2$ in \eqref{pr:stat}.
With fresh independent vectors $\gb_i\sim \mathcal N(0,\Ib_n/n)$ and $\fb_i\sim \mathcal N(0,\Ib_{p}/p)$ at each step, we can represent the projected products as
\begin{equation}\label{pr:expose}
 \ab_i=\Pib_i(\gb_i+\alpha_L h_i \svec),\qquad
 \bb_i=\Rb_i(\fb_i+\alpha_R d_i'\tb).
\end{equation}
Indeed, we may subtract the contribution of $\sqrt N\,\alpha \svec \tb^\top$ from each projected product. Before the column query at step $i$, the unobserved block of $\Zb$ has dimensions $(n-i)\times(p-i)$ and independent standard normal entries in orthonormal bases of the complements of $\Wb_i$ and $\Qb_{i-1}$, where $\Qb_{-1}$ is empty. This holds at $i=0$. Given the preceding products, we may take $\qb_i$ as the first right basis vector. Its column is independent of the remaining block. Given this column, we may take $\wb_i$ as the first left basis vector. Its row in the remaining block is again independent of all entries left over. After division, we complete each projected Gaussian vector with independent coordinates in the omitted directions, with variance $1/n$ for a column and $1/p$ for a row. This proves \eqref{pr:expose} by induction. The same argument applies to $\Mb=\Zb$ with both shifts deleted.

By \eqref{pr:expose}, the conditional expected squared norms of the two noise terms are $1-i/n$ and $1-(i+1)/p$. Since $B_*\ge\max\{\gamma_+,1/\gamma_-\}$, under \eqref{pr:cond}, both $\alpha_L$ and $\alpha_R$ are bounded by $B_*^{5/4}$.

\begin{lemma}\phantomsection\label{pr:recursion}
Let $0<\vartheta<1/8$. There exist $\omega,\beta,r_0,c,C>0$, $D_*\ge1$ and $0<\kappa<1$, depending only on $B_*,\vartheta$, such that the following holds under \eqref{pr:cond}. Suppose that
\[
 0<r\le r_0,\qquad 1\le m\le\beta nr^2,\qquad
 0<\xi\le1,\qquad mr\xi^2\le\kappa.
\]
We stop before the first step $i$ with $|h_i|>3r$ or $\sum_{j=0}^i h_j^2>\kappa r$.

(i) There exist increments $\zeta_i$ and remainders $\epsilon_i$ such that, given $\mathcal F_i$, each $\zeta_i$ is centered Gaussian with variance in $[v_-/n,V/n]$ for constants $0<v_-\le V$ depending only on $B_*$. Except on an event of probability at most $Cm\exp(-cn\xi^2r^2)$, at every step before stopping,
\begin{equation}\label{pr:rec}
 \begin{aligned}
 h_{i+1}&=\varsigma h_i+\zeta_i+\epsilon_i,\qquad
 |\epsilon_i|\le\vartheta r(|h_i|+\xi r),\\
 |\alpha^2\svec^\top \Fb_i \svec-\varsigma|&\le\vartheta r .
 \end{aligned}
\end{equation}
(ii) For any deterministic block $\mathcal I$ and any fixed $u_0>0$, the probability that all steps in $\mathcal I$ precede stopping and
\begin{equation}\label{pr:energy}
 \left|T_{\mathcal I}-\sum_{i\in\mathcal I}\alpha^2 h_i^2 \svec^\top \Fb_i \svec\right|
 >u_0|\mathcal I|r^2
\end{equation}
is at most $Cm\exp(-cn\xi^2r^2)+2\exp(-c_{u_0}n|\mathcal I|r^4)$, where $c_{u_0}>0$ depends only on $B_*,u_0$ after decreasing $r_0$ if necessary. 

(iii) For the same block and threshold, under $\Mb=\Zb$ and assuming only the two trace conditions in \eqref{pr:cond}, we have
\begin{equation}\label{pr:null}
 \Pr\{|T_{\mathcal I}|>u_0|\mathcal I|r^2\}
 \le 2\exp(-c_{u_0}n|\mathcal I|r^4)
\end{equation}
without stopping, with $c_{u_0}$ as in part~(ii).
\end{lemma}

\begin{namedproof}{Proof of Lemma~\ref{pr:recursion}}
The residual test uses $O(1/r)$ steps. For the search in Appendix~\ref{gr:searchapp}, we need up to $\beta nr^2$ steps. In both cases, to bound the effect of the projections, we bound the operator norm of a matrix of previous query products in Step~4. We take $\beta,r_0$ small enough that $m<\min(n,p)$. We write $C_{B_*}$ for constants depending only on $B_*$. We omit the index $i$ on $\Wb_i,\Pib_i,\Rb_i,\Fb_i$ in calculations at a single step.

\textit{Step 1. Conditional Gaussian bounds.}
In the following moment bounds, $\lambda$ is a real argument of the moment generating function. Given the preceding queries, let $\gb\sim \mathcal N(0,\Ib_n/n)$, let $\Fb'$ be a known symmetric matrix and let $\lb$ be a known vector. By diagonalizing $\Fb'$ and completing the square, we obtain, for $|\lambda|\|\Fb'\|\le n/4$,
\begin{equation}\label{pr:mgf}
 \E\!\left[\exp\left\{\lambda\left(\gb^\top \Fb'\gb-\operatorname{tr}(\Fb')/n+\lb^\top \gb\right)\right\}\right]
 \le \exp\left\{C\lambda^2\left(\frac{\operatorname{tr}((\Fb')^2)}{n^2}+\frac{\|\lb\|^2}{n}\right)\right\}.
\end{equation}
In an orthonormal eigenbasis of $\Fb^\prime$, consider one direction with eigenvalue $\rho$ and write $l_\rho$ for the coordinate of $\lb$ in that direction. This direction contributes $[-\log(1-y)-y]/2$ to the log moment with $y=2\lambda\rho/n$, and the corresponding linear term contributes $\lambda^2l_\rho^2/[2n(1-y)]$ in this basis. We use $-\log(1-y)-y\le Cy^2$ for $|y|\le1/2$. For $\Xb\sim\mathcal N(0,\Vb)$, the same calculation gives
\begin{equation}\label{pr:mgf2}
 \E[\exp(\lambda\|\Xb\|^2)]\le\exp(2\lambda\operatorname{tr}\Vb),
 \qquad 0\le\lambda\|\Vb\|\le1/4.
\end{equation}
We can set the increment to zero whenever a stopping condition holds at the start of a step. We then iterate the conditional bounds, subtracting each conditional log moment bound in the exponent. The resulting exponential process is a nonnegative supermartingale. Stopping this process at the first crossing of a threshold also bounds the probability that any partial sum exceeds the threshold.

\textit{Step 2. The projected quadratic form.}
For an eigenvalue $\rho$ of $\Hb$, write $b\coloneqq |\rho|\sqrt r/D_*$. The corresponding eigenvalue $\rho'\coloneqq \rho/(1+b^4)$ of $\Kb$ satisfies
\[
 |\rho'|\le D_*r^{-1/2},\quad
 0\le \rho^2-(\rho')^2\le 2 b^2 \rho^2,\quad
 |\rho-\rho'|\le b^3|\rho|.
\]
Indeed, $1-(1+b^4)^{-2}\le\min(2b^4,1)$ and $b^4/(1+b^4)\le\min(b^4,1)$. Applying these inequalities in the eigenbasis of $\Hb$ and using \eqref{pr:cond}, we obtain
\begin{equation}\label{pr:clip}
 \begin{aligned}
 \|\Kb\|&\le D_* r^{-1/2},&
 \|\Kb \svec\|+\|\Kb^2\svec\|+\operatorname{tr}(\Kb^4)/n&\le C_{B_*},\\
 |\operatorname{tr}(\Kb^2)/n-1|&\le(\omega+2B_*/D_*^2)r,&
 |\alpha^2 \svec^\top \Kb \svec-\varsigma|&\le C_{B_*}r^{3/2}.
 \end{aligned}
\end{equation}
Let $\varepsilon>0$ be small, depending only on $B_*,\vartheta$. Expanding $\svec^\top \Pib_i \Kb \Pib_i \svec$ gives the term
\[
 (\Wb_i^\top \svec)^\top(\Wb_i^\top \Kb \Wb_i)(\Wb_i^\top \svec).
\]
Even if $\|\Wb_i^\top \svec\|^2\le C\kappa r$, the operator bound in
\eqref{pr:clip} alone gives only $O(\kappa\sqrt r)$ for this term.
To obtain order $\kappa r$, we bound the norm of the middle matrix separately.
We add an auxiliary stopping rule with positive constants $G,L_*,U_*$. Since $mr\xi^2\le\kappa$, we have $m(\xi r)^2\le\kappa r$. A step is active if neither rule has stopped the process. We stop at the start of step $i$ if, for the preceding columns $j<i$, any of the following bounds fails,
\begin{equation}\label{pr:aux}
 |\svec^\top \wb_j|+|\svec^\top \Kb \wb_j|\le G(|h_j|+\xi r),\qquad
 \|\Kb \wb_j\|\le L_*,\qquad \|\Wb^\top \Kb \Wb\|\le U_*.
\end{equation}
On active steps, summing squares bounds $\|\Wb^\top \svec\|$ and $\|\Wb^\top \Kb \svec\|$ by $2G\sqrt{\kappa r}$. Expanding both projections in $\Fb=\Pib \Kb\Pib$, we get
\[
 |\svec^\top \Fb \svec-\svec^\top \Kb \svec|\le4G^2(2+U_*)\kappa r .
\]
We require $2D_*G\sqrt\kappa\le1$ and $4B_*^2 G^2(2+U_*)\kappa\le\varepsilon/2$. By \eqref{pr:clip}, after decreasing $r_0$,
\begin{equation}\label{pr:project}
 \|\Kb\Pib \svec\|+\|\Kb\Pib \Kb \svec\|\le C_{B_*},\qquad
 |\alpha^2\svec^\top \Fb \svec-\varsigma|\le\varepsilon r .
\end{equation}

\textit{Step 3. One query pair.}
In the block decomposition of $\Kb$ over the ranges of $\Pib$ and $\Ib-\Pib$, the difference $\operatorname{tr}(\Kb^2)-\operatorname{tr}(\Fb^2)$ is between zero and $2m\|\Kb\|^2$. Since $m\le\beta nr^2$, this difference divided by $n$ is at most $2\beta D_*^2r$. Also, since orthogonal projections cannot increase any singular value, $\operatorname{tr}(\Fb^4)\le\operatorname{tr}(\Kb^4)$. By \eqref{pr:clip}, choosing $\omega$ small and $D_*$ large in terms of $B_*,\varepsilon$, then decreasing $\beta$, we obtain $|\operatorname{tr}(\Fb^2)/n-1|\le\varepsilon r/4$.

By \eqref{pr:expose}, on an active step, we have $\vb_i=\Fb \gb_i+\alpha_L h_i \Fb \svec$. In $\|\vb_i\|^2$, the quadratic matrix $\Fb^2$ has norm at most $D_*^2/r$. By \eqref{pr:project}, the linear coefficient has norm at most $C_{B_*}D_*\sqrt r$ and $\|\alpha_L h_i \Fb \svec\|^2\le C_{B_*}r^2$. Applying \eqref{pr:mgf} with $\lambda=\pm c n r$ for sufficiently small $c$, we get $|\|\vb_i\|-1|\le\varepsilon r$ except with probability $C\exp(-cnr^2)$. By \eqref{pr:project}, the conditional standard deviations of $\svec^\top \vb_i$ and $\svec^\top \Kb \vb_i$ are at most $C_{B_*}/\sqrt n$ and their conditional means have magnitude at most $C_{B_*}|h_i|$. Except with probability $C\exp(-cn\xi^2r^2)$, each differs from its mean by at most $\xi r$. Since $\|\vb_i\|\ge1/2$ on this event, we can choose $G$ depending only on $B_*$ in \eqref{pr:aux}.

To prove the second bound in \eqref{pr:aux}, we use $\|\Kb \Fb \svec\|\le C_{B_*}D_*r^{-1/2}$ and the Cauchy--Schwarz inequality,
\[
 \operatorname{tr}(\Kb \Fb^2\Kb)\le
 \{\operatorname{tr}(\Kb^4)\operatorname{tr}(\Fb^4)\}^{1/2}\le C_{B_*}n,\qquad
 \|\Kb \Fb\|\le D_*^2/r .
\]
Since the sum of eigenvalues of the covariance of $\Kb \Fb \gb_i$ is bounded and its largest eigenvalue is $O(1/(nr^2))$, we apply \eqref{pr:mgf2} at $\lambda=cnr^2$. By $\|\vb_i\|\ge1/2$ and $|h_i|\le3r$, this gives $\|\Kb \wb_i\|\le L_*$ except with probability $C\exp(-cnr^2)$, where $L_*$ depends only on $B_*$.

For the row query, condition also on the column query with $\wb_i$ satisfying the first bound in \eqref{pr:aux}. Then $|d_i'|\le C_{B_*}r$. Since $\Rb$ removes $i+1$ directions and $(i+1)/p\le\beta r^2/\gamma_-$, by \eqref{pr:expose},
\[
 \E[\|\bb_i\|^2\mid\mathcal F_i,\ab_i]
 =1-\frac{i+1}{p}+\alpha_R^2(d_i')^2\|\Rb \tb\|^2
 =1+O(r^2).
\]
We apply \eqref{pr:mgf} with $p$ in place of $n$, $\Fb'=\Rb$, $\lb=2\alpha_R d_i'\Rb \tb$ and $\lambda=\pm cpr$. Since $\operatorname{tr}(\Rb^2)\le p$ and $\|\lb\|\le C_{B_*}r$, we get $|\|\bb_i\|-1|\le\varepsilon r$ except with probability $C\exp(-cpr^2)$. By the Gaussian tail bound, $|\tb^\top \Rb \fb_i|\le\xi r$ except with probability $C\exp(-cn\xi^2r^2)$. Since $p\ge\gamma_-n$ and $\xi\le1$, both probabilities are at most $C\exp(-cn\xi^2r^2)$ after decreasing $c$.

\textit{Step 4. The norm of the projected matrix.}
To bound the norm of $\Wb^\top \Kb \Wb$, we bound the norm of its strictly upper triangular part before normalizing each column. On active steps, column $i$ above the diagonal is
\[
 \Wb_i^\top \Kb \vb_i=\Wb_i^\top \Kb \Fb_i \gb_i+\alpha_L h_i \Wb_i^\top \Kb \Fb_i \svec.
\]
Let $\Ub$ be the $m\times m$ matrix whose $i$th column consists of the first term followed by zeros. Set inactive columns to zero. For deterministic unit vectors $\yb,\zb\in\mathbb R^m$, the increments of $\yb^\top \Ub \zb$ are conditionally centered Gaussian. By orthonormality and \eqref{pr:clip}, the conditional variance at step $i$ is at most $z_i^2D_*^4/(nr^2)$. Iterating the conditional exponential bound, we obtain
\[
 \Pr(|\yb^\top \Ub \zb|>1/2)\le 2\exp\{-nr^2/(8D_*^4)\}.
\]
A maximal $1/4$-separated set on the unit sphere has at most $9^m$ points by comparison of the volumes of disjoint balls of radius $1/8$. Approximating both unit vectors by points of this set costs at most $\|\Ub\|/2$. Thus, for sufficiently small $\beta$,
\[
 \Pr(\|\Ub\|>1)\le 2\exp\{2m\log 9-nr^2/(8D_*^4)\}\le 2e^{-cnr^2}.
\]
If $\|\Ub\|\le1$, then every leading submatrix of $\Ub$ also has norm at most one.

By \eqref{pr:clip}, \eqref{pr:project} and the stopping rule, the sum of squared norms of the second terms is at most $C_{B_*}D_*^2\kappa$. Choose $\kappa$ so that this bound is at most one. On the event in Step~3, normalizing the columns costs a factor of at most two. Thus, the strictly upper triangular part has norm at most four. The diagonal entries have magnitude at most $L_*$. We take $U_*=L_*+8$ in \eqref{pr:aux}.

At each step, the bounds use only the preceding columns and the current products. They therefore include the first column that could violate \eqref{pr:aux}. Summing the failure probabilities in Steps~3 and~4, we bound the probability of an early auxiliary stop by $Cm\exp(-cn\xi^2r^2)$.

\textit{Step 5. Recursion for $h_i=\tb^\top \qb_i$.}
Both stopping rules depend only on $\mathcal F_i$ at the start of step $i$. On active steps, let $\zeta_i\coloneqq \alpha_R \svec^\top \Fb \gb_i+\tb^\top \Rb \fb_i$ and use a fresh independent $\mathcal N(0,1/p)$ increment otherwise. We include previous auxiliary draws in the filtration. We check the bounds of Steps~3 and~4 using only the products and auxiliary draws through the current step. Given $\mathcal F_i$, the law of $\fb_i$ is the same for every realization of $\gb_i$, even though we choose $\wb_i$ after observing the column. Thus, $\zeta_i$ is conditionally centered Gaussian. On active steps, its conditional variance is
\[
 \frac{\alpha_R^2\|\Fb_i \svec\|^2}{n}+\frac{\|\Rb_i \tb\|^2}{p}.
\]
By \eqref{pr:project} and $\|\Rb_i \tb\|^2=1-\sum_{j\le i}h_j^2\ge1-\kappa r$, this variance lies between $v_-/n$ and $V/n$ for suitable constants depending only on $B_*$. We choose them to include $1/p$ as well.

On active steps, by \eqref{pr:expose},
\[
 h_{i+1}=\frac{\tb^\top \Rb \fb_i}{\|\bb_i\|}
 +\frac{\alpha_R (1-\sum_{j=0}^i h_j^2)(\svec^\top \Fb \gb_i+\alpha_L h_i \svec^\top \Fb \svec)}
 {\|\vb_i\|\|\bb_i\|}.
\]
By Step~3, the two norms differ from one by at most $\varepsilon r$, and $|\svec^\top \Fb \gb_i|$ and $|\tb^\top \Rb \fb_i|$ are at most $\xi r$. Define $D_i\coloneqq (1-\sum_{j=0}^i h_j^2)/(\|\vb_i\|\|\bb_i\|)$.
Thus, $|D_i-1|\le C(\varepsilon+\kappa)r$. Since $\alpha_R\alpha_L=\alpha^2$,
\begin{align*}
 h_{i+1}-\varsigma h_i-\zeta_i
 &= (\|\bb_i\|^{-1}-1)\tb^\top \Rb \fb_i+\alpha_R(D_i-1)\svec^\top \Fb \gb_i\\
 &\quad{}+h_i(D_i\alpha^2\svec^\top \Fb \svec-\varsigma).
\end{align*}
Thus, by \eqref{pr:project} and the bound on $\sum_{j=0}^i h_j^2$,
\[
 |h_{i+1}-\varsigma h_i-\zeta_i|\le C_{B_*}(\varepsilon+\kappa)r(|h_i|+\xi r).
\]
We choose $\varepsilon$ sufficiently small in terms of $B_*,\vartheta$ and require $\kappa\le\varepsilon$. We choose $D_*,\omega$ using $B_*,\varepsilon$ and $G,L_*,U_*$ using $B_*$. We then choose $\kappa$ for Steps~2, 4 and~5 and decrease $\beta,r_0$ as required above. This proves \eqref{pr:rec}.

\textit{Step 6. The quadratic statistic.}
On active steps, by \eqref{pr:expose} and $\alpha_L^2/\sqrt{\gamma_n}=\alpha^2$,
\[
 \frac{\ab_i^\top \Kb \ab_i-\operatorname{tr}(\Fb)/n}{\sqrt{\gamma_n}}
 -\alpha^2 h_i^2 \svec^\top \Fb \svec
 =\frac{\gb_i^\top \Fb \gb_i-\operatorname{tr}(\Fb)/n+2\alpha_L h_i \svec^\top \Fb \gb_i}{\sqrt{\gamma_n}}.
\]
Thus, we use $\Fb'=\Fb/\sqrt{\gamma_n}$ and $\lb=2\alpha_L h_i\Fb \svec/\sqrt{\gamma_n}$ in \eqref{pr:mgf}. By \eqref{pr:clip} and \eqref{pr:project}, $\operatorname{tr}((\Fb')^2)\le2n/\gamma_-$, $\|\Fb'\|\le D_*/\sqrt{\gamma_-r}$ and $\|\lb\|\le C_{B_*}r$. Applying \eqref{pr:mgf} at $\lambda=\pm c n r^2$ and iterating as in Step~1, we bound the probability of either tail for the stopped sum by $\exp\{(-c u_0+C_{B_*}c^2)n|\mathcal I|r^4\}$. We choose $c$ small in terms of $B_*,u_0$ and add the probability of an early auxiliary stop. Under $\Mb=\Zb$, we use $\lb=0$ without stopping and $\operatorname{tr}(\Fb^2)\le\operatorname{tr}(\Hb^2)\le2n$ to obtain \eqref{pr:null}.
\end{namedproof}

\subsection{A test for a given range of absolute cosines}

\begin{corollary}\phantomsection\label{pr:test}
Let $B_1>0$ be fixed. Suppose \eqref{pr:cond} holds with the $\omega$ of Lemma~\ref{pr:recursion} at $\vartheta=1/16$. Let $|\varsigma-1|\le B_1r$ and $r\le|\eb^\top \tb|\le2r$. There exist constants $A,r_0,C,c>0$ depending only on $B_*,B_1$ such that, for $An^{-1/3}\le r\le r_0$, there is an event $E_r(\Mb)$ determined by $\Mb,\Hb,\eb,r,B_*,B_1$ with
\begin{equation}\label{pr:reject}
 \Pr\{E_r(\Zb)\}+\Pr\{E_r(\Zb+\sqrt N\,\alpha \svec \tb^\top)^c\}\le C\exp(-cnr^3).
\end{equation}
Under the two trace bounds in \eqref{pr:cond} alone, $\Pr\{E_r(\Zb)\}\le C\exp(-cnr^3)$ for $An^{-1/3}\le r\le r_0$.
\end{corollary}

\begin{namedproof}{Proof of Corollary~\ref{pr:test}}
By changing the signs of both $\svec$ and $\tb$ if necessary, we have $h_0\in[r,2r]$. We use Lemma~\ref{pr:recursion} with $\xi=1$ and $m=\lfloor a_1/r\rfloor$, where $9a_1\le\kappa$ and $(3B_1+4)a_1\le1/4$. We take $A$ large enough that $a_1\le\beta A^3$, so $m\le\beta nr^2$. We decrease $r_0$ so that $m\ge a_1/(2r)$. Since $nr^2\ge A^2 n^{1/3}$, we have $m\exp(-cnr^2)\le C\exp(-c^\prime nr^2)$. Since $9mr^2\le\kappa r$, the sum of squares cannot cause a stop before the first exit from $[r/2,3r]$. By \eqref{pr:rec}, the cumulative drift from $h_0$, including the increment causing an exit, has magnitude at most $m(3B_1+4)r^2\le r/4$. Applying the exponential bound of Step~1 of the proof of Lemma~\ref{pr:recursion} to the Gaussian increments, we get
\[
 \Pr\left\{\max_{j\le m}\left|\sum_{i<j}\zeta_i\right|\ge r/4\right\}
 \le 2\exp(-cnr^2/m).
\]
Thus, except with probability $C\exp(-cnr^3)$, every $h_i$ stays in $[r/2,3r]$. By \eqref{pr:rec}, $\alpha^2\svec^\top \Fb_i \svec\ge1/2$ for small $r$. For $\mathcal I\coloneqq \{0,\ldots,m-1\}$, the sum subtracted in \eqref{pr:energy} is then at least $mr^2/8$. We compute $T_{\mathcal I}$ from all $m$ query pairs without stopping and take $E_r(\Mb)\coloneqq \{T_{\mathcal I}>mr^2/16\}$. Thus, the test uses neither the unknown direction $\tb$ nor the alignments $h_i$. Since $mr^4\ge a_1r^3/2$, applying Lemma~\ref{pr:recursion}(ii) and (iii) at $u_0=1/32$ proves \eqref{pr:reject}.
\end{namedproof}

\section{Likelihood products with residual tests}\label{lik:resid}

Recall the conditional mean $\Mb_\theta$ from Appendix~\ref{lik:angle-section}. For each retained draw at $\theta$, we choose the scales $r$ of the tests before introducing a second law $\theta'$.
Let $\Hcb_\theta$ be the normalized weight matrix of the draw. At each chosen scale $r$, we require the residual
\begin{equation}\label{lik:test}
 \Yb-\Mb_\theta
 \quad\text{to lie outside }E_r\text{ of Corollary~\ref{pr:test} with }
 \Hb=\Hcb_\theta,\quad \eb=\wb/\|\wb\|.
\end{equation}
Under its own law, the residual has independent standard normal entries
conditional on the latent variables and, in the HCSBM, the graph and auxiliary draws. By \eqref{lik:kernel},
in the product integral, its mean becomes $\Mb'_{\theta'}\coloneqq \sqrt{N\nu_{\theta'}}\,\Xb'(\Ub')^\top$.
For the three-group model, we use the same identity with the graph and auxiliary draws omitted.

\subsection{The three groups}

For the three-group model with $\theta\coloneqq (\nu,q_1,q_2,q_3)$, let $q_{\theta i}$ denote the variance of the group containing row $i$ under $\theta$. Write $\nu_\theta\coloneqq \nu$ and use primes for the parameters of a second law $\theta^\prime$. We use $\langle \qb_\theta,\qb_{\theta'}\rangle\coloneqq n^{-1}\sum_i q_{\theta i}q_{\theta' i}$ and $\|\qb_\theta\|^2\coloneqq \langle \qb_\theta,\qb_\theta\rangle$. The profile is $\fb_\theta\coloneqq \qb_\theta/\|\qb_\theta\|$ and $\Hcb_\theta$ is diagonal with entries $q_{\theta i}/\|\qb_\theta\|$. Let $\Delta\coloneqq \|\fb_\theta-\fb_{\theta^\prime}\|$. Thus,
\[
 n^{-1}\operatorname{tr}(\Hcb_\theta\Hcb_{\theta'})
 =\langle \fb_\theta,\fb_{\theta'}\rangle=1-\Delta^2/2,\qquad
 \nu_\theta\|\qb_\theta\|=\nu_{\theta'}\|\qb_{\theta'}\|=\sqrt\lambda.
\]
Under $Q$, $Y_{ij}\overset{\mathrm{i.i.d.}}{\sim}\mathcal N(0,1)$. Use $\Ub$, $\Xb$ and $\Mb_\theta$ as in Appendix~\ref{lik:angle-section}, with independent $x_i\sim\mathcal N(0,q_{\theta i})$.

\begin{lemma}\phantomsection\label{lik:groups}
In the three-group model, let $\lambda=1$ and $0<\eta<1$.
For each law $\theta$, there exists a restriction of probability at least $1-\eta$ such that $|\|\Ub\|^2-1|\le C_\eta/\sqrt n$ and both \eqref{lik:angular} and the following bounds hold
\begin{equation}\label{lik:group-bound}
 \|\Xb\|+\|\Hcb_{\theta'} \Xb\|+\|\Hcb_{\theta'}^2 \Xb\|
 +n^{-1}\operatorname{tr}(\Hcb_{\theta'}^4)\le C,\qquad
 \nu_\theta \Xb^\top\Hcb_{\theta'} \Xb=\langle \fb_\theta,\fb_{\theta'}\rangle+O_\eta(n^{-1/2})
\end{equation}
simultaneously for all $\theta'$.
For further restrictions at fixed $y$, the density satisfies the bound in Lemma~\ref{lik:angle}(ii).
\end{lemma}

\begin{namedproof}{Proof of Lemma~\ref{lik:groups}}
In addition to the norm restriction on $\Ub$, require that the average of $x_i^2$ in each group differ from the variance of that group by at most $C_\eta/\sqrt n$. The group proportions are $1/3$ and the variances are bounded, so Chebyshev's inequality suffices. Since $\|\qb_{\theta'}\|\ge1$, taking the weighted sum of these three averages proves \eqref{lik:group-bound}. In the product integral, first apply any conditional probability bound for further restrictions with the Gaussian mean set to the sum of the two conditional means. Then omit the restriction on $\xb'$ and use the Gaussian moment generating function. By \eqref{lik:gauss}, $n\beta^2=\nu_\theta\nu_{\theta'}\|\Ub\|^2\|\Ub'\|^2y^2$. Thus, by the bounds on the group averages and the two norms,
\[
 \E_{\theta'}[\exp(\beta \xb^\top \xb')\mid \xb,\wb,\wb']
 =\exp\left(\frac{\beta^2}2\sum_i x_i^2 q_{\theta' i}\right)
 \le\exp\left\{\frac{y^2}2(1-\Delta^2/2+C_\eta/\sqrt n)\right\}.
\]
By Step~6 of the proof of Lemma~\ref{lik:angle}, the density of $y$ is at most $C\exp\{-y^2/2-y^4/(4p)\}$. Multiplying the two bounds proves the result.
\end{namedproof}

\subsection{Restricting the scores before the profiles separate}

Let $m$ again denote the fixed number of replicates. In the HCSBM, we use the pairs of laws of Lemma~\ref{lik:angle}. In the three-group model, we use Lemma~\ref{lik:groups}. We denote the product reference law by $\mathbb Q\coloneqq Q^{\otimes m}$. Let
\[
 H\coloneqq \max\{(1-\lambda)_+,n^{-1/3}\},\qquad T\coloneqq \tfrac12\log(1/H).
\]
When $T\to\infty$, use $J,t_j$ as in \eqref{sc:horizon} with $P_0=1$ and let $s_j\coloneqq j\log 2$. For a latent draw at $\theta$, let $\Mb_{\theta,i}$ be the conditional mean of the feature matrix and let $\Hcb_{\theta,i}$ be the weight matrix for the true profile in replicate $i$. With $W$ from \eqref{sc:orders}, set $N_0\coloneqq 0$ and compute the cycle scores on the residual matrices by
\begin{equation}\label{lik:res-scores}
 N_j\coloneqq \sum_{i=1}^m S_{4^j}(\Hcb_{\theta,i},\Yb_i-\Mb_{\theta,i}),\qquad 1\le j\le J.
\end{equation}

\begin{proposition}\phantomsection\label{lik:product}
Let $0<c_0\le1$.
In the HCSBM, suppose $\lambda\to1$ and $n(\lambda-1)_+^3\le c_0\log n$.
In the three-group model, assume $\lambda=1$.
Let $0<\eta<1$ and $C_b>0$ be fixed.
For each law, there exists a single initial restriction of probability at least $1-\eta$ that satisfies the matrix and direction bounds of Lemma~\ref{lik:angle} or Lemma~\ref{lik:groups} for every admissible pair containing that law.

For every sufficiently large fixed $A$, there exist additional restrictions on the residuals that fail with probability $O(n^{-2})$ conditionally on each retained draw.
Let $L_\theta$ be the density relative to $\mathbb Q$ of the observation marginal under these restrictions and the conditions $N_j\le\kappa_j$ for $1\le j\le J$, where $|\kappa_j|\le C_b T$.
Let $I(\theta,\theta')\coloneqq \E_{\mathbb Q}[L_\theta L_{\theta'}]$ and $\Delta\coloneqq \|\fb_\theta-\fb_{\theta'}\|$. Then
\begin{equation}\label{lik:shell}
 \begin{aligned}
 I(\theta,\theta')&\le C_\eta && (\Delta>1/2),\\
 I(\theta,\theta')&\le C_\eta\exp(t_j/2+\kappa_j)
      &&(2^{-j-1}<\Delta\le2^{-j},\ 1\le j<J).
 \end{aligned}
\end{equation}
For $\Delta\le2^{-J}$,
\begin{equation}\label{lik:ball}
 I(\theta,\theta')\le C_{\eta,A}(1+T)^m
 \exp\!\left\{mT-t_J/2+\kappa_J+C A^2 c_0^{1/3}\ind_{\{\lambda>1\}}\log n\right\}
 + C_{\eta,A} n^{-2} .
\end{equation}
The exponent constant $C$ and the lower bound on $A$ can be chosen independently of $\eta$ and $c_0$.
\end{proposition}

\begin{namedproof}{Proof of Proposition~\ref{lik:product}}
\textit{Step 1. The conditional scores.}
In each replicate, choose initial restrictions that exclude probability at most $\eta/m$. In the HCSBM, we use \eqref{lik:angular} with the constant prefactor, including when $\theta=\theta'$.

Let $y_i$ be $\sqrt p$ times the absolute cosine of the two directions in replicate $i$. Write $g_{\theta\theta'}$ for the right side of \eqref{lik:angular}. Suppose
$\psi(y_1,\ldots,y_m)$ bounds the joint conditional probability of the
additional restrictions under the summed means for every pair of initially
retained draws. By \eqref{lik:kernel} and independence across replicates
before the additional restrictions,
\begin{equation}\label{lik:joint}
 I(\theta,\theta')\le\int_{[0,\sqrt{p}]^m}\psi(y_1,\ldots,y_m)
 \prod_{i=1}^m g_{\theta\theta'}(y_i)\,dy_1\cdots dy_m .
\end{equation}
We use either the score bound or the residual test bound for $\psi$,
depending on the absolute cosines. In one replicate, the coefficient for the
score on the first residual, whose mean matrix is $\Mb'_{\theta'}$, is
\begin{equation}\label{lik:gamma}
 \varsigma\coloneqq \nu_{\theta'}\|\Ub'\|^2 (\Xb')^\top\Hcb_\theta \Xb'
 =\sqrt\lambda(1-\Delta^2/2)+O(n^{-1/3})+O_\eta(n^{-1/2}).
\end{equation}
Indeed, the matrices in \eqref{gr:mixed} or \eqref{lik:group-bound} on the second draw include $\Hcb_\theta$. Since $\lambda-1\le(\log n/n)^{1/3}$, we have \eqref{sc:hyp} with $L=\log n$. For every fixed $a>0$, \eqref{sc:horizon} gives
\[
 4^J n^{-1/3}(\log n)^a=o(1),\qquad
 4^J|1-\lambda|=o(1).
\]
For the first bound, use $4^J\le n^{1/6}$ if $T\le(\log n)/12$, and otherwise use $4^Jn^{-1/3}\le\exp(-2T^{1/4})$. For the second bound, also use $4^J(1-\lambda)_+\le\exp(-2T^{1/4})$.

For $1\le j\le J$, if $\Delta\le2^{-j}$, then $4^j|\varsigma-1|\le C$. Thus, $|\varsigma^k-1|\le C k4^{-j}$ for $3\le k\le4^j$. By Lemma~\ref{sc:score}(i), the conditional mean of $N_j$ differs from $t_j$ by at most $C$. By \eqref{sc:cov}, its Gaussian comparison variance is $t_j$. Apply \eqref{sc:exp} with $v_0=\max(1,t_j)$ and $y=(t_j-C-\kappa_j)_+$, since $t_j+|\kappa_j|\le C'\log n$. Including the trivial bound when $t_j-C-\kappa_j\le0$, we obtain
\begin{equation}\label{lik:barrier}
 \Pr\{N_j\le \kappa_j\mid \text{both draws retained, mean $\Mb_\theta+\Mb'_{\theta'}$}\}
 \le C\exp(-t_j/2+\kappa_j).
\end{equation}

\textit{Step 2. Profile distances above the finest spacing.}
For $\Delta>2^{-J}$, we have $|1-\lambda|+C_\eta n^{-1/2}=o(\Delta^2)$. Thus, by \eqref{lik:angular}, the integral of $g_{\theta\theta'}$ over $[0,\sqrt p]$ is at most $C_\eta/\Delta$ in each replicate. This proves the first bound in \eqref{lik:shell}. For $2^{-j-1}<\Delta\le2^{-j}$, use \eqref{lik:joint} with \eqref{lik:barrier} before integrating out the latent variables. Since $t_j=ms_j+O(1)$,
\[
 \Delta^{-m}\le C\exp(ms_j)\le C'\exp(t_j).
\]
This proves the second bound in \eqref{lik:shell}.

\textit{Step 3. Angles requiring further testing.}
For $\Delta\le2^{-J}$ and $1-\lambda\ge n^{-1/3}$, by \eqref{lik:angular}, the integral of $g_{\theta\theta'}$ over $[0,\sqrt p]$ is at most $C_\eta e^T$ in each replicate. For $1-\lambda<n^{-1/3}$, we have $e^T=n^{1/6}$. Take $A\ge1$ and write $r_*\coloneqq A(\log n/n)^{1/3}$. We have $(\lambda-1)_+\le r_*/A$ and $C_\eta n^{-1/2}=o(r_*)$ for each fixed $\eta$. We choose $C_1$ with $cC_1\ge2$ for the constant $c$ in \eqref{lik:angular}. If $\Delta^2\ge C_1r_*$, the coefficient of $y^2$ is at most $-r_*$ for large $n$. Thus, the integral is again at most $C_\eta e^T$. Applying \eqref{lik:barrier} at $j=J$ proves \eqref{lik:ball} in these cases.

To choose the tests, consider $\Delta^2<C_1r_*$. By \eqref{lik:gamma}, $|\varsigma-1|\le B_1 r_*$ for a fixed $B_1$ independent of $A,c_0,\eta$. For Gaussian mean $\Mb_\theta+\Mb'_{\theta'}$, use $\Hb=\Hcb_\theta$, $\svec=\Xb'$, $\tb=\wb'/\|\wb'\|$ and $\alpha=\sqrt{\nu_{\theta'}}\|\Ub'\|$ in \eqref{pr:cond}. We have $\operatorname{tr}(\Hb^2)/n=1$ and $0\le\varsigma\le2$ for large $n$. The fixed matrix bounds in \eqref{gr:mixed} or \eqref{lik:group-bound}, the bounds on $\nu_{\theta'}$ and the norm restriction on $\Ub'$ allow a fixed $B_*$ independent of $A,c_0,\eta$. Thus, Corollary~\ref{pr:test} gives test constants and $r_0$ before we choose $A$.

Whenever $1-\lambda<n^{-1/3}$, impose \eqref{lik:test} in each replicate at all scales $r\coloneqq 2^i r_*\le r_0$, $i\ge0$, regardless of the second law. For each retained draw, the residual under its own law is pure noise. By the trace conditions and \eqref{pr:reject}, the conditional probability that any test rejects across all replicates and scales is at most
\[
 m\sum_{i\ge0} C\exp(-cn8^i r_*^3)\le C'\exp(-cnr_*^3)=O(n^{-2})
\]
for sufficiently large $A$, since $nr_*^3=A^3\log n$.

\textit{Step 4. Integration over the closest pairs.}
Let $z_{\max}$ be the largest of the $m$ absolute cosines. For $z_{\max}\le r_*$, the interval of integration for $y$ in each replicate has length $\sqrt{p}\,r_*=\sqrt{\gamma_n}A(\log n)^{1/3}e^T$. Since $p r_*^2/\sqrt n\le \gamma_+\sqrt n\,r_*^2=o(1)$ for fixed $A$, the positive terms in the exponent of \eqref{lik:angular} sum to at most
\[
 m p r_*^2\{(\lambda-1)_+/2+C_\eta/\sqrt n\}
 \le (m\gamma_+/2) A^2 c_0^{1/3}\ind_{\{\lambda>1\}}\log n+o(1).
\]
Since $\log n=6T$, multiplying the volume by this exponential bound and by \eqref{lik:barrier} at $J$ gives the first term of \eqref{lik:ball}.

For $r_*<z_{\max}\le r_0$, choose the replicate attaining the maximum and the scale $r\le z_{\max}<2r$. By \eqref{pr:reject} and $r>z_{\max}/2$, the conditional probability of passing that test under Gaussian mean $\Mb_\theta+\Mb'_{\theta'}$ is at most $C\exp(-cnz_{\max}^3)$. Since $p\le \gamma_+n$ and $(\lambda-1)_+\le r_*/A$, we can increase $A$ independently of $\eta,c_0$ so that, for all sufficiently large $n$,
\[
 m p z_{\max}^2\{(\lambda-1)_+/2+C_\eta/\sqrt n\}\le cnz_{\max}^3/2 .
\]
Thus, the integral is at most $C_\eta p^{m/2}\exp(-cnr_*^3/2)=O_\eta(n^{-2})$ if $cA^3/2>m/2+2$. For $z_{\max}>r_0$, we have $-p z_{\max}^4/4\le -\gamma_- n r_0^4/4$, so the integral is exponentially small. The terms containing an exponentially small remainder in \eqref{lik:angular} remain exponentially small, since every positive exponent is $o(n)$. We did not use the score restriction for $z_{\max}>r_*$. This proves \eqref{lik:ball}.
\end{namedproof}

\end{document}